\documentclass[11pt,letterpaper]{article}
\usepackage[letterpaper,hmargin=1in,top=.92in,bottom=.97in,footskip=30pt]{geometry}
\usepackage[T1]{fontenc}
\usepackage{amsmath,amsthm,mathtools}
\usepackage{newtxtext,newtxmath}
\usepackage{microtype,graphicx,booktabs,array,needspace}
\usepackage{algorithm,algpseudocode}
\usepackage{tikz}
\usetikzlibrary{tikzmark,decorations.pathreplacing,calc}
\usepackage[font=small,labelfont=bf]{caption}
\usepackage{xcolor}
\definecolor{linkblue}{RGB}{17,63,104}
\usepackage[colorlinks=true,allcolors=linkblue,bookmarksnumbered=true]{hyperref}
\usepackage{bookmark}
\hypersetup{pdftitle={The Price of Learning a High-Dimensional Template for Exact Group-Label Recovery in the Critical Window},
  pdfauthor={Yiling Xie and Xiaoming Huo},pdfdisplaydoctitle=true}
\algrenewcommand\algorithmicrequire{\textbf{Input:}}
\algrenewcommand\algorithmicensure{\textbf{Output:}}
\newcolumntype{Y}[1]{>{\raggedright\arraybackslash}p{#1}}
\newcolumntype{C}[1]{>{\centering\arraybackslash}m{#1}}
\newcolumntype{M}[1]{>{\raggedright\arraybackslash}m{#1}}
\theoremstyle{plain}
\newtheorem{theorem}{Theorem}[section]
\newtheorem{lemma}[theorem]{Lemma}
\newtheorem{proposition}[theorem]{Proposition}
\newtheorem{corollary}[theorem]{Corollary}

\theoremstyle{definition}

\newtheorem{example}[theorem]{Example}
\newtheorem{assumption}[theorem]{Assumption}

\theoremstyle{definition}
\newtheorem{remark}[theorem]{Remark}

\numberwithin{equation}{section}

\newcommand{\R}{\mathbb{R}}
\newcommand{\Zint}{\mathbb{Z}}
\newcommand{\Prb}{\mathbb{P}}
\newcommand{\E}{\mathbb{E}}
\newcommand{\grp}{\mathcal{G}}
\newcommand{\dP}{\delta_{P}}

\newcommand{\op}{\mathrm{op}}
\newcommand{\Relx}{\mathfrak{R}_{P}(x)}
\newcommand{\RP}{\mathfrak{R}_{P}}
\newcommand{\GP}{\mathfrak{G}_{P}}
\newcommand{\tr}{\operatorname{tr}}
\newcommand{\bPhi}{\bar\Phi}
\newcommand{\ip}[2]{\langle #1,#2\rangle}
\newcommand{\bh}{\mathbf{h}}
\let\hat\widehat
\newcommand{\nb}{\mathcal N}
\newcommand{\cL}{\mathcal L}
\newcommand{\algbrace}[3]{%
 \begin{tikzpicture}[remember picture,overlay]
  \coordinate (abT) at (pic cs:#1);
  \coordinate (abB) at (pic cs:#2);
  \coordinate (abR) at (pic cs:algright);
  \draw[decorate,decoration={brace,amplitude=3pt}]
   ($(abT -| abR)+(9pt,1.8ex)$) -- ($(abB -| abR)+(9pt,-0.6ex)$)
   node[midway,xshift=4pt,rotate=90,anchor=north,inner sep=1pt,
        font=\scriptsize\itshape]{#3};
 \end{tikzpicture}}

\title{The Price of Learning a High-Dimensional Template\\
for Exact Group-Label Recovery in the Critical Window}
\author{Yiling Xie\textsuperscript{1}\qquad Xiaoming Huo\textsuperscript{2}}
\date{}
\makeatletter
\renewcommand{\maketitle}{%
  \begingroup\centering
  {\fontsize{18}{22}\selectfont\bfseries\@title\par}
  \vspace{13pt}
  {\large\@author\par}
  \vspace{6pt}
  {\footnotesize
   \textsuperscript{1}College of Business, City University of Hong Kong\par
   \textsuperscript{2}H. Milton Stewart School of Industrial and Systems Engineering, Georgia Institute of Technology\par
   \vspace{3pt}
   \href{mailto:yiling.xie@cityu.edu.hk}{yiling.xie@cityu.edu.hk}\qquad
   \href{mailto:huo@gatech.edu}{huo@gatech.edu}\par}
  \endgroup\vspace{10pt}}
\makeatother
\begin{document}
\addtocontents{toc}{\protect\setcounter{tocdepth}{-1}}
\pdfbookmark[0]{Main paper}{paper}
\maketitle

\begin{abstract}
\setlength{\leftskip}{0.55em}\setlength{\rightskip}{0.55em}\noindent
In cryo-electron microscopy, crystal orientation indexing and pilot-free
wireless detection, we observe \(Y_i=PR_{g_i}x+\sigma\varepsilon_i\), where
the template \(x\) and the labels \(g_i\) in a finite group are unknown. We
study exact recovery of all \(n\) labels when the dimensions of \(x\) and
\(Y_i\) are at most proportional to \(n\), in the critical window where the
probability of exact recovery has a limit strictly between zero and one. We
give the minimax risk of exact recovery and propose trace-corrected
leave-one-out alignment, a polynomial-time estimator that achieves the
minimax risk. The minimax risk reveals a price of learning the template.
Compared with an oracle that knows the template, the expected number of
errors between each pair of labels with the closest projected means is
multiplied by an explicit factor.
In high dimension, where the dimension of \(x\) is proportional to \(n\),
the factor can stay above one. In low dimension, where the dimension of
\(x\) grows more slowly than \(n\), the factor tends to one and there is no
price. Also, the first-order threshold for exact recovery is the
same with and without the template, so the price appears only in the
critical window. Simulations, pilot-free detection and a semi-synthetic
diffraction study illustrate the price of learning.
\end{abstract}

\section{Introduction}
\label{sec:intro}

\noindent
Many imaging and communication problems record one unknown signal many
times, each time after an unknown transformation and with noise. Examples
are single-particle cryo-electron microscopy~\cite{BBS2020,Scheres2012},
single-particle X-ray imaging~\cite{LE2009}, crystal orientation indexing
in electron backscatter
diffraction~\cite{ChenEtAl2015,PangLarsenSchuh2020}, multireference
alignment of shifted signals~\cite{PWBRS2019,BandeiraCharikarSingerZhu2014},
and pilot-free detection in single- and multi-antenna
receivers~\cite{WarrierMadhow2002,Alshamary2015}. We model the \(n\)
recorded data vectors \(Y_1,\dots,Y_n\in\R^w\) as
\begin{equation}
  Y_i \ =\ P R_{g_i} x \ +\ \sigma\varepsilon_i ,
  \qquad i = 1,\dots,n .
  \label{eq:model}
\end{equation}
We call \(Y_1,\dots,Y_n\) the \emph{observations}. The unknown vector
\(x\in\R^m\) is the \emph{template}, which all observations share. The
unknown \emph{label} \(g_i\) of observation \(i\) is an element of a known
finite group \(\grp\). Each \(g\in\grp\) corresponds to a known
\(m\times m\) orthogonal matrix \(R_g\), and \(P\) is a known \(w\times m\)
matrix. The noise vectors \(\varepsilon_i\) are independent standard
Gaussian vectors in \(\R^w\), and \(\sigma>0\) is the unknown noise level.
The labels are independent draws from an unknown distribution on \(\grp\),
and we call the probabilities \(p_g=\Prb(g_i=g)\) the \emph{label
frequencies}.

Our goal is \emph{exact recovery} of the labels, which means that all \(n\)
estimated labels are correct up to a common relabeling that the
observations cannot detect. The labels are often what the user needs. In
cryo-electron microscopy, the estimated orientations determine how the
images are combined into a three-dimensional reconstruction. In electron
backscatter diffraction, the grain orientations form the orientation map of
the sample. In pilot-free detection, the labels are the transmitted
symbols.

To leading order, not knowing the template does not change the signal
strength that exact recovery requires. We call the vectors \(PR_gx\),
\(g\in\grp\), the \emph{projected means}, because \(PR_gx\) is the mean of
an observation with label \(g\). Let
\(\dP=\min_{g\ne h}\|PR_gx-PR_hx\|\) be the smallest Euclidean distance between two
projected means. The observations follow a Gaussian mixture whose centers
are the projected means. For Gaussian mixtures with unknown centers and
dimension proportional to \(n\), existing
results~\cite{CY2021,Ndaoud2022} show the following for every constant
\(\epsilon>0\). If \(\dP/(2\sigma)\ge(1+\epsilon)\sqrt{2\log n}\), some
estimator recovers all labels with probability tending to one. If
\(\dP/(2\sigma)\le(1-\epsilon)\sqrt{2\log n}\), the worst-case probability
of recovering all labels tends to zero for every estimator. We call
\(\dP/(2\sigma)=\sqrt{2\log n}\) the first-order threshold. The
first-order threshold is the same when the centers are known, as
Ndaoud~\cite{Ndaoud2022} observes for two symmetric components.

The cost of not knowing the template appears when the signal strength is
within the \emph{critical window}
\[
 \frac{\dP^2}{4\sigma^2}=2\log n-\log\log n+s+o(1),\qquad s\in\R .
\]
In the critical window, the best possible probability of exact recovery has
a limit strictly between zero and one, and the limit depends on \(s\). In
this paper, we compute the limit when the template is unknown and compare
the limit with the corresponding limit when the template is known.

When the template is known, the best possible probability of exact recovery
in the critical window is \(\exp(-\Lambda^{\rm or})+o(1)\), where
\(\Lambda^{\rm or}\) is an expected number of errors. The best estimator in
this case is the \emph{oracle}, the maximum a posteriori (MAP) rule that
uses the true values of \(x\), \(\sigma\) and the label frequencies. Almost
all oracle errors confuse two labels whose projected means are closest. Let
\(E\) be the set of \emph{closest pairs}, the unordered pairs \(\{g,h\}\)
of distinct labels with \(\|PR_gx-PR_hx\|=\dP\) up to negligible terms. An
\emph{error on the pair} \(e=\{g,h\}\) is an observation whose true label
is one of \(g\) and \(h\) and whose estimated label is the other. For each
closest pair \(e=\{g,h\}\in E\), the expected number of oracle errors on
\(e\) among the \(n\) observations tends to
\[
 \lambda_e=\frac{\sqrt{p_gp_h}}{\sqrt\pi}\,\exp(-s/2).
\]
The total number of oracle errors is asymptotically Poisson with mean
\begin{equation}
 \Lambda^{\rm or}=\sum_{e\in E}\lambda_e ,
 \label{eq:intro-oracle}
\end{equation}
and exact recovery is the event that the number of errors is zero.

When the template is unknown, the expected number of errors on each closest
pair is multiplied by an explicit factor. For \(e=\{g,h\}\in E\), let
\[
 \bar\kappa_e=\tr\Big\{(PR_g-PR_h)\Big(n\sum_{u\in\grp}p_u(PR_u)^{\mathsf T}PR_u\Big)^{-1}(PR_g-PR_h)^{\mathsf T}\Big\},
\]
where \(\tr\) is the trace, \({}^{\mathsf T}\) is the transpose, and the inverse
exists under the assumptions of our main theorem. The quantity
\(\sigma^2\bar\kappa_e\) is the leading-order mean squared error of the
least-squares estimate of \(PR_gx-PR_hx\) when all labels are known. Our
main theorem covers template dimensions \(m\) up to a constant multiple of
\(n\). The theorem shows that, in the worst case over a class of templates
with closest pairs \(E\), the best possible probability of exact recovery
is \(\exp(-\Lambda_n)+o(1)\), where
\begin{equation}
 \Lambda_n=\sum_{e\in E}\lambda_e\,\exp(\bar\kappa_e/8).
 \label{eq:intro-price}
\end{equation}

We call the factor \(\exp(\bar\kappa_e/8)\) the \emph{price of learning}
the template on the pair \(e\). The price compares two expected numbers of
errors. Among the \(n\) observations, the oracle, which is told the
template, confuses the two labels in \(e\) \(\lambda_e\) times on average.
The best estimator that is not told the template confuses the two labels
\(\lambda_e\exp(\bar\kappa_e/8)\) times on average. A price of \(1\) means
that not knowing the template causes no additional errors in the limit, and
a price of \(2\) means twice as many errors. For example, when the labels
are equally likely signs \(\pm1\) and \(Y_i=g_ix+\sigma\varepsilon_i\) with
\(x\in\R^n\), the price is \(\exp(1/2)\approx1.65\), so not knowing \(x\)
leads to about \(65\%\) more errors on average. The price is larger when
the difference \(PR_gx-PR_hx\) is harder to estimate from the \(n\)
observations. The price does not depend on \(x\) or \(\sigma\), so the
price can be computed from \(P\), the matrices \(R_g\), the label
frequencies and \(n\) before any data are collected.

We also propose an estimator that achieves the best possible probability
\(\exp(-\Lambda_n)+o(1)\) in polynomial time. The only inputs are the
observations \(Y_1,\dots,Y_n\), the matrix \(P\) and the matrices \(R_g\).
The estimator starts from a rough guess of all labels and improves the
guess in rounds. In each round, the estimator treats the observations one
at a time. To update the label of \(Y_i\), the estimator sets \(Y_i\) aside
and estimates the template by least squares from the other \(n-1\)
observations and their current labels. Multiplying the estimated template
by \(PR_g\) gives an estimate of the projected mean of each label \(g\),
and \(Y_i\) receives the label whose estimated projected mean is closest.
Setting \(Y_i\) aside is important. If \(Y_i\) were used to estimate the
template, \(Y_i\) would pull the estimated mean of its current label toward
itself, and a wrong label would tend to stay. The estimator also makes one
adjustment to the distances. Some projected means are estimated less
accurately than others, for example because few observations carry the
label. The estimation error makes the squared distance from \(Y_i\) to such
a mean larger on average, even when the label is correct. The estimator
therefore subtracts from each squared distance the average amount that the
estimation error adds.

This paper makes four contributions. First, we determine the minimax risk
of exact recovery in the critical window when the template is unknown and
its dimension is at most proportional to \(n\)
(Theorem~\ref{cor:minimax}). Second, we propose trace-corrected
leave-one-out alignment (Algorithm~\ref{alg:main}), the estimator described
above, and prove that the estimator achieves the minimax risk without
knowing the template, the label frequencies or the noise level. Third, we
identify the price of learning the template, give the price in closed form
for binary signs and Gaussian mixtures, and derive guidelines for choosing
the signal strength, the number of observations and the algorithm
(Sections~\ref{sec:anatomy}--\ref{sec:guidelines}). Fourth, we check the theory in simulations and
in two applications, pilot-free detection at a large antenna array and
electron backscatter diffraction with acquired detector noise
(Section~\ref{sec:experiments}). In the simulations, the probability of
exact recovery agrees with the theory, and in both applications not knowing
the template lowers the probability of exact recovery.

\subsection{Relation to existing work}
\label{subsec:comparison}

Our minimax result refines the known first-order threshold for exact
recovery in Gaussian mixtures. X.~Chen and Yang~\cite{CY2021} and
Ndaoud~\cite{Ndaoud2022} determine the threshold up to a factor
\(1\pm\epsilon\). The critical window lies inside this factor, so the
first-order results do not determine the probability of exact recovery in
the critical window. We determine the probability in the critical window,
and we allow a projection and a general finite group. Our formulas agree
with two finer expressions in the earlier papers. For equally likely
components, our price of learning matches the second-order expansion of the
threshold in~\cite{CY2021}. For two symmetric components, our price matches
the effective signal-to-noise ratio with which~\cite{Ndaoud2022} describes
the misclassification rate. For clusters of unequal sizes, J.~Chen and
Yang~\cite{ChenYang2026} determine the minimax misclassification rate up to
a factor \(1+o(1)\) in the exponent, and their exponent already shows that
small clusters are harder to recover. Expanding their exponent for two
clusters in the critical window gives the same term \(\bar\kappa_e/8\) as our
price. The \(o(1)\) in the exponent is multiplied by a quantity of order
\(\log n\), so their result does not determine the probability of exact
recovery in the critical window.

A loss that the first-order threshold does not show has also been observed
in a model of binary survey responses with missing data. Wang, Li and
Xu~\cite{WangLiXu2026} prove that estimating the response probabilities
leaves the first-order threshold for exact recovery unchanged. In one of
their simulations, however, estimating the response probabilities lowers the
number of data sets with exact recovery from \(99\) to \(52\) out of
\(100\). They do not give a formula for the loss. For
model~\eqref{eq:model}, we give a formula and prove that no estimator has a
smaller loss in the worst case.

Our estimator extends existing iterative refinement methods by a trace
correction. Lloyd-type methods~\cite{LuZhou2016,GZ2022b} start from rough
labels and reassign each observation to the closest estimated center. For
two symmetric components, Ndaoud~\cite{Ndaoud2022} leaves out the
observation being reassigned and proves that the resulting iteration
reaches the first-order threshold. For binary signs, our refinement
coincides with Ndaoud's iteration, and we prove the stronger statement that
the refinement achieves the minimax risk in the critical window. For
general models, leaving out one observation is not enough, because the
projected means are estimated with unequal accuracy. We therefore add the
trace correction. The trace correction extends a known correction from
labeled to unlabeled data. For classification with labeled training data,
Chan and Hall~\cite{ChanHall2009} subtract from the squared distance to each
sample mean the average amount that the estimation error adds, and Aoshima
and Yata~\cite{AoshimaYata2014} extend the resulting classifier to several
classes. For Gaussian mixtures with correct labels, our trace correction is
the correction of~\cite{ChanHall2009} with a pooled noise estimate. We
extend the correction to projected means that share one template, and we
apply the correction repeatedly to estimated labels. J.~Chen and
Yang~\cite{ChenYang2026} subtract a similar term in the proof of their upper
bound for a semidefinite relaxation of \(k\)-means, but not in an algorithm.
The trace correction also serves the same purpose as the
correction that~\cite{PECOK2020,GiraudVerzelen2018} apply to the Gram
matrix in relaxations of \(k\)-means, which also removes a noise term that
grows with the dimension.

For multireference alignment, our results extend a known limit in the
critical window from a fixed to a growing signal length. In multireference
alignment, each observation is a noisy copy of one signal after an unknown
cyclic shift, which is model~\eqref{eq:model} without projection. When the
signal length is fixed, Zheng and Zhang~\cite{ZhengZhang2026} find the
limiting probability that the joint maximum likelihood estimator recovers
all shifts, and show that a semidefinite relaxation has the same limit. For
equally likely shifts, the limit equals the oracle probability, so learning the signal has no price. We show that the price
also vanishes when the signal length grows more slowly than \(n\), and that
the price can exceed one when the signal length is proportional to \(n\).
Two other results concern the first-order threshold, which our results
refine. Gao and Zhang~\cite{GZ2022b} obtain the minimax rate of the fraction
of misaligned shifts, and the exponent of the rate gives the first-order
threshold. Cifuentes and Li~\cite{CifuentesLi2026} show that a semidefinite
relaxation reaches the same threshold.

Our Poisson limit for the number of errors extends a known type of result
from a known to an unknown signal. Hu and Lu~\cite{HuLu2020} show
that the number of errors of a box-relaxation decoder is asymptotically
Poisson near the threshold for perfect recovery when the sensing matrix is
known. In our problem, the template is unknown, and every decision depends
on all other observations through the estimated template. We prove that the
number of errors is still asymptotically Poisson.

Orbit recovery studies the same model with a different goal, so its results
neither imply nor follow from ours. Orbit recovery estimates the template
up to the group action~\cite{BBSKNW2023}, also with a
projection~\cite{BKBE2026}, and treats the labels as nuisance parameters.
We recover the labels and treat the template as the nuisance parameter.

\subsection{Organization and notation}
\label{subsec:notation}

The paper first states the problem, then the method, and then the theory
and its practical use. Section~\ref{sec:setting} states the problem.
Section~\ref{sec:estimator} proposes the estimator.
Section~\ref{sec:general} gives the minimax risk, the price of learning and
the practical implications. Section~\ref{sec:experiments} reports the
numerical results, and Section~\ref{sec:discussion} discusses limitations
and future work. The supplement contains the proofs and the experimental
protocols.

We use the following notation. For vectors \(u\) and \(v\), \(\ip uv\) is the
inner product and \(\|v\|\) is the Euclidean norm. For a matrix \(A\),
\(A^{\mathsf T}\) is the transpose, \(\|A\|_\op\) is the operator norm,
\(\tr A\) is the trace, and \(\lambda_{\min}(A)\) is the smallest eigenvalue
when \(A\) is symmetric. The \(m\times m\) identity matrix is \(I_m\), and
\(N(\mu,\Sigma)\) is the Gaussian distribution with mean \(\mu\) and covariance
matrix \(\Sigma\). The smallest integer that is at least \(t\) is
\(\lceil t\rceil\).
The cardinality of a finite set \(S\) is \(\#S\). For a standard normal
variable \(Z\), \(\bPhi(t)=\Prb(Z>t)\). We write \(\Prb_x\) and
\(\E_x\) for probability and expectation under model~\eqref{eq:model} with
template \(x\). Limits are taken as
\(n\to\infty\).

\section{Problem formulation}
\label{sec:setting}
\label{sec:geometry-symmetries}
\label{sec:functionals}

We study two questions about recovering the labels \(g_1,\dots,g_n\) from
the observations \(Y_1,\dots,Y_n\) in model~\eqref{eq:model}.
\begin{enumerate}
\item[(Q1)] What is the smallest possible probability of failing to recover
all labels when the template is unknown, and how much larger is this
probability than when the template is known?
\item[(Q2)] Which polynomial-time estimator achieves the smallest possible
probability of failure?
\end{enumerate}
This section specifies the model, the meaning of failure and the range of
signal strengths in which the two questions have nontrivial answers.

\subsection{Observation model}

In model~\eqref{eq:model}, each observation is a noisy linear transformation
of one template, and the unknown label selects the transformation. The
matrices \(P\) and \(R_g\) are known. The template \(x\in\R^m\),
the label vector \(G=(g_1,\ldots,g_n)\in\grp^n\), the label frequencies
\(p=(p_u)_{u\in\grp}\) and the noise level \(\sigma\) are unknown. The
dimensions \(m\) and \(w\), the matrices and the template may depend on
\(n\).

The labels form a finite group \(\grp\) with \(N\ge2\) elements, that is, a
finite set with an associative multiplication, an identity element and an
inverse \(g^{-1}\) for every \(g\)~\cite{DummitFoote2004}. The orthogonal
matrices \(R_g\) respect the multiplication, \(R_gR_h=R_{gh}\) for all
\(g,h\in\grp\). For binary signs, \(\grp=\{+1,-1\}\) with ordinary
multiplication and \(R_g=gI_m\). For Gaussian mixtures and multireference
alignment, \(\grp\) is the cyclic group \(\Zint_K=\{0,1,\ldots,K-1\}\) with
addition modulo \(K\), and \(R_u\) shifts blocks or coordinates cyclically
by \(u\) positions. For imaging, \(\grp\) is a finite group of rotations of
\(\R^3\).

In the imaging applications, \(x\) is a physical object, \(R_g\) rotates the
object and \(P\) describes the instrument. In cryo-electron microscopy,
\(x\) is the three-dimensional density of a molecule written as a vector,
\(g_i\) is the orientation of the \(i\)th particle, and \(P\) projects the
rotated density along the electron beam onto a two-dimensional image. In
electron backscatter diffraction, \(R_{g_i}\) rotates the diffraction
pattern of the crystal by the orientation of grain \(i\), and \(P\) maps the
rotated pattern onto the flat detector.

All results use the following assumption.

\begin{assumption}[Model]
\label{as:model}
Model~\eqref{eq:model} satisfies the following two conditions.
\begin{enumerate}
\item[(i)] The labels \(g_1,\ldots,g_n\) are independent with distribution
\(p\) in
\[
 \Delta_\alpha=\Big\{p:\sum_up_u=1,\ \min_up_u\ge\alpha\Big\}
\]
for a constant \(\alpha>0\). The noise vectors
\(\varepsilon_1,\ldots,\varepsilon_n\) are independent \(N(0,I_w)\) vectors,
independent of the labels.
\item[(ii)] No nonzero \(v\in\R^m\) satisfies \(PR_gv=0\) for every
\(g\in\grp\).
\end{enumerate}
\end{assumption}

Condition~(i) ensures that every label appears in a positive fraction of the
observations, so every projected mean can be estimated. Condition~(ii) loses
no generality. If \(PR_gv=0\) for every \(g\), then \(x\) and \(x+v\) give
the same distribution of the observations, so we can restrict the template
to the orthogonal complement of all such \(v\).

\subsection{Exact recovery}
\label{sec:exact-recovery}

Labels can be recovered only up to relabelings that leave every projected
mean unchanged. For example, replacing every label \(g_i\) by \(g_ig_0\)
and the template \(x\) by \(R_{g_0}^{\mathsf T}x\), for a fixed
\(g_0\in\grp\), does not change any observation. A projection can create
further relabelings of this kind. Let \(\mathfrak S_{\grp}\) be the set of
permutations of \(\grp\). The \emph{indistinguishable relabelings} of a
template \(x\) are the permutations
\begin{equation}
 \Relx=\big\{\pi\in\mathfrak S_{\grp}:\ \exists x'\in\R^m:\
 PR_{\pi(g)}x'=PR_gx\text{ for every }g\big\}.
 \label{eq:observable-fibre}
\end{equation}
For \(\pi\in\mathfrak S_{\grp}\), let
\(\pi\circ G=(\pi(g_1),\ldots,\pi(g_n))\) be the label vector after applying
\(\pi\) to every label.

An \emph{estimator} \(\hat g\) is a function of the observations with values
in \(\grp^n\), and \(\hat g\) recovers the labels \emph{exactly} when
\(\hat g\in\RP(x)\circ G=\{\pi\circ G:\pi\in\RP(x)\}\). The \emph{risk} of
\(\hat g\) at \(x\) is the probability of failure,
\(\Prb_x\{\hat g\notin\RP(x)\circ G\}\). The \emph{minimax risk} over a
class \(\Theta\) of templates is the smallest worst-case risk,
\[
 \inf_{\hat g}\ \sup_{x\in\Theta}\Prb_x\{\hat g\notin\RP(x)\circ G\},
\]
where the infimum runs over all estimators, including randomized ones. An
estimator is \emph{minimax optimal} over \(\Theta\) if its worst-case risk
exceeds the minimax risk by at most \(o(1)\).

\subsection{Critical window and closest pairs}
\label{sec:window}

The two questions are nontrivial only in a narrow range of signal
strengths, the critical window. We measure the signal strength by the
smallest distance between two projected means,
\begin{equation}
 \dP(x)=\min_{g\ne h}\|PR_gx-PR_hx\|,
 \label{eq:K0}
\end{equation}
because the closest projected means cause most errors. For \(s\in\R\), let
\(\delta_n>0\) satisfy
\begin{equation}
 \frac{\delta_n^2}4=2\log n-\log\log n+s+o(1).
 \label{eq:window}
\end{equation}
A template \(x\) lies in the critical window when
\(\dP(x)^2/\sigma^2=\delta_n^2+o(1)\). As \(s\) increases from \(-\infty\) to
\(\infty\), the limiting minimax risk decreases from one to zero.

Several pairs of labels can attain the minimum in~\eqref{eq:K0}, and every
such pair contributes errors. The following assumption separates the set
\(E\) of closest pairs, which are at nearly the critical distance, from all
other pairs, which are farther apart by a constant factor.

\begin{assumption}[Geometry of the closest pairs]
\label{as:geometry}
For a nonempty set \(E\) of unordered pairs of distinct labels, constants
\(\kappa'\in(0,1)\) and \(C_D\ge1\), and a sequence \(\epsilon_n\to0\), the
template \(x\) satisfies the following two conditions.
\begin{enumerate}
\item[(i)] \(|\|PR_gx-PR_hx\|^2/\sigma^2-\delta_n^2|\le\epsilon_n\) for
\(\{g,h\}\in E\), and \(\|PR_gx-PR_hx\|/\sigma\ge(1+\kappa')\delta_n\)
for \(\{g,h\}\notin E\).
\item[(ii)] \(\max_{g\ne h}\|PR_gx-PR_hx\|/\sigma\le C_D\delta_n\).
\end{enumerate}
\end{assumption}

\section{Proposed estimator}
\label{sec:estimator}
\label{sec:algorithms}
\label{sec:score}
\label{sec:init}
\label{sec:init-guarantee}

We propose \emph{trace-corrected leave-one-out alignment},
Algorithm~\ref{alg:main}, which estimates all labels from the observations
and the known matrices \(P\) and \(R_u\). The algorithm has two stages. An
initializer finds coarse labels, of which a vanishing fraction is wrong. A
refinement then updates every label \(\lceil\log n\rceil\) times. The
initializer combines known clustering methods. The trace correction in the
refinement is known for classification with labeled
data~\cite{ChanHall2009}. To our knowledge, its use in an algorithm that
estimates the labels, and its form for a projected template, are new.

\subsection{Refinement}

The refinement corrects two biases of Lloyd's algorithm. Given current
labels \(\bh=(\bh_1,\dots,\bh_n)\in\grp^n\), a Lloyd
step~\cite{LuZhou2016} estimates the template by least squares and moves
each observation to the closest estimated projected mean,
\[
\bh_i\ \leftarrow\ \arg\min_{u\in\grp}\|Y_i-PR_u\hat x\|^2,
\qquad
\hat x=\arg\min_{z\in\R^m}\sum_{j=1}^n\|Y_j-PR_{\bh_j}z\|^2.
\]
We call the quantity that is minimized over \(u\) the \emph{score} of the
candidate label \(u\). If the template were known, the score would have
mean
\begin{equation}
\E_x\{\|Y_i-PR_ux\|^2\mid g_i\}=\|(PR_{g_i}-PR_u)x\|^2+\sigma^2w ,
\label{eq:score-known}
\end{equation}
which is smallest at the true label \(u=g_i\). We modify the Lloyd score so
that its mean equals the right side of~\eqref{eq:score-known} when the other
labels are correct and \(\sigma\) is known.

The first bias favors the current label, and we remove this bias by leaving
out one observation. The estimate \(\hat x\) uses \(Y_i\) itself with the
label \(\bh_i\), so the Lloyd score of \(\bh_i\) is too small, even when
\(\bh_i\) is wrong. We replace \(\hat x\) by the least-squares estimate
without observation \(i\),
\[
\hat x_{-i}
=S_{-i}^{-1}\sum_{j\ne i}(PR_{\bh_j})^{\mathsf T}Y_j,
\qquad
S_{-i}=\sum_{j\ne i}(PR_{\bh_j})^{\mathsf T}PR_{\bh_j}.
\]

The second bias favors labels whose projected means are estimated more
accurately, and we remove this bias by a trace correction. When the labels
\(\bh_j\), \(j\ne i\), are correct,
\begin{equation}
\E_x\{\|Y_i-PR_u\hat x_{-i}\|^2\mid G\}=\|(PR_{g_i}-PR_u)x\|^2+\sigma^2w
+\sigma^2\tr\big(PR_uS_{-i}^{-1}(PR_u)^{\mathsf T}\big).
\label{eq:score-mean}
\end{equation}
The last term is the variance of the estimated projected mean
\(PR_u\hat x_{-i}\). When \(m\) is proportional to \(n\), this term does not
vanish. When the term also depends on \(u\), it changes the comparison
between labels. We therefore subtract
\(\hat\sigma^2\tr(PR_uS_{-i}^{-1}(PR_u)^{\mathsf T})\), where \(\hat\sigma^2\)
estimates \(\sigma^2\).

The final score~\eqref{eq:tc-general} also contains the term
\(-2\hat\sigma^2\log\hat p(u)\), where \(\hat p(u)\) estimates the
frequency of label \(u\). This term favors frequent labels in the same
way as the MAP rule does when the template is known. Line~\ref{alg:l-freq}
of Algorithm~\ref{alg:main} estimates the label frequencies and the noise
level. The algorithm runs in polynomial time in \((n,m,w)\).

\begin{algorithm}[!htbp]
\small
\caption{Trace-corrected leave-one-out alignment}
\label{alg:main}
\begin{algorithmic}[1]
\Require observations \(Y_1,\dots,Y_n\in\R^w\); matrices \(P\) and \(R_u\), \(u\in\grp\)
\Ensure label vector \(\hat\bh\in\grp^n\)
\State \(\bh^{(0)}\gets\) coarse labels from the initializer\label{alg:l-init}
\For{\(t=0,\dots,\lceil\log n\rceil-1\)}\label{alg:l-ref}
 \State \(\bh\gets\bh^{(t)}\), \(S\gets\sum_j(PR_{\bh_j})^{\mathsf T}PR_{\bh_j}\) and \(S_{-i}\gets S-(PR_{\bh_i})^{\mathsf T}PR_{\bh_i}\) for \(i=1,\dots,n\)\label{alg:l-gram}
 \State \textbf{if} \(S\) or some \(S_{-i}\) is singular \textbf{then return} \(\hat\bh=\bh\)\label{alg:l-sing}
 \State \(\hat x\gets S^{-1}\sum_j(PR_{\bh_j})^{\mathsf T}Y_j\) and \(\hat x_{-i}\gets S_{-i}^{-1}\sum_{j\ne i}(PR_{\bh_j})^{\mathsf T}Y_j\) for \(i=1,\dots,n\)\label{alg:l-est}
 \State \(\hat p(u)\gets\frac{1+\#\{j:\bh_j=u\}}{n+N}\) for \(u\in\grp\), and \(\hat\sigma^2\gets\frac1{nw}\sum_j\|Y_j-PR_{\bh_j}\hat x\|^2\)\label{alg:l-freq}
 \State for \(i=1,\dots,n\), update the label of observation \(i\) by\label{alg:l-upd}
\begin{equation}
 \bh^{(t+1)}_i=\arg\min_{u\in\grp}\Big\{\|Y_i-PR_u\hat x_{-i}\|^2
 -\hat\sigma^2\tr\big(PR_uS_{-i}^{-1}(PR_u)^{\mathsf T}\big)-2\hat\sigma^2\log\hat p(u)\Big\}
 \label{eq:tc-general}
\end{equation}
\EndFor\label{alg:l-ref-end}
\State \Return \(\hat\bh=\bh^{(\lceil\log n\rceil)}\)
\end{algorithmic}
\end{algorithm}

\subsection{Initializer}

The initializer finds coarse labels without estimating the template, because
a least-squares estimate from a small subsample is too inaccurate when \(m\)
is proportional to \(n\). The initializer projects the observations onto
their leading principal components and clusters the projected observations
by single linkage, as Achlioptas and McSherry~\cite{AchlioptasMcSherry2005}
do. To prevent a few noisy observations from joining two clusters, the
initializer links only observations with many neighbors, as in
DBSCAN~\cite{EsterEtAl1996}. The initializer then assigns a group element to
each cluster by least squares. Section~\ref{gi:sec:init} of the supplement
gives the algorithm and proves that, uniformly over the class of templates
defined below, the fraction of wrong coarse labels tends to zero, up to one
relabeling.

\section{Theoretical results and practical implications}
\label{sec:general}

This section answers the two questions of Section~\ref{sec:setting}. The
minimax risk without the template is \(1-\exp(-\Lambda_n)+o(1)\), and
Algorithm~\ref{alg:main} achieves the minimax risk. The risk of the oracle
is \(1-\exp(-\Lambda^{\rm or})+o(1)\), and the two risks differ only through
the price of learning. Section~\ref{sec:guidelines} lists the practical
implications. Throughout, the group \(\grp\) and the label frequencies
\(p\) do not depend on \(n\).

\subsection{Benchmark with a known template}
\label{sec:oracle}

The oracle fails with probability \(1-\exp(-\Lambda^{\rm or})+o(1)\), and no
estimator that knows the template does better in the limit. The oracle is
the MAP rule that knows \(x\), \(p\) and \(\sigma\). Because the labels and
the noise are independent across observations, Bayes' rule shows that the
MAP rule decides each label from the corresponding observation alone,
\[
 \hat g_i^{\rm MAP}=\arg\min_{u\in\grp}
 \{\|Y_i-PR_ux\|^2-2\sigma^2\log p_u\},\qquad i=1,\ldots,n.
\]

\begin{proposition}[Oracle benchmark]
\label{rem:oracle}
Let Assumption~\ref{as:model} hold with \(p\in\Delta_\alpha\) independent
of \(n\), and let \(\delta_n\) satisfy~\eqref{eq:window}. Uniformly over
templates that satisfy Assumption~\ref{as:geometry} and over all
dimensions \(m\) and \(w\), the following hold.
\begin{enumerate}
\item[(a)] For every closest pair \(e=\{g,h\}\in E\), the expected number of
errors of the MAP rule on \(e\) satisfies
\[
 \E_x\#\{i:\{g_i,\hat g_i^{\rm MAP}\}=e\}=\lambda_e+o(1),
\]
where
\begin{equation}
 \lambda_e=\frac{\sqrt{p_gp_h}}{\sqrt\pi}\exp(-s/2).
 \label{eq:oracle-mean}
\end{equation}
\item[(b)] The MAP rule is asymptotically optimal for exact recovery,
\[
 \Prb_x\{\hat g^{\rm MAP}=G\}
 =\sup_{\hat g}\Prb_x\{\hat g\in\RP(x)\circ G\}+o(1)
 =\exp(-\Lambda^{\rm or})+o(1),
\]
where \(\Lambda^{\rm or}=\sum_{e\in E}\lambda_e\) and the supremum runs over
all estimators that know \((x,p,\sigma)\).
\end{enumerate}
\end{proposition}

Proposition~\ref{rem:oracle} extends standard results, and we use it only as
a benchmark. The MAP rule makes independent errors, each with probability of
order \(1/n\), so the Poisson limit follows from Le Cam's
inequality~\cite{LeCam1960}. The additional statement in part~(b) is that an
estimator gains nothing in the limit from being correct only up to a
relabeling in \(\RP(x)\).

\subsection{Conditions}
\label{sec:conditions}

The minimax result needs three conditions. The first bounds the matrices and
the dimensions, the second specifies the class of templates, and the third
is used only for the lower bound on the minimax risk.

The first condition ensures that the \(n\) observations determine the
template by least squares when the labels are known. The condition uses the
matrix
\[
 \Sigma_p=\sum_{u\in\grp}p_u(PR_u)^{\mathsf T}PR_u,
\]
for which \(\Sigma_p/\sigma^2\) is the Fisher information about \(x\) in one
observation with a known label.

\begin{assumption}[Matrices and dimensions]
\label{as:design}
There are constants \(C_P\ge1\), \(c_\Sigma>0\) and \(C_m\) such that
\[
 \|P\|_\op\le C_P,\qquad
 \lambda_{\min}(\Sigma_p)\ge c_\Sigma,\qquad
 m+w\le C_mn.
\]
\end{assumption}

\label{subsec:auto}
The second condition excludes templates that are close to having additional
indistinguishable relabelings. Let
\[
 \GP=\bigcap_{x\in\R^m}\RP(x)
\]
be the set of relabelings that are indistinguishable for every template.
Then \(\RP(x)=\GP\) for almost every \(x\), because for each
\(\pi\notin\GP\) the templates with \(\pi\in\RP(x)\) form a proper linear
subspace of \(\R^m\). The following assumption strengthens \(\RP(x)=\GP\) to
a uniform margin.

\begin{assumption}[Template class]
\label{as:class}
Let \(E\), \(\kappa'\), \(C_D\) and \(\epsilon_n\) be as in
Assumption~\ref{as:geometry}, and let \(c_\psi>0\) be a constant. The class
\(\Theta_n\) consists of the templates \(x\in\R^m\) that satisfy
Assumption~\ref{as:geometry} and the matching margin
\begin{equation}
 \inf_{\zeta\in\R^m}\max_{h\in\grp}\|PR_h\zeta-PR_{\pi^{-1}(h)}x\|/\sigma
 \ge c_\psi\delta_n\qquad\text{for every }\pi\notin\GP.
 \label{eq:matching-margin}
\end{equation}
\end{assumption}

The matching margin lets the initializer assign group elements to clusters.
The left side of~\eqref{eq:matching-margin} is zero for every
\(\pi\in\RP(x)\), so the matching margin implies \(\RP(x)=\GP\).

The third condition ensures that the class \(\Theta_n\) is large enough for
the template to be hard to learn. An estimator designed for a single
template achieves the oracle risk at that template, so a lower bound must
average over many templates. We average over the random template
\(\sigma z\) with \(z\sim N(0,\Omega_n)\).

\begin{assumption}[Prior-realizable class]
\label{as:prior}
There are a constant \(C_\Omega\) and a covariance matrix \(\Omega_n\) on
\(\R^m\) such that \(z\sim N(0,\Omega_n)\) satisfies the following
conditions.
\begin{enumerate}
\item[(P1)] For every \(\pi\in\GP\), the vector
\((PR_{\pi^{-1}(h)}z)_{h\in\grp}\) has the same distribution as
\((PR_hz)_{h\in\grp}\).
\item[(P2)] \(\|\Omega_n\|_\op\le C_\Omega\delta_n^2/n\) and
\(n\lambda_{\min}(\Omega_n)\to\infty\).
\item[(P3)] The random template \(\sigma z\) lies in \(\Theta_n\) with
probability tending to one.
\end{enumerate}
\end{assumption}

Conditions (P1) and (P2) can always be satisfied. Under
Assumption~\ref{as:design}, the covariance matrix
\(\Omega_n=\omega_n(\sum_u(PR_u)^{\mathsf T}PR_u)^{-1}\) with \(\omega_n\) of
order \(\delta_n^2/n\) satisfies (P1) and (P2). Condition (P1) makes the
prior invariant under the indistinguishable relabelings, and (P2) makes the
prior carry little information compared with the \(n\) observations.
Condition (P3) is a restriction on \(\Theta_n\) and has to be checked for
each model. For suitable constants, (P3) holds for binary signs, for two clusters and for
the projected rotations in Section~\ref{sec:binary}.

\subsection{Minimax risk}
\label{sec:minimax}

The following theorem is the main result of this paper, and to our knowledge
it is new. The theorem determines the smallest achievable risk without the template, and
shows that Algorithm~\ref{alg:main} achieves this risk.

\begin{theorem}[Minimax risk of exact recovery]
\label{cor:minimax}
Let Assumptions~\ref{as:model}, \ref{as:design} and~\ref{as:class} hold with
\(p\in\Delta_\alpha\) independent of \(n\), and let \(\hat\bh\) be the output
of Algorithm~\ref{alg:main}. Let
\begin{equation}
 \Lambda_n=\sum_{e\in E}\lambda_e\exp(\bar\kappa_e/8),\qquad
 \bar\kappa_e=\tr\big\{(PR_g-PR_h)(n\Sigma_p)^{-1}(PR_g-PR_h)^{\mathsf T}\big\},
 \label{eq:Lambda-general}
\end{equation}
where \(e=\{g,h\}\) in \(\bar\kappa_e\) and \(\lambda_e\) is given
in~\eqref{eq:oracle-mean}. Then the following hold.
\begin{enumerate}
\item[(a)] Uniformly over \(x\in\Theta_n\),
\(\Prb_x\{\hat\bh\in\RP(x)\circ G\}=\exp(-\Lambda_n)+o(1)\).
\item[(b)] If in addition Assumption~\ref{as:prior} holds, then
\[
 \inf_{\hat g}\ \sup_{x\in\Theta_n}\Prb_x\{\hat g\notin\RP(x)\circ G\}
 =1-\exp(-\Lambda_n)+o(1),
\]
where the infimum runs over all estimators, including randomized
estimators that use \(p\) and \(\sigma\). Therefore, \(\hat\bh\) is minimax
optimal.
\end{enumerate}
\end{theorem}

Theorem~\ref{cor:minimax} matters for practice in two ways. First, part~(a)
predicts the success probability of a method that can be run, so a user can
judge before an experiment whether all labels are likely to be recovered.
Second, part~(b) shows that no other method has a smaller worst-case risk
over \(\Theta_n\) in the limit, even a method that knows \(p\) and
\(\sigma\). A user who needs a
higher success probability must therefore change the experiment, not the
algorithm.

The proof of part~(a) shows that the errors of the initializer do not affect
the limit. With probability tending to one, the coarse labels are wrong for
at most a small constant fraction of the observations, up to one relabeling
in \(\GP\). From any such start, with probability tending to one, the output
of the \(\lceil\log n\rceil\) refinement steps is the same, up to the
relabeling. The number of errors in the output is asymptotically Poisson
with mean \(\Lambda_n\), and exact recovery is the event of no error.

When the template dimension grows more slowly than \(n\), not knowing the
template costs nothing in the limit.

\begin{corollary}[Small template dimension]
\label{cor:small-m}
Under the conditions of Theorem~\ref{cor:minimax}(a), if \(m/n\to0\), then
\(\Lambda_n=\Lambda^{\rm or}+o(1)\). Therefore, uniformly over
\(x\in\Theta_n\), the probability \(\Prb_x\{\hat\bh\in\RP(x)\circ G\}\)
equals the oracle probability \(\exp(-\Lambda^{\rm or})+o(1)\) of
Proposition~\ref{rem:oracle}.
\end{corollary}

Corollary~\ref{cor:small-m} extends a result of Zheng and
Zhang~\cite{ZhengZhang2026}. For equally likely cyclic shifts, no projection
and a fixed signal, they show that the joint maximum likelihood estimator
and its semidefinite relaxation achieve the oracle probability.
Corollary~\ref{cor:small-m} allows projections, general finite groups,
unequal label frequencies and a growing dimension \(m\), and the limit holds
uniformly over \(\Theta_n\).

\subsection{Price of learning}
\label{sec:anatomy}
\label{sec:price-def}
\label{def:price}

The price of learning compares the minimax risk with the oracle risk,
\[
 \text{oracle risk}=1-\exp(-\Lambda^{\rm or})+o(1),\qquad
 \text{minimax risk}=1-\exp(-\Lambda_n)+o(1).
\]
The two risks differ only through the factors \(\exp(\bar\kappa_e/8)\ge1\).
We call \(\exp(\bar\kappa_e/8)\) the \emph{price of learning on the pair}
\(e\), and we call \(\Lambda_n/\Lambda^{\rm or}\) the \emph{overall price of
learning}. The overall price is the average of the prices on the closest
pairs with weights \(\lambda_e/\Lambda^{\rm or}\).

The price on a pair \(e=\{g,h\}\) is determined by how accurately the
difference between the two projected means can be estimated. Suppose that all
labels are known, and let \(\hat x\) be the least-squares estimate of \(x\).
The covariance matrix of \(\hat x\) is \(\sigma^2S^{-1}\) with
\(S=\sum_j(PR_{g_j})^{\mathsf T}PR_{g_j}\), and \(S\) is close to
\(n\Sigma_p\). Therefore,
\[
 \E_x\{\|(PR_g-PR_h)(\hat x-x)\|^2\mid G\}
 =\sigma^2\tr\big\{(PR_g-PR_h)S^{-1}(PR_g-PR_h)^{\mathsf T}\big\}
 \approx\sigma^2\bar\kappa_e ,
\]
so \(\bar\kappa_e\) is the mean squared error of the estimated difference in
units of \(\sigma^2\).

The price can be offset by a stronger signal. Since every \(\lambda_e\) is
proportional to \(\exp(-s/2)\), multiplying the expected number of errors by
\(\Lambda_n/\Lambda^{\rm or}\) has the same effect as lowering \(s\) by
\(2\log(\Lambda_n/\Lambda^{\rm or})\). Therefore, an estimator without the
template reaches the success probability of the oracle when
\(\dP^2/(4\sigma^2)\) is larger by \(2\log(\Lambda_n/\Lambda^{\rm or})\).
When \(\bar\kappa_e\) has the same value \(\bar\kappa\) for every closest
pair, the increase is \(\bar\kappa/4\).

\subsection{Price of learning in three models}
\label{sec:binary}

The price of learning has a simple closed form for binary signs, Gaussian
mixtures and projected rotations by \(90\) degrees. Binary signs describe
the pilot-free detection problem of Section~\ref{sec:application}, and
two-component Gaussian mixtures describe the diffraction study of
Section~\ref{sec:ebsd-robust}. The projected rotations are the simplest model
with a projection that discards part of the template.

\begin{example}[Binary signs]
\label{subsec:binary-signs}
Consider \(Y_i=g_ix+\sigma\varepsilon_i\) with \(x\in\R^m\) and equally likely
signs \(g_i\in\{+1,-1\}\), so \(P=I_m\) and \(R_{\pm1}=\pm I_m\). Since
\(PR_{+1}-PR_{-1}=2I_m\) and \(\Sigma_p=I_m\), the only pair \(e\) has
\(\bar\kappa_e=4m/n\), and the price of learning is \(\exp\{m/(2n)\}\).
\end{example}

\begin{corollary}[Binary signs]
\label{cor:binary}
Consider the binary sign model of Example~\ref{subsec:binary-signs} under
Assumption~\ref{as:model}, and let \(m/n\to\gamma\in(0,\infty)\). Let
\(\Theta_n\) be the class of Assumption~\ref{as:class} with
\(E=\{\{+1,-1\}\}\), \(\epsilon_n\ge n^{-1/4}\) and \(C_D\) large enough.
Then the minimax risk of exact recovery over \(\Theta_n\) tends to
\(1-\exp[-\exp\{-(s-\gamma)/2\}/(2\sqrt\pi)]\), and Algorithm~\ref{alg:main}
achieves the limit.
\end{corollary}

\begin{figure}[!ht]
\centering
\includegraphics[width=.78\linewidth]{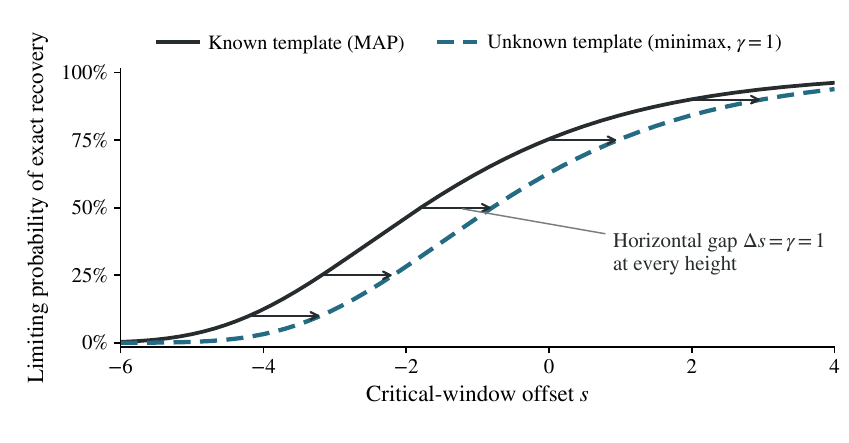}
\caption{Limiting probability of recovering all binary signs up to a common
sign, for \(\gamma=1\). The expected number of errors is \(\exp(-s/2)/(2\sqrt\pi)\)
with a known template and \(\exp\{-(s-\gamma)/2\}/(2\sqrt\pi)\)
with an unknown template. The horizontal distance between the two curves
is \(\gamma=1\) at every height, and the arrows mark this distance.}
\label{fig:binary-window}
\end{figure}

Corollary~\ref{cor:binary} shows that, for every target probability of exact
recovery, \(\|x\|^2/\sigma^2\) must be larger by \(\gamma\) when
\(x\) is unknown. The reason is that \(s\) enters the limit only through
\(s-\gamma\). In Figure~\ref{fig:binary-window}, the curve for an unknown
template is the curve for a known template shifted to the right by
\(\gamma\).

To our knowledge, the limit in Corollary~\ref{cor:binary} is new. The limit
strengthens a first-order result of Ndaoud~\cite{Ndaoud2022}. When the signs are known to
be equally likely, the trace correction and the frequency term are the same
for both labels, and the refinement of Algorithm~\ref{alg:main} reduces to
\begin{equation}
 \bh^{(k+1)}_i=\operatorname{sign}\Big(\sum_{j\ne i}\ip{Y_i}{Y_j}\bh^{(k)}_j\Big).
 \label{eq:hollow}
\end{equation}
Here \(\bh^{(k)}\) is the label vector after \(k\) updates.
We call~\eqref{eq:hollow} the hollow-Gram update, because it uses the Gram
matrix \((\ip{Y_i}{Y_j})_{i,j}\) without the diagonal.
Ndaoud~\cite[eq.~(15)]{Ndaoud2022} proposed the update and proved that it
reaches the first-order threshold. The shift by \(\gamma\) agrees with the
effective signal-to-noise ratio in~\cite[eq.~(8)]{Ndaoud2022}. With
\(n-1\) in place of \(n\), this ratio is
\(r_n=(\|x\|^2/\sigma^2)/\{\|x\|^2/\sigma^2+m/(n-1)\}^{1/2}\), and
\(r_n^2=2\log n-\log\log n+(s-\gamma)+o(1)\).

\begin{example}[Gaussian mixtures]
\label{ex:mixture}
Consider \(Y_i=\mu_{g_i}+\sigma\varepsilon_i\in\R^w\) with \(K\) unknown
centers \(\mu_1,\ldots,\mu_K\) and \(\grp=\Zint_K\). The template
\(x=(\mu_1,\ldots,\mu_K)\) stacks the centers, so \(m=Kw\). The matrix
\(R_u\) permutes the \(K\) blocks of \(x\) cyclically, and \(P\) keeps the
first block, so that \(PR_ux=\mu_u\) after relabeling the components. The
matrix \(\Sigma_p\) is block diagonal with blocks \(p_uI_w\), so
\(\bar\kappa_e=(w/n)(1/p_g+1/p_h)\) for \(e=\{g,h\}\). With equal
frequencies, \(\bar\kappa_e=2Kw/n\), and the price of learning is
\(\exp\{Kw/(4n)\}\).
\end{example}

\begin{corollary}[Two clusters]
\label{cor:two-cluster}
Consider the Gaussian mixture of Example~\ref{ex:mixture} with \(K=2\) under
Assumption~\ref{as:model}, with \(p=(p_1,p_2)\) independent of \(n\) and
\(w/n\to\beta\in(0,\infty)\). Let \(\Theta_n\) be the class of
Assumption~\ref{as:class} with \(E=\{\{1,2\}\}\), \(\epsilon_n\ge n^{-1/4}\)
and \(C_D\) large enough. Let \(\kappa=\beta/(p_1p_2)\), and let
\(\Lambda^{\rm or}\) be as in Proposition~\ref{rem:oracle}. Then the
minimax risk of exact recovery over \(\Theta_n\) tends to
\(1-\exp\{-\Lambda^{\rm or}\exp(\kappa/8)\}\), and
Algorithm~\ref{alg:main} achieves the limit.
\end{corollary}

Corollary~\ref{cor:two-cluster} shows that unequal label frequencies raise
the price of learning. J.~Chen and Yang~\cite{ChenYang2026} show the
corresponding effect of unequal cluster sizes on the exponent of the
misclassification rate. To our knowledge, the limit of the minimax risk in
the critical window is new. The price
\(\exp(\kappa/8)\) increases as \(p_1p_2\) decreases, because the center of
the smaller cluster is estimated from fewer observations. At \(\beta=1\),
the price is \(1.65\) for \(p_1=0.5\) and \(2.67\) for \(p_1=0.85\). For
\(p_1=p_2\), the limit is the limit in Corollary~\ref{cor:binary} with
\(\gamma=\beta\).

\begin{example}[Projected rotations]
\label{ex:c4}
Consider the group \(\grp=\Zint_4\) and a template
\(x=(x_1,x_2)\) with \(x_1,x_2\in\R^k\), so \(m=2k\). The matrix \(R_u\) rotates each
pair \((x_{1j},x_{2j})\) of the \(j\)th coordinates of \(x_1\) and \(x_2\) by \(90u\) degrees, and \(P\) keeps the
first coordinate of each pair. Then \(PR_ux=x_1,-x_2,-x_1,x_2\) for
\(u=0,1,2,3\). When \(x_1\perp x_2\) and \(\|x_1\|=\|x_2\|\), the closest
pairs are \(\{0,1\}\), \(\{1,2\}\), \(\{2,3\}\) and \(\{3,0\}\). The matrix
\(\Sigma_p\) is block diagonal, so every closest pair has
\[
 \bar\kappa_e=\frac kn\Big(\frac1{p_0+p_2}+\frac1{p_1+p_3}\Big).
\]
With equal frequencies, the price of learning is \(\exp\{k/(2n)\}\). We call
this model projected \(C_4\). Section~\ref{sec:supp-c4} of the supplement
shows that Theorem~\ref{cor:minimax} applies when \(k/n\) has a positive
limit.
\end{example}

\subsection{Practical implications}
\label{sec:guidelines}

The theory gives five guidelines for experiments in which all labels have to
be correct.

The first guideline concerns the choice between learning the template and
measuring the template separately. When \(m\) is much smaller than \(n\),
Corollary~\ref{cor:small-m} shows that a separate measurement, such as pilot
symbols or a reference pattern, does not raise the limiting probability of
exact recovery. When \(m\) is comparable to \(n\), a separate measurement can
reduce the expected number of errors by at most a factor equal to the overall price
\(\Lambda_n/\Lambda^{\rm or}\). Computing the price shows whether the
measurement is worth the cost.

The second guideline gives the signal strength needed to compensate for an
unknown template. If a target success probability is reached with a known
template at some value of \(\dP^2/(4\sigma^2)\), then the same target is
reached with an unknown template when \(\dP^2/(4\sigma^2)\) is larger by
\(2\log(\Lambda_n/\Lambda^{\rm or})\). For binary signs, the increase is
\(m/n\).

The third guideline gives the number of observations that keeps the price
small. For a Gaussian mixture with \(K\) equally likely components in
\(\R^w\) and any \(\tau>0\), the price is at most \(1+\tau\) when
\(n\ge Kw/\{4\log(1+\tau)\}\). For example, a price of at most \(1.1\) needs
\(n\ge2.63\,Kw\). For other models, the price follows
from~\eqref{eq:Lambda-general} with the known matrices \(P\) and \(R_u\) and assumed
label frequencies.

The fourth guideline is to collect more observations of rare labels that
belong to a closest pair. In a Gaussian mixture,
\(\bar\kappa_e=(w/n)(1/p_g+1/p_h)\) is dominated by the rarer label of the
pair, so additional observations of the rarer label lower the price most.

The fifth guideline is to use both corrections of Algorithm~\ref{alg:main}
when \(m\) is comparable to \(n\). For a pair \(e=\{g,h\}\), let
\[
 \bar c_e=\big|\tr\{PR_h(n\Sigma_p)^{-1}(PR_h)^{\mathsf T}\}
 -\tr\{PR_g(n\Sigma_p)^{-1}(PR_g)^{\mathsf T}\}\big| .
\]
Section~\ref{gd:sec:genie} of the supplement shows that, when the other
labels are correct, omitting the trace correction multiplies the expected
number of errors on \(e\) by \(\cosh(\bar c_e/4)\). For two clusters with
\(p_1=0.85\) and \(w=n\), this factor is \(2.1\). When \(\bar c_e=0\), as
for equally likely clusters, the trace correction has no effect, and leaving
out one observation is sufficient.

\section{Numerical results}
\label{sec:experiments}

The experiments support three conclusions. First, the theory predicts the
probability of exact recovery at moderate \(n\), and Algorithm~\ref{alg:main}
achieves the predicted probability. Second, a pilot-free receiver based on
Algorithm~\ref{alg:main} needs less energy than pilot-based receivers when
the number of antennas is at least about half the block length. Third, not knowing
the template also lowers the probability of exact recovery when the noise
comes from a real detector. In this section, the \emph{success probability}
is the probability of exact recovery, and the \emph{success frequency} is
the fraction of simulated data sets in which all labels are recovered.

\subsection{Simulations in the critical window}
\label{sec:exp-critical-window}

The simulations test whether the theory, which holds as \(n\to\infty\),
describes the success probability at moderate \(n\). The main finding is
that Algorithm~\ref{alg:main} succeeds as often as the theory predicts. In
Tables~\ref{tab:binary}--\ref{tab:projected}, the success frequency of
Algorithm~\ref{alg:main} is within \(0.01\) of the success frequency of the
same rule computed with the true labels of the other observations, and
within \(0.045\) of a finite-\(n\) version of the theoretical formula.
Therefore, almost the entire gap between the oracle and
Algorithm~\ref{alg:main} is the price of learning the template.

We compare three rules to separate the price of learning from other
errors. The oracle is the MAP rule, which knows the template. The
\emph{true-labels rule} minimizes the score~\eqref{eq:tc-general} computed
with the true labels of the other observations and the true \(\sigma\) and
\(p\). The \emph{data-driven rule} is Algorithm~\ref{alg:main}, which
estimates all of these quantities. The gap between the oracle and the
true-labels rule is due to estimating the template, and the gap between the
true-labels rule and the data-driven rule is due to estimating the labels,
\(\sigma\) and \(p\).

The finite-\(n\) version of the theoretical formula is more accurate than
the limit at moderate \(n\). The formula is
\[
 \Prb\{\text{exact recovery}\}\approx\exp\Big\{-\sum_{(g,h)}n_g\bPhi(r_{gh})\Big\},
 \qquad
 r_{gh}=\frac{\delta_n^2+2\log(p_g/p_h)}{2\sqrt{\delta_n^2+\bar\kappa_e}},
\]
where the sum runs over both orders \((g,h)\) of each pair \(e\in E\), and
\(n_g\) is the number of observations with label \(g\). The term
\(n_g\bPhi(r_{gh})\) approximates the expected number of observations with
label \(g\) that are assigned to \(h\). The sum equals \(\Lambda_n+o(1)\),
so the formula agrees with Theorem~\ref{cor:minimax} in the limit. In the
tables, ``limit'' is the limit of \(\exp(-\Lambda_n)\).

In these experiments, the refinement starts from simpler coarse labels than
the labels of our initializer, whose tuning constants are designed for very
large \(n\). The binary and two-cluster experiments use a spectral start,
the signs of the projections of the observations onto the leading principal
component. The projected experiments start from the true labels after replacing about
\(10\%\) of the labels at random. As explained after Theorem~\ref{cor:minimax}, the output
of the refinement does not depend on the start when the start is close
enough to the true labels. Section~\ref{sec:supp-new-numerics} of the
supplement gives the protocols.

\begin{table}[t]
\centering\small
\caption{Binary model with \(n=500\), \(s=0\), \(\gamma=m/(n-1)\) and
\(300\) trials. The ratio \(r_n\) is defined after~\eqref{eq:hollow}. Standard
errors are at most \(0.029\).}
\label{tab:binary}
\begin{tabular}{@{}lccccc@{}}
\toprule
\(\gamma\) & oracle & true labels & data-driven & finite-\(n\) \(\exp\{-n\bPhi(r_n)\}\) & limit\\
\midrule
0.25 & 0.760 & 0.753 & 0.753 & 0.724 & 0.726\\
1    & 0.710 & 0.587 & 0.587 & 0.629 & 0.628\\
4    & 0.727 & 0.233 & 0.237 & 0.251 & 0.124\\
\bottomrule
\end{tabular}
\end{table}

\begin{table}[t]
\centering\small
\caption{Refinements from the same spectral start in the binary model,
with \(n=400\), \(s=0\) and \(400\) trials. Standard errors are at most
\(0.025\).}
\label{tab:refinements}
{\footnotesize\setlength{\tabcolsep}{4pt}\begin{tabular}{@{}lccccc@{}}
\toprule
\(\gamma\) & spectral sign & Lloyd (self-term kept) & hollow Gram (Ndaoud) & true labels & finite-\(n\)\\
\midrule
1 & 0.608 & 0.608 & 0.627 & 0.627 & 0.629\\
4 & 0.217 & 0.217 & 0.270 & 0.273 & 0.256\\
\bottomrule
\end{tabular}}
\end{table}

The success probability falls as the dimension grows when the template is
unknown, but not when the template is known. Table~\ref{tab:binary} shows
this effect for binary signs, as Corollary~\ref{cor:binary} predicts. When
\(\gamma\) increases from \(0.25\) to \(4\), the success frequency of the
data-driven rule falls from \(0.753\) to \(0.237\), while the oracle stays
between \(0.710\) and \(0.760\). At \(\gamma=4\), the finite-\(n\) formula
gives \(0.251\) and the limit gives \(0.124\), so the finite-\(n\) formula
should be used when \(\gamma\) is large.

Leaving out the observation being updated is necessary in high dimension.
In Table~\ref{tab:refinements}, all refinements begin with the same spectral
start. At \(\gamma=4\), the hollow-Gram update~\eqref{eq:hollow}, which
leaves out the observation, succeeds in \(27.0\%\) of trials. Lloyd's
update, which keeps the observation, succeeds in \(21.7\%\), the same as the
spectral start without any refinement.

\begin{table}[t]
\centering\small
\caption{Two-cluster mixture with \(n=1000\), \(p_1=0.85\),
\(\|\mu_1-\mu_2\|/\sigma=6.6\) and \(400\) trials per column. Theoretical values
are in parentheses. Standard errors are at most \(0.025\).}
\label{tab:unbalanced}
{\footnotesize\setlength{\tabcolsep}{4pt}\begin{tabular}{@{}lcccc@{}}
\toprule
& \multicolumn{2}{c}{\(w=1000\)} & \multicolumn{2}{c}{\(w=500\)}\\
\cmidrule(lr){2-3}\cmidrule(l){4-5}
rule & true labels & data-driven & true labels & data-driven\\
\midrule
known-means oracle & \multicolumn{2}{c}{0.715 (0.715)} & \multicolumn{2}{c}{0.733 (0.715)}\\
Lloyd / \(k\)-means refinement (no leave-one-out) & -- & 0.070 & -- & 0.420\\
leave-one-out plug-in (naive) & 0.287 (0.275) & 0.287 & 0.515 (0.530) & 0.515\\
leave-one-out, trace-corrected & 0.443 (0.436) & 0.440 & 0.565 (0.580) & 0.565\\
\midrule
gain from the trace correction & \multicolumn{2}{c}{\(0.155\pm0.029\)} & \multicolumn{2}{c}{\(0.050\pm0.022\)}\\
\bottomrule
\end{tabular}}
\end{table}

The trace correction is necessary when the label frequencies are unequal
and the dimension is comparable to \(n\). In Table~\ref{tab:unbalanced}, two
clusters have frequencies \(0.85\) and \(0.15\). At \(w=n=1000\), the trace
correction raises the success frequency of the leave-one-out rule from
\(0.287\) to \(0.440\), and Lloyd's update, which uses neither correction,
succeeds in only \(0.070\) of trials. Without the trace correction, the
rule favors the larger cluster, whose center is estimated more accurately.
The price of learning is also visible. At \(w=500\), the data-driven rule
succeeds in \(56.5\%\) of trials, compared with \(73.3\%\) for the oracle.

\begin{table}[t]
\centering\small
\caption{Projected \(C_4\) with \(n=1000\) and \(k=500\), and projected
\(\Zint_3\) with a random projection, \(n=600\), \(m=240\) and \(w=120\), at
\(s=0\). The columns ``tc'' and ``naive'' are with and without the trace
correction. Each entry uses \(600\) trials, or \(200\) for nonuniform
\(C_4\) and the data-driven \(\Zint_3\) columns. Standard errors are at most
\(0.036\).}
\label{tab:projected}
{\footnotesize\setlength{\tabcolsep}{4pt}\begin{tabular}{@{}lcccccc@{}}
\toprule
& & \multicolumn{2}{c}{true labels} & \multicolumn{2}{c}{data-driven} & theory\\
\cmidrule(lr){3-4}\cmidrule(lr){5-6}\cmidrule(l){7-7}
\(p\) & oracle & tc & naive & tc & naive & tc / naive\\
\midrule
\multicolumn{7}{@{}l}{\emph{Projected \(C_4\)}}\\
\((.25,.25,.25,.25)\) & 0.557 & 0.503 & 0.503 & 0.502 & 0.502 & 0.480 / 0.480\\
\((.4,.1,.4,.1)\) & 0.650 & 0.495 & 0.465 & 0.500 & 0.460 & 0.517 / 0.489\\
\midrule
\multicolumn{7}{@{}l}{\emph{Projected \(\Zint_3\), random \(P\)}}\\
\((.5,.3,.2)\) & -- & 0.482 & 0.482 & 0.490 & -- & 0.446 / 0.445\\
\bottomrule
\end{tabular}}
\end{table}

The theory remains accurate when a projection discards part of the
template. Table~\ref{tab:projected} reports projected \(C_4\) from
Example~\ref{ex:c4} and a model with \(\grp=\Zint_3\) and a random matrix
\(P\). In both models, the data-driven rule agrees with the true-labels rule
to within \(0.01\). The trace correction makes little difference here, as the
theory predicts. The trace terms \(\tr(PR_uS_{-i}^{-1}(PR_u)^{\mathsf T})\) are
equal for uniform projected \(C_4\) and nearly equal for \(\Zint_3\). For
nonuniform projected \(C_4\), the predicted gain is \(0.028\), which is too
small to detect with \(200\) trials.

\subsection{Pilot-free multi-antenna detection}
\label{sec:application}

This experiment asks whether a receiver with many antennas can decode a
short block of symbols without pilot symbols, that is, without known symbols
sent to estimate the channel. The answer is yes when \(2N_{\rm r}\), twice the number of antennas, is at
least the block length. Algorithm~\ref{alg:main} then decodes the
whole block with \(1.6\) to \(2.4\)~dB less energy than the best pilot-based
receiver, and theory predicts the performance of Algorithm~\ref{alg:main} to
within \(0.1\)~dB.

Pilot-free detection is the binary sign model of
Example~\ref{subsec:binary-signs}, with the channel as the template. In a
block of \(n\) symbols, a receiver with \(N_{\rm r}\) antennas observes
\begin{equation}
 y_k=h\,b_k+z_k,\qquad k=1,\dots,n,
 \label{eq:simo}
\end{equation}
where \(h\in\mathbb C^{N_{\rm r}}\) is the unknown channel,
\(b_k\in\{\pm1\}\) are the symbols, and \(z_k\) is complex Gaussian noise
with variance \(N_0\) per antenna. Stacking real and imaginary parts gives
binary signs in dimension \(m=2N_{\rm r}\). One reference symbol determines
the global sign. We write \(\mathrm{SNR}=\|h\|^2/N_0\) for the signal-to-noise ratio and
\(\gamma_n=2N_{\rm r}/(n-1)\). Base stations with tens to hundreds of
antennas~\cite{LarssonEtAl2014} and short packets of a few hundred
symbols~\cite{DurisiKochPopovski2016,Ostman2019} give \(\gamma_n\) of order
one, which is the regime in which the price of learning exceeds one. The
finite-\(n\) formula of Section~\ref{sec:exp-critical-window} becomes
\begin{equation}
 \Prb\{\hat \bh=\pm b\}\approx\exp\{-n\bPhi(r_n)\},\qquad
 r_n=\frac{2\,\mathrm{SNR}}{\sqrt{2\,\mathrm{SNR}+\gamma_n}},
 \label{eq:simo-law}
\end{equation}
where \(b=(b_1,\dots,b_n)\).

Our analysis adds the block success probability without channel knowledge to
existing results. We call the probability that all symbols of a block are
decoded correctly the \emph{block success}. For a known channel, Hu and
Lu~\cite{HuLu2020} give the limiting distribution of the number of symbol
errors of a related decoder. For coded transmission, \"Ostman et
al.~\cite{Ostman2019} compare pilot-assisted and noncoherent transmission of
short packets. We consider uncoded transmission with an unknown channel.

We compare four types of receivers. Our receiver is Algorithm~\ref{alg:main}
with a spectral start, and it knows neither \(h\) nor \(N_0\). The coherent
receiver knows \(h\) and is the oracle. Other blind receivers, which also do
not know \(h\), use the spectral start alone, Lloyd's update or a soft
expectation--maximization (EM) iteration. Pilot receivers estimate \(h\) by
least squares from \(L\) additional known symbols.
Section~\ref{sec:supp-application} of the supplement gives the protocols
and further tables.

\begin{figure}[t]
\centering
\includegraphics[width=.925\textwidth]{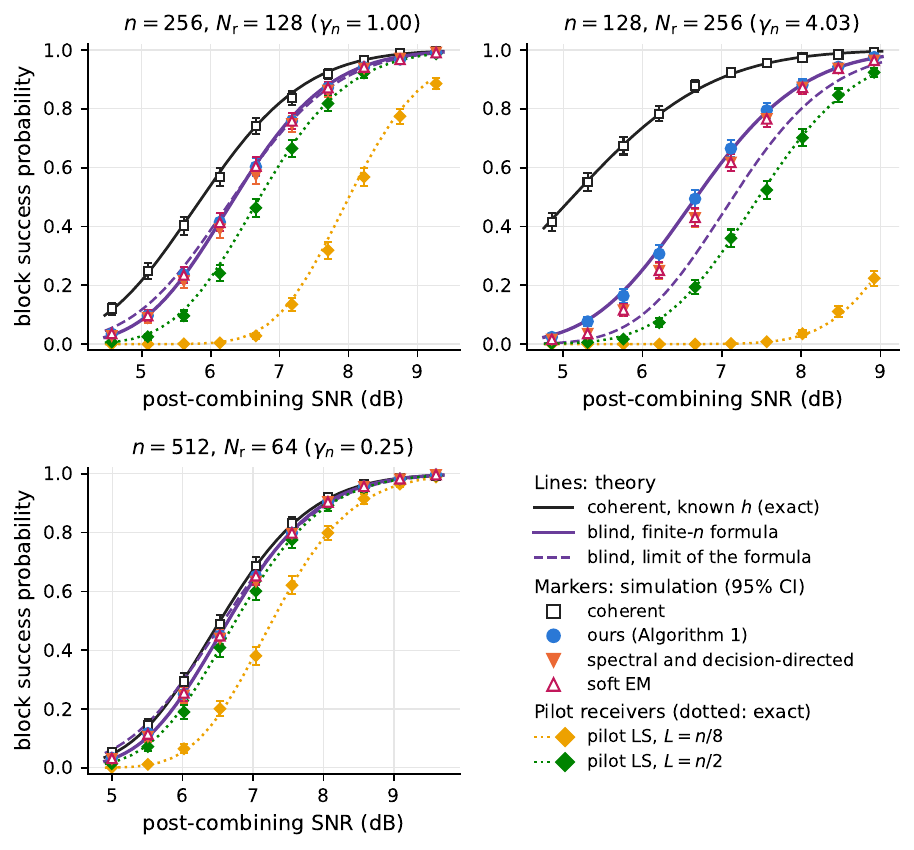}
\caption{Pilot-free detection with the binary symbols of~\eqref{eq:simo}, called binary
phase-shift keying (BPSK). Block success probability against
SNR for \((n,N_{\rm r})=(256,128)\), \((128,256)\) and \((512,64)\).
Markers show simulated receivers with \(95\%\) intervals over \(1000\)
blocks. Lines show the theoretical success of the coherent receiver, the
finite-\(n\) formula, the limit from Corollary~\ref{cor:binary} and the
pilot receivers with \(L=n/8\) and \(L=n/2\) extra symbols.}
\label{fig:simo-sweep}
\end{figure}

The finite-\(n\) formula~\eqref{eq:simo-law} predicts the block success of
our receiver. In every panel of Figure~\ref{fig:simo-sweep}, the SNR at which
our receiver reaches \(90\%\) block success differs from the
formula by at most \(0.1\)~dB. The formula is also accurate on a grid of
twelve pairs \((n,N_{\rm r})\), for four-phase symbols and under Rayleigh
fading. The limit from Corollary~\ref{cor:binary} is less accurate than the
formula when \(\gamma_n\approx4\).

Not knowing the channel costs little in SNR but much in block success. At
\(n=128\), \(N_{\rm r}=256\) and an SNR of \(6.95\)~dB, the block success is
\(0.58\) for our receiver and \(0.89\) for the coherent receiver. By
Corollary~\ref{cor:binary}, no blind receiver has a higher worst-case block
success in the limit. In the simulations, our receiver matches or exceeds
the other blind receivers up to simulation error.

Sending pilots is less efficient than blind detection when
\(\gamma_n\ge1\). In every panel of Figure~\ref{fig:simo-sweep}, the pilot
receiver with \(n/2\) additional pilots succeeds less often than our
receiver. The reason is that, in our receiver, every symbol helps to
estimate the channel for all other symbols, so a pilot receiver needs about
\(n-1\) additional pilots to match our receiver. When the energy of the
pilots and of the reference symbol is counted, the theoretical formulas give
a saving of \(1.6\) to \(2.4\)~dB for our receiver at \(90\%\) block success,
compared with the best number of pilots. The model has no channel
coding, so the conclusion applies to uncoded short blocks, and coded
transmission needs a separate analysis.

\subsection{Diffraction patterns with acquired detector noise}
\label{sec:ebsd-robust}

This experiment tests whether the price of learning persists when the noise
is not Gaussian. The result is that not knowing the template lowers the
success frequency in all six settings that we tested with real detector
noise. The question matters because exact recovery fails as soon as one
observation is misclassified, so the success probability is sensitive to the
tails of the noise distribution.

The data combine simulated templates with real noise from electron
backscatter diffraction (EBSD). The two templates \(\mu_1\) and \(\mu_2\) are
physics-simulated diffraction patterns of two crystal orientations that
differ by \(2\) degrees. The observations are \(Y_i=a\,\mu_{g_i}+\xi_i\) with
\(g_i\in\{1,2\}\) and a fixed amplitude \(a>0\), so the model is the
two-component mixture of Corollary~\ref{cor:two-cluster}. The noise vectors
\(\xi_i\) are drawn from measured residual patterns of a public EBSD data
set~\cite{Anes2019}, after a linear transformation that makes the covariance
matrix of the noise close to the identity. For comparison, we repeat each setting with Gaussian
noise. Section~\ref{sec:supp-ebsd-semisynthetic} of the supplement gives
the setup, and Table~\ref{tab:supp-ebsd} of the supplement gives all
results.

The Gaussian theory describes the loss from not knowing the template
approximately, even with real noise. With Gaussian noise, the success
frequency is within \(0.02\) of the finite-\(n\) formula in every setting.
With real noise, the success frequency of the known-template rule is lower
than with Gaussian noise. The real noise has heavier tails and is not exactly
white, and both properties violate the assumptions of the theory. We
therefore adjust the separation in the formula to match the success
frequency of the known-template rule, and then predict the success
probability with unknown templates. The observed success frequency lies in
the \(95\%\) band of the prediction in four of six settings.

The two corrections of Algorithm~\ref{alg:main} matter more with unequal
label frequencies than with equal label frequencies, also with real noise.
With \(p_1=0.8\), Algorithm~\ref{alg:main} succeeds in \(66\%\) and
\(71\%\) of trials in the two settings, while Lloyd's update succeeds in
\(10\%\) and \(36\%\).

\section{Discussion}
\label{sec:discussion}

Not knowing a high-dimensional template has an explicit cost for exact
recovery of the labels. In the critical window, the expected number of
errors on each closest pair \(e\) is multiplied by the price of learning
\(\exp(\bar\kappa_e/8)\), and no estimator does better in the worst case.
Trace-corrected leave-one-out alignment achieves the minimax risk without
knowing the template, the label frequencies or the noise level. The
first-order threshold does not show the price. The price tends to one when
\(m/n\to0\) and can stay above one when \(m\) is proportional to \(n\).

The theory has to be extended before it can guide experiments with real
imaging data. Real imaging data often have anisotropic noise and dependence
within acquisition batches, and our model has neither. After such an
extension, the formula in Theorem~\ref{cor:minimax} could help to choose the
number of observations for a target probability of exact recovery, and
\(\bar\kappa_e\) could show before data collection which labels need more
observations.

\begingroup\small
\paragraph{Statement on AI use.}
We used generative AI tools to draft and polish sections of the paper, assist in finding related
work, and check and format references. We also used generative AI for code assistance, including
debugging, editing, and polishing code. All AI-assisted content was reviewed by the
authors, who take responsibility for the final work.\par
\endgroup

\clearpage
\counterwithout*{equation}{section}
\counterwithout*{theorem}{section}
\setcounter{section}{0}
\setcounter{equation}{0}
\setcounter{theorem}{0}
\setcounter{figure}{0}
\setcounter{table}{0}
\setcounter{algorithm}{0}
\renewcommand{\thesection}{S.\arabic{section}}
\renewcommand{\theequation}{S.\arabic{equation}}
\renewcommand{\thetheorem}{S.\arabic{theorem}}
\renewcommand{\thetable}{S\arabic{table}}
\renewcommand{\thefigure}{S\arabic{figure}}
\renewcommand{\thealgorithm}{S.\arabic{algorithm}}
\renewcommand{\theHsection}{supp.\arabic{section}}
\renewcommand{\theHequation}{supp.\arabic{equation}}
\providecommand{\theHtheorem}{}
\renewcommand{\theHtheorem}{supp.\arabic{theorem}}
\renewcommand{\theHtable}{supp.\arabic{table}}
\renewcommand{\theHfigure}{supp.\arabic{figure}}
\providecommand{\theHalgorithm}{}
\renewcommand{\theHalgorithm}{supp.\arabic{algorithm}}
\pdfbookmark[0]{Supplementary material}{supplement}
\addtocontents{toc}{\protect\setcounter{tocdepth}{2}}
{\centering\LARGE\bfseries Supplementary material\par}
\bigskip
\begingroup\small
\noindent
This supplement proves the results of the main paper, gives the initializer
of Algorithm~\ref{alg:main} with a proof of its accuracy, and records the
experimental protocols. The proof of Theorem~\ref{cor:minimax} in
Section~\ref{gd:sec:composite} combines three lemmas. The first gives the
distribution of the number of errors when the other labels are known. The
second shows that Algorithm~\ref{alg:main} makes the same decisions up to a
common relabeling. The third gives a matching lower bound on the minimax
risk.

\bigskip
\noindent{\large\bfseries Reader's guide}\par\smallskip
\noindent
The supplement supports the results of the main paper and is not meant to be
read from start to finish. The table shows where to find each item. Sections,
equations, tables and results whose numbers start with S are in the
supplement, and all other numbers refer to the main paper.

\begin{center}
\footnotesize\setlength{\tabcolsep}{4pt}\setlength{\defaultaddspace}{3pt}
\begin{tabular}{@{}>{\raggedright\arraybackslash}p{0.075\linewidth}>{\raggedright\arraybackslash}p{0.335\linewidth}>{\raggedright\arraybackslash}p{0.24\linewidth}>{\raggedright\arraybackslash}p{0.27\linewidth}@{}}
\toprule
Section & Contents & Supports in the main paper & Read it to\\
\midrule
\ref{sec:supp-notation} & Notation and probability tools used in more than one proof & All proofs & look up a symbol or one of the bounds (T1)--(T10)\\
\addlinespace
\ref{sec:supp-oracle} & Distribution of the number of errors when the template is known & Proposition~\ref{rem:oracle} & check the oracle benchmark\\
\addlinespace
\ref{gd:sec:composite} & Proof of the minimax risk in four steps: errors when the other labels are known, refinement, lower bound, completion & Theorem~\ref{cor:minimax} & see where the price of learning comes from and why no estimator does better\\
\addlinespace
\ref{sec:supp-small-m} & Proof for a template dimension that grows more slowly than \(n\) & Corollary~\ref{cor:small-m} & see why the price vanishes in low dimension\\
\addlinespace
\ref{sec:supp-binary-cor} & Proofs for binary signs and for two clusters & Corollaries~\ref{cor:binary} and~\ref{cor:two-cluster} & see how to check the assumptions in a specific model\\
\addlinespace
\ref{sec:supp-c4} & Proof that the projected rotations satisfy the assumptions & Example~\ref{ex:c4} & see the assumptions checked in a model with a projection\\
\addlinespace
\ref{gi:sec:init} & The initializer, its accuracy and its running time & Algorithm~\ref{alg:main}, line~\ref{alg:l-init}, and Theorem~\ref{cor:minimax}(a) & implement the initializer, or check that its labels are accurate enough\\
\addlinespace
\ref{sec:supp-protocols} & Settings of the simulations and of the two applications, with additional tables & Section~\ref{sec:experiments} & interpret or reproduce the numerical results\\
\bottomrule
\end{tabular}
\end{center}

A reader interested only in the main theorem needs
Section~\ref{gd:sec:composite}, which uses the notation of
Section~\ref{sec:supp-notation} and, for part~(a), the accuracy of the
initializer in Lemma~\ref{thm:init}. A reader interested only in the
experiments needs Section~\ref{sec:supp-protocols}, which uses the terms
defined in Section~\ref{sec:experiments} of the main paper.

\begingroup
\makeatletter
\renewcommand{\l@section}{\@dottedtocline{1}{0em}{3.3em}}
\renewcommand{\l@subsection}{\@dottedtocline{2}{1.3em}{4em}}
\makeatother
\footnotesize
\bigskip\noindent{\large\bfseries Contents of the supplement}\par\smallskip
\makeatletter\@starttoc{toc}\makeatother
\endgroup
\endgroup
\clearpage

\section{Notation and probability tools}
\label{sec:supp-notation}

The proofs use the notation of Sections~\ref{sec:setting}
and~\ref{sec:general} of the main paper and the additional notation below.
We take \(\sigma=1\) unless \(\sigma\) appears explicitly. This loses no
generality, because all rules are scale-equivariant. We work with the
success probability \(\Prb_x\{\hat g\in\RP(x)\circ G\}\), so an upper bound on
\(\sup_{\hat g}\inf_x\Prb_x\{\hat g\in\RP(x)\circ G\}\) is a lower bound on
the minimax risk. Bold \(\bh\) denotes a candidate label vector,
\(\varphi\) is the standard normal density, and \(e^{(i)}\) is an estimation
error of the template, unrelated to a pair \(e\in E\). In
Section~\ref{gi:sec:init}, \(L_n=\log\log n\).

The following notation is standard. For a matrix \(K\), \(\|K\|_F\) is the
Frobenius norm and \(\|K\|_*\) is the nuclear norm, the sum of the singular
values. For symmetric matrices, \(K\succeq L\) means that \(K-L\) is positive
semidefinite, and \(\lambda_j(K)\) is the \(j\)th largest eigenvalue. We write
\(I\) for an identity matrix, \([n]=\{1,\dots,n\}\), \(|T|\) for the cardinality
of a set \(T\), \(M\setminus i\) for \(M\setminus\{i\}\), and \(\mathbf 1_T\)
for the vector with entries \(1\) on \(T\) and \(0\) elsewhere, with
\(\mathbf 1=\mathbf 1_{[n]}\). The indicator of an event or a condition is also
written \(\mathbf 1\), and \(\mathcal E^c\) is the complement of an event
\(\mathcal E\). The set of nonnegative integers is \(\mathbb Z_+\), and
\((a)_k=a(a-1)\cdots(a-k+1)\) is the falling factorial. We write
\(\operatorname{Law}(X)\) for the distribution of \(X\), \(d_{\rm TV}\) for the
total-variation distance, where a random variable stands for its distribution,
\(\bigotimes\) for a product of distributions, \(\operatorname{Poisson}(\lambda)\)
for the Poisson distribution with mean \(\lambda\), \(\operatorname{Bin}(n,r)\)
for the binomial distribution, \(\chi^2_m\) for the chi-squared distribution with
\(m\) degrees of freedom, and \(\mathrm{KL}\) for the Kullback--Leibler
divergence. When \(\sigma(\cdot)\) is applied to random variables, it is the
\(\sigma\)-algebra that they generate. The average noise vector is
\(\bar\varepsilon=n^{-1}\sum_i\varepsilon_i\), and \(Y_{-i}\) and \(G_{-i}\) are
the observations and the labels without index \(i\).

\subsection{Probability tools}
\label{sec:supp-tools}
All proofs use the following standard bounds and convergence criteria.  In (T1)--(T10),
\(\mathcal Z\) is an \(n\times w\) matrix with iid \(N(0,1)\) entries and rows
\(\varepsilon_i\), \(v_T=\sum_{j\in T}\varepsilon_j\) for \(T\subseteq[n]\), and \(n_u\)
counts the iid labels equal to \(u\). The number \(x\) in a tail bound is
positive.
\begin{itemize}
\item[(T1)] Laurent--Massart~\cite{LaurentMassart2000}.  For $\xi\sim N(0,I_d)$ and symmetric $K\succeq0$,
\[
\Prb\{|\xi^{\mathsf T}K\xi-\tr K|\ge2\|K\|_F\sqrt x+2\|K\|_\op x\}\le2\exp(-x).
\]
For indefinite symmetric $K$, split $K=K_+-K_-$ into its positive and negative parts to obtain
\[
\Prb\{|\xi^{\mathsf T}K\xi-\tr K|\ge2\sqrt2\|K\|_F\sqrt x+4\|K\|_\op x\}\le4\exp(-x).
\]
For $\xi\sim N(0,\Sigma)$ apply the bound to $\Sigma^{1/2}K\Sigma^{1/2}$.  We use repeatedly that
$\|K\|_F^2\le\|K\|_\op\|K\|_*$.
\item[(T2)] Gaussian tail: $\Prb\{|N(0,v^2)|\ge vx\}\le2\exp(-x^2/2)$.  If $\varepsilon\sim N(0,I)$ is
independent of a random vector $b$, then $\ip\varepsilon b\mid b\sim N(0,\|b\|^2)$.
\item[(T3)] Davidson--Szarek: $\Prb\{\|\mathcal Z\|_\op\ge\sqrt n+\sqrt w+x\}\le \exp(-x^2/2)$.
\item[(T4)] Mills:
\[
\frac r{1+r^2}\varphi(r)\le\bPhi(r)\le\varphi(r)/r\qquad r>0.
\]
For $r\ge1$ and $|\epsilon|\le1$,
\[
\begin{gathered}
|\log\{\bPhi(r+\epsilon)/\bPhi(r)\}|\le(r+2)|\epsilon|,\\
\varphi(r)\le2r\bPhi(r),\qquad \varphi(r-1/r)\le e\,\varphi(r).
\end{gathered}
\]
\item[(T5)] Bivariate tail.  If $Z_1,Z_2$ are standard normal with correlation $\varrho\le1-\kappa''$ for a constant $\kappa''\in(0,1]$, then
\[
\Prb\{Z_1\ge a_1,Z_2\ge a_2\}\le\Prb\{Z_1+Z_2\ge a_1+a_2\}\le\bPhi((a_1+a_2)/\sqrt{4-2\kappa''})
\]
whenever $a_1+a_2>0$.
\item[(T6)] Hoeffding~\cite{Hoeffding1963}: $\Prb\{|n_u-p_un|>n^{2/3}\}\le2\exp(-2n^{1/3})$.
\item[(T7)] Counting: for any $x\in\R^w$,
\[
\sum_i\ip{\varepsilon_i}x^2=\|\mathcal Z x\|^2\le\|\mathcal Z\|_\op^2\|x\|^2,\qquad
\|v_T\|=\|\mathcal Z^{\mathsf T}\mathbf 1_T\|\le\|\mathcal Z\|_\op\sqrt{|T|}.
\]
\item[(T8)] Method of moments.  If nonnegative integer vectors $N^{(n)}\in\mathbb Z_+^d$ satisfy
$\E\prod_r(N_r^{(n)})_{k_r}-\prod_r\lambda_{r,n}^{k_r}\to0$ for every $k\in\mathbb Z_+^d$, with
$\sup_n\max_r\lambda_{r,n}<\infty$, then
\[
d_{\rm TV}(\operatorname{Law}(N^{(n)}),\bigotimes_r{\rm Poisson}(\lambda_{r,n}))\to0.
\]
This follows along subsequences with $\lambda_{r,n}\to\lambda_r$, because the Poisson distribution is
determined by its moments and weak convergence on $\mathbb Z_+^d$ is total-variation convergence.
\item[(T9)] Uniformity by subsequences.  Let $a_n(x)$ be a quantity, such as a total-variation
distance, and suppose that $a_n(x_n)\to0$ for every sequence $x_n\in\Theta_n$.  Then
$\sup_{\Theta_n}a_n\to0$; otherwise choose $x_n$ within $1/n$ of the supremum.  All our bounds
depend on $x$ only through the constants defining the class (for instance the constants of
Assumption~\ref{as:class}), so the bounds hold along every sequence $x_n\in\Theta_n$.
\item[(T10)] Davis--Kahan~\cite[Cor.~1]{YuWangSamworth2015}: if a symmetric matrix
has gap $g>0$ between its two largest eigenvalues and is perturbed by a symmetric $E$,
the unit top eigenvectors $u$ of the original matrix and $\hat u$ of the perturbed matrix
satisfy, for a suitable sign of $\hat u$, $\sin\angle(\hat u,u)\le2\|E\|_\op/g$.
\end{itemize}

\subsection{Notation for the general model}
\label{sec:supp-general}
\label{gd:sec:setting}
The proofs write \(A_u=PR_u\) for \(u\in\grp\). Since \(R_u\) is
orthogonal, \(\|A_u\|_\op=\|P\|_\op\le C_P\) under Assumption~\ref{as:design}. By Assumption~\ref{as:model}(ii), \(\bigcap_u\ker A_u=\{0\}\). Since
\(R\) is a representation, \(A_{ug_0}=A_uR_{g_0}\) for all \(u,g_0\in\grp\).
The group counts and the matrices used below are
\[
\begin{aligned}
n_u&=\#\{j:g_j=u\},\qquad q_u=n_u/n,\\
\Sigma_q&=\sum_uq_uA_u^{\mathsf T}A_u,\qquad S=S(G)=n\Sigma_q,\\
S(\bh)&=\sum_jA_{\bh_j}^{\mathsf T}A_{\bh_j},\qquad
S_{-i}(\bh)=S(\bh)-A_{\bh_i}^{\mathsf T}A_{\bh_i}.
\end{aligned}
\]
An omitted label argument means the true labels \(G\).
For contrasts, log-prior ratios, neighborhoods in \(E\) and the critical window, write
\[
\begin{gathered}
D_{gh}=A_g-A_h,\qquad \Delta_{gh}=D_{gh}x,\\
\ell_{gh}=\log(p_g/p_h),\qquad |\ell_{gh}|\le\log(1/\alpha),\qquad
\nb(g)=\{h:\{g,h\}\in E\},\\
t_n^2=\delta_n^2/4=2\log n-\log\log n+s+o(1),\qquad
\lambda_0(s)=\exp(-s/2)/(2\sqrt\pi).
\end{gathered}
\]
For a pair \(e=\{g,h\}\), we write \(D_e=D_{gh}\) and
\(\bar\kappa_e=\bar\kappa_{gh}\), with \(\bar\kappa_{gh}\) defined below. The order
of \(g\) and \(h\) changes only the sign of \(D_e\), which does not affect the
quantities in which \(D_e\) appears.
The matrix \(\mathcal Z\) and the sums \(v_T\) of Section~\ref{sec:supp-tools} use
the noise vectors of model~\eqref{eq:model}. The leave-one-out estimation
errors are
\[
e^{(i)}=S_{-i}^{-1}\sum_{j\ne i}A_{g_j}^{\mathsf T}\varepsilon_j.
\]
The leave-one-out covariance and contrast terms depend on the realized labels;
the barred quantities use \(\Sigma_p\). The versions differ at finite
\(n\):
\[
\begin{gathered}
X_u^{(i)}=A_uS_{-i}^{-1}A_u^{\mathsf T},\qquad
\kappa_{gh}^{(i)}=\tr(D_{gh}S_{-i}^{-1}D_{gh}^{\mathsf T}),\\
\bar\kappa_{gh}=\tr(D_{gh}(n\Sigma_p)^{-1}D_{gh}^{\mathsf T}),\\
\begin{aligned}
\bar c_{g\to h}
&=\tr(A_h(n\Sigma_p)^{-1}A_h^{\mathsf T})\\
&\quad-\tr(A_g(n\Sigma_p)^{-1}A_g^{\mathsf T}).
\end{aligned}
\end{gathered}
\]
The signed quantity \(\bar c_{g\to h}\) has absolute value \(\bar c_e\)
used in the main paper. The stacked operator
\[
\cL:\R^m\to(\R^w)^\grp,\qquad (\cL x)_u=A_ux
\]
is injective by Assumption~\ref{as:model}(ii).  For $\pi\in\mathfrak S_{\grp}$ and
$a=(a_h)_{h\in\grp}\in(\R^w)^\grp$, define
\[
(S_\pi a)_h=a_{\pi^{-1}(h)},\qquad M_\pi=(I-\Pi_\cL)S_\pi\cL,
\]
where $\Pi_\cL$ is the orthogonal projector onto $\operatorname{im}\cL$.

\begin{lemma}[Residual characterization of relabelings]
\label{prop:observable-relabel}
For every \(x\in\R^m\), \(\RP(x)=\{\pi\in\mathfrak S_{\grp}:M_\pi x=0\}\), and
\(\RP(x)\) contains every right translation \(g\mapsto gg_0\).
\end{lemma}

\begin{proof}
Since \(\cL\) is injective on \(\R^m\), a template \(x'\in\R^m\) with
\(A_{\pi(g)}x'=A_gx\) for every \(g\) exists exactly when
\(S_\pi\cL x\in\operatorname{im}\cL\), that is, when \(M_\pi x=0\). For
\(g_0\in\grp\), take \(\pi(g)=gg_0\) and \(x'=R_{g_0^{-1}}x\in\R^m\). Then
\(A_{gg_0}x'=PR_{gg_0}R_{g_0^{-1}}x=A_gx\), so every right translation
belongs to \(\RP(x)\).
\end{proof}

We use Assumptions~\ref{as:design} (Matrices and dimensions) and~\ref{as:class} (Template
class, with the matching margin~\eqref{eq:matching-margin}) of the main paper; note that
$c_\Sigma\le C_P^2$.

\begin{remark}[Consequences of the template conditions]
\label{gd:rem:class-geometry}
Condition (i) gives $\|\Delta_{hk}\|^2\ge\delta_n^2-\epsilon_n$ for
every $h\ne k$. For $\{g,h\},\{g,k\}\in E$, $h\ne k$, the cosine rule gives
\[
 \frac{\ip{\Delta_{gh}}{\Delta_{gk}}}
 {\|\Delta_{gh}\|\|\Delta_{gk}\|}
 \le\frac{\delta_n^2+3\epsilon_n}{2(\delta_n^2-\epsilon_n)}
 =\frac12+o(1)\le\frac34
\]
for all sufficiently large $n$, uniformly over $\Theta_n$.
Thus the closest-edge directions have a fixed angle gap without an additional
angle assumption.
Since $\GP\subseteq\RP(x)$, the matching margin~\eqref{eq:matching-margin} also implies $\RP(x)=\GP$:
any $\pi\in\RP(x)\setminus\GP$ would make the left side of~\eqref{eq:matching-margin} zero.
Therefore, on $\Theta_n$, the matching margin gives
$\psi_P(x)\ge c_\psi\delta_n$ for the component-matching margin
\(\psi_P(x)=\min_{\pi\notin\RP(x)}\inf_{x'\in\R^m}\max_h\|A_hx'-A_{\pi^{-1}(h)}x\|\).
\end{remark}

The trace-corrected scores \(L_u\) below define both the genie and the data-driven update. The arguments $\varsigma^2$ and
$q=(q_u)_{u\in\grp}$ of the scores stand for a noise variance and for label frequencies. For labels $\bh$ with $S_{-i}(\bh)$ invertible, define
\[
\begin{aligned}
\hat x_{-i}(\bh)&=S_{-i}(\bh)^{-1}\sum_{j\ne i}A_{\bh_j}^{\mathsf T}Y_j,\\
\hat x(\bh)&=S(\bh)^{-1}\sum_jA_{\bh_j}^{\mathsf T}Y_j.
\end{aligned}
\]
Set
\[
\begin{aligned}
L_u(i;\bh,\varsigma^2,q)&=\|Y_i-A_u\hat x_{-i}(\bh)\|^2-\varsigma^2\tr(A_uS_{-i}(\bh)^{-1}A_u^{\mathsf T})\\
&\quad-2\varsigma^2\log q_u,
\end{aligned}
\]
and let the naive score $L_u^{\rm nv}$ omit the trace term.  The \emph{genie} is the rule that knows the true labels of all other observations, $\sigma$ and $p$. The genie output $\hat g^{\rm gen}_i$ is
$\arg\min_uL_u(i;G,1,p)$, with ties broken by a fixed order of $\grp$ (ties have probability zero). Section~\ref{sec:experiments} of the main paper calls the genie the true-labels rule.
The update is
\[
T(\bh)_i=\arg\min_uL_u(i;\bh,\hat\sigma_{\bh}^2,\hat p_{\bh}),
\]
with
\[
\hat p_{\bh}(u)=(1+\#\{j:\bh_j=u\})/(n+N),\qquad
\hat\sigma^2_{\bh}=(nw)^{-1}\sum_j\|Y_j-A_{\bh_j}\hat x(\bh)\|^2.
\]
If $S(\bh)$ or some $S_{-i}(\bh)$ is singular, set $T(\bh)=\bh$, so that the
estimator is defined on every realization; on the event $E_0$ below, for
$\bh$ within a small Hamming distance of $G$ (quantified below), the matrices $S(\bh)$ and $S_{-i}(\bh)$ are invertible, so the convention never applies on $E_0$.
Ties in $T$ also have probability zero,
simultaneously for all $\bh\in\grp^n$ and all $i$, so the tie-breaking order never matters: for fixed
$(\bh,i)$ and $u\ne v$, $L_u-L_v$ (with $\hat\sigma^2_{\bh}$, $\hat p_{\bh}$) is a quadratic polynomial in $Y$.  The polynomial is
not identically zero: for a template $x_0$ and $\tau\in\R$, at $Y_j=A_{\bh_j}x_0$ ($j\ne i$), $Y_i=A_{\bh_i}x_0+\tau D_{vu}x_0$, we have $\hat x_{-i}(\bh)=x_0$ and $\hat\sigma^2_{\bh}\propto\tau^2$, so the coefficient of $\tau$ is
$2\|D_{vu}x_0\|^2\ne0$ for some $x_0\in\R^m$, since $D_{uv}x\ne0$ by (i).  The zero set of the polynomial is Lebesgue-null, $Y$ has a density,
and there are finitely many triples $(\bh,i,\{u,v\})$.
For $g_i=g$ and $u\ne g$ write
\[
\begin{aligned}
Q_{i,u}&=L_u(i;G,1,p)-L_g(i;G,1,p),\\
Q_{i,u}(\bh)&=L_u(i;\bh,\hat\sigma^2_{\bh},\hat p_{\bh})-L_g(i;\bh,\hat\sigma^2_{\bh},\hat p_{\bh}).
\end{aligned}
\]
An error on the directed edge $(g,h)$ is an observation with label $g$
assigned to $h$. Gaussian tail probabilities approximate the expected
directed error counts of the trace-corrected and naive genies.
For a directed edge $(g,h)$ with $\{g,h\}=e\in E$ put
\[
\begin{aligned}
\bar r_{gh}&=\frac{\delta_n^2+2\ell_{gh}}{2\sqrt{\delta_n^2+\bar\kappa_e}},&
\lambda_{g\to h}&=np_g\bPhi(\bar r_{gh}),\\
\bar r^{\rm nv}_{gh}&=\frac{\delta_n^2+2\ell_{gh}+\bar c_{g\to h}}{2\sqrt{\delta_n^2+\bar\kappa_e}},&
\lambda^{\rm nv}_{g\to h}&=np_g\bPhi(\bar r^{\rm nv}_{gh}),
\end{aligned}
\]
and $\Lambda_n=\sum_{(g,h)}\lambda_{g\to h}$, $\Lambda_n^{\rm nv}=\sum\lambda^{\rm nv}_{g\to h}$, summed over the
$2|E|$ directed edges.

The constants $C,c$ depend only on
$\mathfrak c=(N,\alpha,p,C_P,c_\Sigma,C_m,C_D,\kappa',\eta,s)$, where $\eta\in(0,1/12)$ is a fixed constant, and on the $o(1)$ terms in the window and
in $\epsilon_n$; the constants never depend on $x$ or $G$, and $C,c$ may change from line to line.
The thresholds $n_0(\mathfrak c),n_1(\mathfrak c),\dots$ for the sample size are finite and depend on the same quantities.  Set
\[
\begin{gathered}
\nu_n=\frac{2C_P^2}{c_\Sigma n},\quad K_X=\frac{2C_P^2C_m}{c_\Sigma},\quad K_\kappa=\frac{8C_P^2C_m}{c_\Sigma},\\
K_e^2=\frac{4C_m}{c_\Sigma}+1,\quad c_W=2(1+\sqrt{C_m+1})^2,\quad b_n=2N\sqrt{\log n}.
\end{gathered}
\]
We work conditionally on $G$ in
\[
E_0=\{|n_u-p_un|\le n^{2/3}\ \forall u\},\qquad\Prb(E_0^c)\le2Ne^{-2n^{1/3}}\ \text{(T6)}.
\]
On $E_0$ and for $n\ge n_0(\mathfrak c)$, $\lambda_{\min}(S_{-i})\ge\frac34c_\Sigma n$, because
\[
\|\Sigma_q-\Sigma_p\|\le C_P^2\sum_u|q_u-p_u|\le NC_P^2n^{-1/3}.
\]
Hence
\[
\begin{gathered}
\|X_u^{(i)}\|_\op\le\nu_n,\qquad
\tr X_u^{(i)}\le\|S_{-i}^{-1}\|_\op\|A_u\|_F^2\le\nu_n\min(m,w)\le K_X,\\
\kappa^{(i)}_{gh}\le K_\kappa.
\end{gathered}
\]
Also,
\[
|\kappa_{gh}^{(i)}-\bar\kappa_{gh}|\le\|D_{gh}\|_F^2\|S_{-i}^{-1}-(n\Sigma_p)^{-1}\|_\op\le Cn^{-1/3},
\]
and the same bound holds for $c^{(i)}_{g\to h}=\tr X^{(i)}_h-\tr X^{(i)}_g$ against $\bar c_{g\to h}$.  If $|M(\bh)|\le\rho n$, where $M(\bh)=\{j:\bh_j\ne g_j\}$, with $\rho\le c_\Sigma/(8C_P^2)$, then
$\|S(\bh)-S(G)\|_\op\le C_P^2|M|$ and $\lambda_{\min}(S_{-i}(\bh))\ge c_\Sigma n/2$.

The following events are used.  Failure probabilities are conditional on $G\in E_0$ and uniform
in $x\in\Theta_n$.  The events $E_4$, $E_5$ and $E_9$ are defined with the lemmas that bound
the probabilities of $E_4$, $E_5$ and $E_9$.
\begin{itemize}
\item[$E_1$] $\|\mathcal Z\|_\op^2\le c_Wn$.  [(T3) with $x=\sqrt n$: $\exp(-n/2)$.]
\item[$E_2$] $\max_j\|\varepsilon_j\|^2\le3w+3n^{1/3}$.  [(T1) with $x=n^{1/3}$ and union: $2ne^{-n^{1/3}}$.]
For a fixed index set $I$ with $|I|=K$ we also use the restricted event
$E_2^I=\{\|\varepsilon_l\|^2\le3w+3n^{1/3}\ \forall l\in I\}$, with $\Prb((E_2^I)^c)\le2Ke^{-n^{1/3}}=o(n^{-K})$.
\item[$E_3$] For all $i$, $u$ and ordered pairs $(a,b)$,
\[
\begin{gathered}
|\|A_ue^{(i)}\|^2-\tr X_u^{(i)}|\le C_3n^{-1/3},\qquad
|\|D_{ab}e^{(i)}\|^2-\kappa^{(i)}_{ab}|\le C_3n^{-1/3},\\
|\ip{\Delta_{ab}}{A_ue^{(i)}}|\le\|\Delta_{ab}\|n^{-1/3},\qquad \|e^{(i)}\|\le K_e.
\end{gathered}
\]
[$e^{(i)}\sim N(0,S_{-i}^{-1})$.  Apply (T1) with $x=n^{1/3}$ and
$K=X_u^{(i)}$: $\|K\|_\op\le\nu_n$ and $\|K\|_F\le\sqrt{\nu_nK_X}$, so the deviation is
$\le C_3n^{-1/3}$ with $C_3=2\sqrt{2C_P^2K_X/c_\Sigma}+4C_P^2/c_\Sigma$.  The same holds for $D_{ab}$ with
$4C_P^2$ in place of $C_P^2$; we absorb the factor $4$ into $C_3$.  The linear form is
$N(0,\Delta^{\mathsf T}X_u\Delta)$ with variance $\le\nu_n\|\Delta\|^2$, and (T2) applies.  For
$\|e^{(i)}\|^2$, $\tr S_{-i}^{-1}\le2C_m/c_\Sigma$ and (T1) applies.  Union over $i,u,(a,b)$:
$\le8N^3n\,\exp(-cn^{1/3})$.]
\item[$E_6$] For all $i\ne j$, $u$ and $(a,b)$, with $B^{(i)}_{u,ab}=A_uS_{-i}(G)^{-1}D_{ba}^{\mathsf T}$:
\[
|\ip{\varepsilon_i}{B^{(i)}_{u,ab}\varepsilon_j}|\le\|B^{(i)}_{u,ab}\varepsilon_j\|\sqrt{6\log n}.
\]
[$B^{(i)}$ is $G$-measurable.  Condition on $\varepsilon_j$, apply (T2), and take a union:
$2N^3n^{-1}$.]
\item[$E_7$] $|\|\mathcal Z\|_F^2-nw|\le2\sqrt{nw\,n^{1/3}}+2n^{1/3}$ and
$b_G^{\mathsf T}S^{-1}b_G\le2m+3n^{1/3}$, where $b_G=\sum_jA_{g_j}^{\mathsf T}\varepsilon_j\sim N(0,S)$, so
$b_G^{\mathsf T}S^{-1}b_G\sim\chi^2_m$.  [(T1): $4\exp(-n^{1/3})$.]
\item[$E_8$] $\max_{j,(a,b)}|\ip{\varepsilon_j}{\Delta_{ab}}|\le\|\Delta_{ab}\|\sqrt{6\log n}$.  [(T2), union: $2N^2n^{-2}$.]
\end{itemize}

\section{Proof of \texorpdfstring{Proposition~\ref{rem:oracle}}{the oracle proposition}}
\label{sec:supp-oracle}

\begin{lemma}[Oracle bound and critical-window limit]
\label{lem:oracle}\label{gd:lem:oracle}\label{gd:lem:oracle-law}
Let \(x\in\R^m\), \(\sigma>0\) and \(p\) with \(\min_up_u\ge\alpha\) be arbitrary,
in any dimensions \(m,w\), and let \(\hat g^{\rm MAP}\) be the coordinatewise
MAP rule that knows \((x,p,\sigma)\).
\begin{enumerate}
\item[(a)] For every \(n\) and every estimator
\(\hat g\), which may be randomized and may use \((x,p,\sigma)\),
\[
 \Prb_x\{\hat g\in\RP(x)\circ G\}
 \le\Prb_x\{\hat g^{\rm MAP}=G\}
 +(N!)^2\Big\{1-\alpha\big(1-\exp\{-\dP(x)^2/(8\sigma^2)\}\big)\Big\}^n .
\]
\item[(b)] Under Assumption~\ref{as:geometry}(i)--(ii), with \(p\in\Delta_\alpha\) fixed,
uniformly over \(\Theta_n\) and in every dimension regime, the expected number of MAP errors that confuse the two
labels of a pair \(e\in E\) is \(\lambda_e+o(1)\), and the MAP error count is asymptotically
\(\operatorname{Poisson}(\Lambda^{\rm or})\) with \(\Lambda^{\rm or}=\sum_{e\in E}\lambda_e\) and \(\lambda_e\) as in
\eqref{eq:oracle-mean}, so the right side is \(\exp(-\Lambda^{\rm or})+o(1)\).
\end{enumerate}
\end{lemma}

\begin{proof}[Proof of Proposition~\ref{rem:oracle} of the main paper]
By Lemma~\ref{lem:oracle}(b), \(\Prb_x\{\hat g^{\rm MAP}=G\}=\exp(-\Lambda^{\rm or})+o(1)\); by
Lemma~\ref{lem:oracle}(a), no estimator using \((x,p,\sigma)\) exceeds the MAP success probability by more than
\((N!)^2\{1-\alpha(1-\exp\{-\dP(x)^2/(8\sigma^2)\})\}^n\), which tends to zero in
the window because \(\dP(x)^2/(8\sigma^2)\to\infty\).
\end{proof}

In the proof of Lemma~\ref{lem:oracle}, $\sigma$ is kept explicit.  Write $a_u=A_ux$, $\varphi_\sigma$ for the
$N(0,\sigma^2I_w)$ density, $R=\RP(x)$, and for $\mathbf g\in\grp^n$
\[
L_{\mathbf g}(y)=\prod_{i=1}^np_{\mathbf g_i}\varphi_\sigma(y_i-a_{\mathbf g_i}),
\]
the joint density of $(G,Y)$ at $(\mathbf g,y)$.  The posterior of $G$ given $Y=y$ is
proportional to $L_{\mathbf g}(y)$ and factorizes over $i$, so the coordinatewise MAP
rule $\hat g^{\rm MAP}_i=\arg\min_u\{\|Y_i-a_u\|^2-2\sigma^2\log p_u\}$ maximizes
$L_{\mathbf g}(Y)$ over $\mathbf g$, and
\[
\Prb\{\hat g^{\rm MAP}=G\}=\int\max_{\mathbf g} L_{\mathbf g}(y)\,dy.
\]

\begin{proof}
\emph{(a) Finite-sample bound.} Write $\hat g=f(Y,\vartheta)$, where
$\vartheta$ is independent of $(G,Y)$ and $f$ may depend on $(x,p,\sigma)$.
For $\bh\in\grp^n$ let $\Gamma_{\bh}=\{\mathbf g\in\grp^n:\bh=\pi\circ\mathbf g$ for some $\pi\in R\}$,
where permutations act coordinatewise.  Then
\[
\begin{aligned}
\Prb\{\hat g\in R\circ G\}
&=\E_\vartheta\int\sum_{\mathbf g\in\Gamma_{f(y,\vartheta)}}L_{\mathbf g}(y)\,dy\\
&\le\int\max_{\bh}\sum_{\mathbf g\in\Gamma_{\bh}}L_{\mathbf g}(y)\,dy .
\end{aligned}
\]
Fix $y$ and $\bh$ with $\Gamma_{\bh}\ne\emptyset$, choose $\mathbf g_{\bh}\in\Gamma_{\bh}$ with the largest
$L_{\mathbf g}(y)$, and write $\bh=\rho\circ\mathbf g_{\bh}$ with $\rho\in R$.  If $\mathbf g\in\Gamma_{\bh}$ and
$\mathbf g\ne\mathbf g_{\bh}$, then $\bh=\pi\circ\mathbf g$ for some $\pi\in R$, so $\mathbf g=\tau\circ\mathbf g_{\bh}$ with
\[
\tau=\pi^{-1}\rho\in\mathcal T^\circ=\{\pi^{-1}\rho:\pi,\rho\in R\}\setminus\{\mathrm{id}\};
\]
distinct
$\mathbf g$ give distinct $\tau$.  By the choice of $\mathbf g_{\bh}$,
$L_{\mathbf g}=\min\{L_{\mathbf g_{\bh}},L_{\tau\circ\mathbf g_{\bh}}\}$.  Hence, pointwise in $y$,
\[
\begin{aligned}
\max_{\bh}\sum_{\mathbf g\in\Gamma_{\bh}}L_{\mathbf g}
&\le\max_{\mathbf g} L_{\mathbf g}\\
&\quad+\sum_{\tau\in\mathcal T^\circ}\sum_{\mathbf g\in\grp^n}\min\{L_{\mathbf g},L_{\tau\circ\mathbf g}\}.
\end{aligned}
\]
The first term integrates to $\Prb\{\hat g^{\rm MAP}=G\}$.  For the second use
$\min\{a,b\}\le\sqrt{ab}$ and
\[
\int\sqrt{\varphi_\sigma(y-a)\varphi_\sigma(y-b)}\,dy=\exp\{-\|a-b\|^2/(8\sigma^2)\};
\]
the integral
factorizes over $i$, and summing over $\mathbf g$ gives
\[
\begin{gathered}
\sum_{\mathbf g}\int\min\{L_{\mathbf g},L_{\tau\circ\mathbf g}\}\le B_\tau^n,\\
B_\tau=\sum_{g\in\grp}\sqrt{p_gp_{\tau(g)}}\,\exp\{-\|a_g-a_{\tau(g)}\|^2/(8\sigma^2)\} .
\end{gathered}
\]
Let $F_\tau$ be the fixed points of $\tau$ and $\beta_\tau=\sum_{g\notin F_\tau}p_g$.  Since
$\tau\ne\mathrm{id}$ moves some $g$ and $p_g\ge\alpha$, $\beta_\tau\ge\alpha$.  For a moved $g$,
$\|a_g-a_{\tau(g)}\|\ge\dP(x)$, and $\sqrt{p_gp_{\tau(g)}}\le(p_g+p_{\tau(g)})/2$; as $\tau$ permutes
the moved set, the weights $(p_g+p_{\tau(g)})/2$ sum to $\beta_\tau$.  So
\[
B_\tau\le(1-\beta_\tau)+\beta_\tau \exp\{-\dP^2/(8\sigma^2)\}\le1-\alpha(1-\exp\{-\dP^2/(8\sigma^2)\}).
\]
Finally $|\mathcal T^\circ|\le|R|^2\le(N!)^2$.

\emph{(b) Critical-window limit.} Take $\sigma=1$.  The pairs $(g_i,\varepsilon_i)$ are iid and $\hat g^{\rm MAP}_i$ depends on
$Y_i$ alone, so the error indicators are iid Bernoulli with a common error probability $r_n$.  For $g_i=g$ and $u\ne g$, the MAP
score difference is
\[
Q^{\rm or}_{i,u}=\|\Delta_{gu}\|^2+2\ell_{gu}+2\ip{\varepsilon_i}{\Delta_{gu}}.
\]
The display is
\eqref{gd:eq:gdiff} with $e=0$: the mean is $m_{i,u}=\|\Delta_{gu}\|^2+2\ell_{gu}$ and $b_{i,u}=\Delta_{gu}$
exactly, so the conclusions of Lemma~\ref{gd:lem:genieStat} hold with no error terms, $\kappa^{(i)}=\bar\kappa=0$
and $K_e=0$.  The proof of Lemma~\ref{gd:lem:vertex} uses only the conclusions of Lemma~\ref{gd:lem:genieStat},
Assumption~\ref{as:geometry}(i)--(ii) and (T4)--(T5).  Therefore, the vertex argument gives, uniformly in $x$,
\[
\Prb\{\hat g^{\rm MAP}_i\ne g\mid g_i=g\}=\sum_{u\in\nb(g)}\bPhi(r^{\rm or}_{gu})(1+o(1))+o(n^{-1})
\]
with
$r^{\rm or}_{gu}=(\delta_n^2+2\ell_{gu})/(2\delta_n)$.  Lemma~\ref{gd:lem:intensity} with $\bar\kappa_e=0$
gives $np_g\bPhi(r^{\rm or}_{gh})=\sqrt{p_gp_h}\lambda_0(s)+o(1)$, so
$nr_n=\Lambda^{\rm or}+o(1)$.  Le Cam's bound~\cite{LeCam1960} $d_{\rm TV}({\rm Bin}(n,r_n),{\rm Poisson}(nr_n))\le nr_n^2=o(1)$
gives the Poisson limit, uniformly by (T9).  Only the $N-1$ projections
$\ip{\varepsilon_i}{\Delta_{gu}}$ enter, which is why $(m,w)$ play no role.

For the limit of each pair, fix $g$. For $u\in\nb(g)$, the event $\{\hat g^{\rm MAP}_i=u\}$ lies in
$\{Q^{\rm or}_{i,u}<0\}$, whose conditional probability given $g_i=g$ is $\bPhi(r^{\rm or}_{gu})(1+o(1))$ by (i).
For $u\notin\nb(g)\cup\{g\}$, the same inclusion and (i) give $\Prb\{\hat g^{\rm MAP}_i=u\mid g_i=g\}=o(n^{-1})$.
The probabilities $\Prb\{\hat g^{\rm MAP}_i=u\mid g_i=g\}$, $u\ne g$, sum to the left side of the display for
$\Prb\{\hat g^{\rm MAP}_i\ne g\mid g_i=g\}$, and the upper bounds sum to its right side. Since
$n\bPhi(r^{\rm or}_{gu})=O(1)$, every upper bound is attained up to $o(n^{-1})$, so
$\Prb\{\hat g^{\rm MAP}_i=u\mid g_i=g\}=\bPhi(r^{\rm or}_{gu})+o(n^{-1})$ for $u\in\nb(g)$.  Therefore, the
expected number of MAP errors that confuse the two labels of $e=\{g,h\}\in E$ is
\[
np_g\bPhi(r^{\rm or}_{gh})+np_h\bPhi(r^{\rm or}_{hg})+o(1)=2\sqrt{p_gp_h}\,\lambda_0(s)+o(1)=\lambda_e+o(1).
\]
Finally, $\dP(x)^2/\sigma^2\ge\delta_n^2-\epsilon_n\to\infty$ by (i),
so the remainder in part (a) is at most $(N!)^2(1-\alpha/2)^n$ for large $n$.
\end{proof}

\section{Proof of \texorpdfstring{Theorem~\ref{cor:minimax}}{the minimax theorem}}
\label{gd:sec:composite}

The proof combines three lemmas. Lemma~\ref{gd:thm:A} gives the error
distribution of the trace-corrected genie. Lemma~\ref{gd:thm:B} shows that
refinement from the initializer of Lemma~\ref{thm:init} reproduces the
genie's decisions up to a common relabeling. Lemma~\ref{gd:thm:C} gives the
matching lower bound under the prior conditions of
Section~\ref{as:prior-conditions}.

\subsection{Step 1: Genie error distribution}
\label{gd:sec:genie}

The number of genie errors is asymptotically Poisson, although the genie
decisions are dependent through overlapping estimates of the template. To
prove Poisson convergence, we fix a finite set of
observations and estimate the template by least squares using only the
remaining data. The decisions for the fixed observations are then conditionally
independent, and the omitted observations perturb the scores of the fixed
observations by too little to affect the rare-error probabilities.

\begin{lemma}[Genie error distribution]\label{gd:thm:A}\label{thm:genie}
Under Assumptions~\ref{as:design} and~\ref{as:geometry}(i)--(ii), uniformly over $x\in\Theta_n$:
\begin{enumerate}
\item[(a)] The directed intensities satisfy
\[
\begin{aligned}
\lambda_{g\to h}-\sqrt{p_gp_h}\,\exp(\bar\kappa_e/8)\lambda_0(s)&\to0,\\
\lambda^{\rm nv}_{g\to h}-\sqrt{p_gp_h}\,\exp(\bar\kappa_e/8-\bar c_{g\to h}/4)\lambda_0(s)&\to0.
\end{aligned}
\]
Hence
\[
\begin{aligned}
\Lambda_n&=\lambda_0(s)\sum_{e}2\sqrt{p_gp_h}\exp(\bar\kappa_e/8)+o(1),\\
\Lambda_n^{\rm nv}&=\lambda_0(s)\sum_e2\sqrt{p_gp_h}\exp(\bar\kappa_e/8)\cosh(\bar c_e/4)+o(1),
\end{aligned}
\]
where $\bar c_e=|\bar c_{g\to h}|$.
\item[(b)] Let $N_{g\to h}=\#\{i:g_i=g,\ \hat g^{\rm gen}_i=h\}$.  Then
\[
\sup_{x\in\Theta_n}d_{\rm TV}\Big(\operatorname{Law}\big((N_{g\to h})_{(g,h)\ {\rm edge}}\big),\bigotimes_{(g,h)}{\rm Poisson}(\lambda_{g\to h})\Big)\to0,
\]
and $\sup_x\Prb\{N_{g\to h}>0$ for some non-edge $(g,h)\}\to0$.
\item[(c)] Consequently $N^{\rm gen}=\#\{i:\hat g^{\rm gen}_i\ne g_i\}$ satisfies
$\sup_xd_{\rm TV}(N^{\rm gen},{\rm Poisson}(\Lambda_n))\to0$, and
$\Prb\{\hat g^{\rm gen}=G\}=\exp(-\Lambda_n)+o(1)$ uniformly.  The same holds for the naive genie,
with $\lambda^{\rm nv}$.
\end{enumerate}
\end{lemma}

\subsubsection{The conditional score distribution}
\begin{lemma}[Genie statistic]\label{gd:lem:genieStat}
Let $g_i=g$, $u\ne g$, $e=e^{(i)}$.  Then exactly
\begin{equation}\label{gd:eq:gdiff}
Q_{i,u}=\underbrace{\begin{aligned}[b]&\|\Delta_{gu}\|^2-2\ip{\Delta_{gu}}{A_ue}+(\|A_ue\|^2-\tr X^{(i)}_u)\\
&-(\|A_ge\|^2-\tr X_g^{(i)})+2\ell_{gu}\end{aligned}}_{m_{i,u}}
+2\ip{\varepsilon_i}{\underbrace{\Delta_{gu}+D_{gu}e}_{b_{i,u}}}.
\end{equation}
Given $e$, which is independent of $\varepsilon_i$, the vector $(Q_{i,u})_{u\ne g}$ is jointly Gaussian
with means $m_{i,u}$ and covariances $4\ip{b_{i,u}}{b_{i,v}}$.  On $E_3$,
\[
\begin{gathered}
|m_{i,u}-\|\Delta_{gu}\|^2-2\ell_{gu}|\le2\|\Delta_{gu}\|n^{-1/3}+2C_3n^{-1/3},\\
|\|b_{i,u}\|^2-\|\Delta_{gu}\|^2-\kappa^{(i)}_{gu}|\le4\|\Delta_{gu}\|n^{-1/3}+C_3n^{-1/3},
\end{gathered}
\]
and $\|b_{i,u}-\Delta_{gu}\|\le2C_PK_e$.  The naive statistic is
$Q^{\rm nv}_{i,u}=Q_{i,u}+c^{(i)}_{g\to u}$ with
$c^{(i)}_{g\to u}=\tr X^{(i)}_u-\tr X^{(i)}_g=\bar c_{g\to u}+O(n^{-1/3})$.
\end{lemma}
\begin{proof}
$\hat x_{-i}(G)=x+e$, so $Y_i-A_g(x+e)=\varepsilon_i-A_ge$ and
$Y_i-A_u(x+e)=\Delta_{gu}+\varepsilon_i-A_ue$.  Expanding, the $\|\varepsilon_i\|^2$ terms cancel, and the
cross terms with $\varepsilon_i$ combine to $2\ip{\varepsilon_i}{\Delta_{gu}-A_ue+A_ge}$.  $e$ is a function of $(\varepsilon_j)_{j\ne i}$.
The identity
\[
\|b\|^2-\|\Delta\|^2-\kappa=2\ip\Delta{A_ge}-2\ip\Delta{A_ue}+(\|De\|^2-\kappa)
\]
allows us to apply $E_3$.  Finally
$\|De\|\le2C_P\|e\|$.
\end{proof}

\subsubsection{Edge intensities}
\begin{lemma}[Intensity]\label{gd:lem:intensity}
\[
4\bar r_{gh}^2=\delta_n^2+4\ell_{gh}-\bar\kappa_e+(2\ell_{gh}-\bar\kappa_e)^2/(\delta_n^2+\bar\kappa_e)
\]
exactly.  Hence $\bar r^2_{gh}=t_n^2+\ell_{gh}-\bar\kappa_e/4+o(1)$, and Lemma~\ref{gd:thm:A}(a)
holds.
\end{lemma}
\begin{proof}
The identity is algebra: for real $X,\ell,\kappa$, $(X+2\ell)^2-(X+\kappa)(X+4\ell-\kappa)=(2\ell-\kappa)^2$.  The
remainder is at most $(2\log(1/\alpha)+K_\kappa)^2/\delta_n^2=o(1)$.  By (T4),
$\bPhi(r)=\varphi(r)r^{-1}(1+O(r^{-2}))$, and $\bar r=\sqrt{2\log n}(1+o(1))$.  Using
$\exp(-t_n^2/2)=n^{-1}(\log n)^{1/2}\exp\{-s/2+o(1)\}$,
\[
\begin{aligned}
np_g\bPhi(\bar r_{gh})
&=p_g\frac{(\log n)^{1/2}\exp(-s/2)\exp(-\ell_{gh}/2)\exp(\bar\kappa_e/8)}{\sqrt{2\pi}\sqrt{2\log n}}(1+o(1))\\
&=\sqrt{p_gp_h}\,\exp(\bar\kappa_e/8)\lambda_0(s)(1+o(1)),
\end{aligned}
\]
because $p_ge^{-\ell_{gh}/2}=\sqrt{p_gp_h}$.  The factor $\exp(\bar\kappa_e/8)\le \exp(K_\kappa/8)$ is bounded, so
the relative error is also an additive $o(1)$.  For the naive rule, $2\ell$ becomes $2\ell+\bar c_{g\to h}$, and the
same algebra gives the extra factor $\exp(-\bar c_{g\to h}/4)$.  Since $\bar c_{h\to g}=-\bar c_{g\to h}$,
the edge total is $\sqrt{p_gp_h}\exp(\bar\kappa/8)(\exp(-\bar c/4)+\exp(\bar c/4))$.
\end{proof}

\subsubsection{Closest-edge decisions and the joint Poisson limit}
Write
\[
r^{(i)}_{gu}=(\|\Delta_{gu}\|^2+2\ell_{gu})/(2\sqrt{\|\Delta_{gu}\|^2+\kappa^{(i)}_{gu}}).
\]
\begin{lemma}[One vertex]\label{gd:lem:vertex}
On $E_3$, uniformly in $i$ with $g_i=g$, for real $y$ and for $n\ge n_1(\mathfrak c)$:
\begin{enumerate}
\item[(a)] for $u\in\nb(g)$,
\[
|m_{i,u}/(2\|b_{i,u}\|)-\bar r_{gu}|\le C(n^{-1/3}+\epsilon_n/\delta_n).
\]
For $|y|\le n^{-1/5}$,
$\Prb\{Q_{i,u}\le y\mid e\}=\bPhi(\bar r_{gu})(1+o(1))$; for $|y|\le2$, the conditional probability lies in $[\exp(-2),\exp(2)]\cdot\bPhi(\bar r_{gu})$;
\item[(b)] for $u\notin\nb(g)\cup\{g\}$ and $|y|\le\eta\delta_n^2$, $\Prb\{Q_{i,u}\le y\mid e\}\le n^{-(1+\kappa')^2(1-\eta)^2+o(1)}$, and $\le n^{-(1+\kappa')^2+o(1)}$ for $|y|\le2$;
\item[(c)] for $u\ne v$ in $\nb(g)$, $\Prb\{Q_{i,u}\le2,\ Q_{i,v}\le2\mid e\}\le n^{-16/15+o(1)}$;
\item[(d)] the conditional decision probabilities satisfy
\[
\begin{aligned}
\Prb\{\hat g^{\rm gen}_i=u\mid e\}&=\bPhi(\bar r_{gu})(1+o(1))\qquad u\in\nb(g),\\
\Prb\{\hat g^{\rm gen}_i\notin\nb(g)\cup\{g\}\mid e\}&=o(n^{-1}),\\
\Prb\{\hat g^{\rm gen}_i\ne g\mid e\}&=\sum_{u\in\nb(g)}\bPhi(\bar r_{gu})(1+o(1))+o(n^{-1}).
\end{aligned}
\]
\end{enumerate}
The $o(1)$ terms depend only on $\mathfrak c$, the window, and $\epsilon_n$.
\end{lemma}
\begin{proof}
(a) $Q_{i,u}\mid e\sim N(m,4\|b\|^2)$, so $\Prb\{Q\le y\mid e\}=\bPhi((m-y)/(2\|b\|))$.  The map
$(X,\kappa)\mapsto(X+2\ell)/(2\sqrt{X+\kappa})$ has partial derivatives $O(1/\delta_n)$ near
$(\delta_n^2,\bar\kappa)$.  We have $|\|\Delta\|^2-\delta_n^2|\le\epsilon_n$ and $|\kappa^{(i)}-\bar\kappa|\le Cn^{-1/3}$.  The
perturbations in Lemma~\ref{gd:lem:genieStat} are $O(\delta_nn^{-1/3})$ in $m$ and $\|b\|^2$, which
moves the ratio by $O(n^{-1/3})$.  The $O(n^{-1/3})$ change of the ratio gives the first claim.  The shift $y/(2\|b\|)$ is at most
$|y|/\delta_n$.  For $|y|\le n^{-1/5}$ the total error $\epsilon'$ in the argument is
$O(n^{-1/5}+\epsilon_n/\delta_n)=o(1/\bar r)$, and (T4) gives the factor $\exp\{\pm(\bar r+2)\epsilon'\}=1+o(1)$.  For
$|y|\le2$ the shift is $\le2/\delta_n$ and $\bar r\le\delta_n/2+C/\delta_n$, so (T4) gives a factor in
$[\exp(-2),\exp(2)]$ for large $n$.
(b) By (i), $\|\Delta_{gu}\|\ge(1+\kappa')\delta_n$, and the ratio $(m-y)/(2\|b\|)$ is at least
$(1-\eta)(1+\kappa')\delta_n/2-C$, since $x\mapsto(x^2-\eta\delta^2-C)/(2(x+C))$ increases for
$x\ge\delta$.  Use $\bPhi(r)\le \exp(-r^2/2)$ and $\delta_n^2/8=\log n-\tfrac12\log\log n+O(1)$.
(c) Normalize $Z_u=\ip{\varepsilon_i}{b_u}/\|b_u\|$.  The event implies
$Z_u\le-(m_u-2)/(2\|b_u\|)$ and the same for $v$.  The correlation of $Z_u,Z_v$ is
$\ip{b_u}{b_v}/(\|b_u\|\|b_v\|)$.  Since $\|b-\Delta\|\le2C_PK_e$ and $\|\Delta\|\ge\delta_n/2$, the normalized
$b$'s are within $8C_PK_e/\delta_n$ of the normalized $\Delta$'s.
By Remark~\ref{gd:rem:class-geometry}, the correlation is at most
$3/4+16C_PK_e/\delta_n\le7/8$ for large $n$. The thresholds are at least
$\delta_n/2-C/\delta_n$, so (T5) with $\kappa''=1/8$ gives
\[
 \bPhi((\delta_n-C')/\sqrt{15/4})
 \le\exp\{-(16/15)(\delta_n^2/8)+C\delta_n\}
 =n^{-16/15+o(1)}.
\]
(d) Write $\hat g_i=\hat g^{\rm gen}_i$. We have $\{\hat g_i=u\}\subseteq\{Q_{i,u}<0\}$ and
\[
\{\hat g_i=u\}\supseteq\{Q_{i,u}<0\}\setminus\bigcup_{v\ne g,u}\{Q_{i,v}\le Q_{i,u}\},
\]
which contains
\[
\{Q_{i,u}<0\}\setminus\bigcup_{v\ne g,u}\{Q_{i,u}<0,Q_{i,v}<0\}.
\]
By (a) with $y=0$ and by (b), (c),
the subtracted probabilities are $o(n^{-1})=o(\bPhi(\bar r_{gu}))$, since $\bPhi(\bar r)\ge c/n$ by
Lemma~\ref{gd:lem:intensity}.  The non-edge statement is (b) with $y=0$.  The last claim is the
disjoint union over $u$; the additive $o(n^{-1})$ term accounts for non-edge errors and
is needed when $\nb(g)=\emptyset$, which Assumption~\ref{as:class} allows.
\end{proof}

\begin{lemma}[Joint Poisson limit]\label{gd:lem:poissonA}
For every $k=(k_{gh})$ indexed by the directed edges, uniformly over $G\in E_0$ and
$x\in\Theta_n$,
\[
\E\big[\prod_{(g,h)}(N_{g\to h})_{k_{gh}}\mid G\big]-\prod_{(g,h)}\lambda_{g\to h}^{k_{gh}}\to0.
\]
\end{lemma}
\begin{proof}
We reduce the factorial moments to probabilities for fixed index sets. We write $\hat g_i=\hat g^{\rm gen}_i$. The events $\{\hat g_i=h\}$, $h\ne g_i$, are disjoint in $h$.
Hence the product of falling factorials counts ordered tuples of \emph{distinct} indices, one
group of $k_{gh}$ indices with label $g$ for each directed edge $(g,h)$.  Given $G$, observations
with the same label are exchangeable.  So the expectation equals
$\prod_g(n_g)_{k_g}\cdot P_I$, where $k_g=\sum_hk_{gh}$ and $P_I$ is the probability of the event for one
fixed tuple $I$ with $|I|=K=\sum k_{gh}$.  On $E_0$, $(n_g)_{k_g}=(p_gn)^{k_g}(1+o(1))$.  It suffices to
show that $P_I=\prod_{(g,h)}\bPhi(\bar r_{gh})^{k_{gh}}(1+o(1))+o(n^{-K})$.

Let $\mathcal F=\sigma(\varepsilon_j:j\notin I)$, $S_{I^c}=\sum_{j\notin I}A_{g_j}^{\mathsf T}A_{g_j}$
(so $\lambda_{\min}\ge c_\Sigma n/2$ on $E_0$), and
\[
e^0=S_{I^c}^{-1}\sum_{j\notin I}A_{g_j}^{\mathsf T}\varepsilon_j\sim N(0,S_{I^c}^{-1}).
\]
For $i\in I$, exactly
\[
e^{(i)}=e^0+\pi^{(i)},\qquad\pi^{(i)}=S_{-i}^{-1}\sum_{l\in I\setminus\{i\}}A_{g_l}^{\mathsf T}(\varepsilon_l-A_{g_l}e^0).
\]
Let $Q^0_{i,u}$ be \eqref{gd:eq:gdiff} with $e$ replaced by $e^0$; keep the traces $\tr X^{(i)}_u$, which
depend on $i$ only through $g_i$.  Then $Q^0_{i,\cdot}$ is a function of $(\mathcal F,\varepsilon_i)$.  Therefore, the
vectors $(Q^0_{i,\cdot})_{i\in I}$ are conditionally independent given $\mathcal F$, and
each is Gaussian with parameters that depend on $i$ only through $g_i$.  With $\pi=\pi^{(i)}$, the remainder
$R_{i,u}=Q_{i,u}-Q^0_{i,u}$ is
\[
R_{i,u}=-2\ip{\Delta_{gu}}{A_u\pi}+2\ip{A_ue^0}{A_u\pi}+\|A_u\pi\|^2-2\ip{A_ge^0}{A_g\pi}-\|A_g\pi\|^2+2\ip{\varepsilon_i}{D_{gu}\pi}.
\]
Let $F^I_{\rm good}$ be the $\mathcal F$-event that $e^0$ satisfies the four bounds of $E_3$, with
$S_{I^c}$ in place of $S_{-i}$.  The complement of $F^I_{\rm good}$ has probability $\le Ce^{-cn^{1/3}}$, by the same proof.
We use the restricted event $E_2^I$ of Section~\ref{gd:sec:setting}, not $E_2$; the restricted event fails with probability
$\le2Ke^{-n^{1/3}}=o(n^{-K})$.  On $F^I_{\rm good}\cap E^I_2$ we have
\[
\|\pi\|\le\frac{2KC_P}{c_\Sigma n}(\sqrt{3w+3n^{1/3}}+C_PK_e)\le Cn^{-1/2}.
\]
The six terms are bounded
as follows:
\begin{itemize}
\item $\ip{\Delta}{A_uS_{-i}^{-1}A_{g_l}^{\mathsf T}\varepsilon_l}$ is, given $\mathcal F$, Gaussian in $\varepsilon_l$ with standard deviation
$\le\nu_nC_D\delta_n$.  By (T2) with $x=n^{1/4}$ the Gaussian term is at most $C\delta_nn^{-3/4}$, outside probability
$2\exp(-n^{1/2}/2)$.  Also $|\ip{\Delta}{A_uS_{-i}^{-1}A_{g_l}^{\mathsf T}A_{g_l}e^0}|\le C\delta_n/n$.
\item
\[
|\ip{A_ue^0}{A_u\pi}|+\|A_u\pi\|^2\le C_P^2K_e\|\pi\|+C_P^2\|\pi\|^2\le Cn^{-1/2}.
\]
\item $\ip{\varepsilon_i}{D_{gu}S_{-i}^{-1}A_{g_l}^{\mathsf T}\varepsilon_l}$ is, given $(\mathcal F,\varepsilon_l)$, a Gaussian function of $\varepsilon_i$
with standard deviation $\le2\nu_n\sqrt{3w+3n^{1/3}}\le Cn^{-1/2}$.  By (T2) with $x=n^{1/8}$ the Gaussian term is at most
$Cn^{-3/8}$, outside $2\exp(-n^{1/4}/2)$.  The $e^0$ part of $\ip{\varepsilon_i}{D\pi}$ is Gaussian with standard deviation
$\le C/n$.
\end{itemize}
Hence, with $\delta_*=n^{-1/4}$,
\[
\Prb(\{\max_{i\in I,u}|R_{i,u}|>\delta_*\}\cap F^I_{\rm good}\cap E^I_2\mid G)\le C(K,\mathfrak c)\exp(-n^{1/4}/2)
\]
for
large $n$, and so
\[
\Prb(\max_{i\in I,u}|R_{i,u}|>\delta_*\mid G)\le C(K,\mathfrak c)\exp(-n^{1/4}/2)+\Prb((F^I_{\rm good})^c)+2Ke^{-n^{1/3}}.
\]
The right side is $o(n^{-K})$.

For $i\in I$ with assigned edge $(g,h)$,
\[
\begin{aligned}
&\{Q^0_{i,h}<-\delta_*\}\cap\bigcap_{v\ne g,h}\{Q^0_{i,v}>\delta_*\}\cap\{\max_u|R_{i,u}|\le\delta_*\}\\
&\qquad\subseteq\{\hat g_i=h\}\subseteq\{Q^0_{i,h}<\delta_*\}\cup\{\max_u|R_{i,u}|>\delta_*\}.
\end{aligned}
\]
The left inclusion holds because on the left $L_h<L_g<L_v$.  Define the conditional probabilities (unrelated to the perturbation $\pi^{(i)}$) $\overline\pi_i=\Prb\{Q^0_{i,h}<\delta_*\mid\mathcal F\}$ and $\underline\pi_i$, the conditional
probability of the left event without the $R$ condition.  Conditioning on $\mathcal F$ and
using conditional independence,
\[
\begin{gathered}
\E\Big[\prod_{i\in I}\underline\pi_i\,\mathbf 1_{F^I_{\rm good}}\Big]-o(n^{-K})\le P_I\\
\le\E\Big[\prod_{i\in I}\overline\pi_i\,\mathbf 1_{F^I_{\rm good}}\Big]+\Prb((F^I_{\rm good})^c)+o(n^{-K}).
\end{gathered}
\]
On $F^I_{\rm good}$, Lemma~\ref{gd:lem:vertex}
applies verbatim to $e^0$: the conditional distribution follows from the same Gaussian computation, and
$|\delta_*|\le n^{-1/5}$.  The lemma gives $\overline\pi_i=\bPhi(\bar r_{gh})(1+o(1))$ and
\[
\begin{aligned}
\underline\pi_i&\ge\bPhi(\bar r_{gh})(1+o(1))
-\sum_{v}\Prb\{Q^0_{i,h}<0,\ Q^0_{i,v}\le2\mid\mathcal F\}\\
&=\bPhi(\bar r_{gh})(1+o(1)),
\end{aligned}
\]
by parts (b) and (c).  The additive errors are $Ce^{-cn^{1/3}}=o(n^{-K})$.  Therefore
$P_I=\prod\bPhi(\bar r_{g_ih_i})(1+o(1))+o(n^{-K})$.  Multiplying by
$\prod_g(n_g)_{k_g}\le n^K$ and using Lemma~\ref{gd:lem:intensity} proves the claim.
\end{proof}

\begin{proof}[Proof of Lemma~\ref{gd:thm:A}]
(a) is Lemma~\ref{gd:lem:intensity}.  For (b), apply (T8) conditionally on $G\in E_0$; the
$\lambda_{g\to h}$ are bounded by $\exp(K_\kappa/8)\lambda_0(s)+1$.  Since $\Prb(E_0^c)\to0$, the
unconditional distributions converge as well.  For non-edges, Lemma~\ref{gd:lem:vertex}(d) and
$\Prb(E_3^c)\le Cne^{-cn^{1/3}}$ give $\E\sum_{\text{non-edges}}N_{g\to h}\le n\cdot o(n^{-1})+o(1)\to0$.
Summing the first moments in Lemma~\ref{gd:lem:poissonA} over the directed
edges and using \(n\Prb(E_0^c)=o(1)\) thus gives
\(\E N^{\rm gen}=\Lambda_n+o(1)\) uniformly over \(\Theta_n\).
(c) $N^{\rm gen}=\sum_{\rm edges}N_{g\to h}+\sum_{\text{non-edges}}N_{g\to h}$, and a sum of independent
Poisson variables is Poisson.  $\{\hat g^{\rm gen}=G\}=\{N^{\rm gen}=0\}$.  Uniformity follows from (T9).
The naive genie has the same proof with $\ell_{gh}$ replaced by $\ell_{gh}+c^{(i)}_{g\to h}/2$ in all
equations.
\end{proof}

\subsection{Step 2: Refinement}
\label{gd:sec:refine}

Refinement from any start with few errors gives the decisions of the genie.
The bounds below are uniform over all label vectors in a Hamming ball around
the truth, so the bounds apply to the data-dependent iterates.

For \(\eta\in(0,1/12)\), define
\begin{equation}\label{gd:eq:rho0}
K_\rho=\frac{4C_P^2C_D^2}{c_\Sigma}+\frac{6NC_P^2C_D}{c_\Sigma}+\frac{24C_P^4C_D^2}{c_\Sigma^2}+6C_D^2\log\frac4\alpha,\qquad
\rho_0=\min\Big\{\frac{\eta}{4K_\rho},\ \frac{c_\Sigma}{8C_P^2},\ \frac\alpha4\Big\}.
\end{equation}

\begin{lemma}[Refinement]\label{gd:thm:B}\label{thm:refine}
Let \(T\) be one refinement step of Algorithm~\ref{alg:main} in
Section~\ref{sec:estimator}. Let Assumptions~\ref{as:design} and~\ref{as:geometry}(i)--(ii) hold.  Fix $\eta\in(0,1/12)$, let $\rho_0$ be given
by~\eqref{gd:eq:rho0}, and let $0<\rho\le\rho_0$.  Suppose an initializer $\bh^{(0)}$ satisfies
$\min_{\varpi\in\GP}\#\{i:\bh^{(0)}_i\ne\varpi(g_i)\}\le\rho n$ with probability $1-o(1)$, uniformly
over $\Theta_n$.  Let $K_n=\lceil\log n\rceil$.  Then, with probability $1-o(1)$ uniformly over
$\Theta_n$, there is $\varpi\in\GP$ with $T^{K_n}(\bh^{(0)})=\varpi\circ\hat g^{\rm gen}$ on every
coordinate.
\end{lemma}

\subsubsection{Equivariance under the generic symmetry group}
\label{sec:supp-generic}
\begin{lemma}[Generic symmetries]
\label{prop:generic}\label{gd:lem:GP}
\(\GP\) is a subgroup of \(\mathfrak S_{\grp}\) containing the right
translations.  For each \(\pi\in\GP\) there is a unique invertible linear
map \(J_\pi:\R^m\to\R^m\), not necessarily orthogonal, with
\(A_{\pi(u)}J_\pi=A_u\) for every \(u\).  Moreover \(\RP(x)=\GP\) for
every \(x\in\R^m\) outside a finite union of proper linear subspaces.

The residual characterization and the template maps \(J_\pi\) also satisfy
\[
 \GP=\{\pi:M_\pi=0\},\qquad
 J_{\pi\pi'}=J_\pi J_{\pi'},\qquad J_{\pi^{-1}}=J_\pi^{-1}.
\]
For a right translation \(\pi(u)=ug_0\),
\[
 J_\pi=R_{g_0}^{\mathsf T}.
\]
\end{lemma}

\begin{proof}[Proof of Lemma~\ref{prop:generic}]
Since $\RP(x)=\{\pi:M_\pi x=0\}$,
\[
 \bigcap_x\RP(x)=\{\pi:M_\pi=0\},
\]
i.e. $S_\pi(\operatorname{im}\cL)\subseteq\operatorname{im}\cL$.
The set $\GP$ is closed under composition, and a finite subset of a group that is closed under composition
is a subgroup.  Given $x\in\R^m$, $S_\pi\cL x\in\operatorname{im}\cL$, so there is a unique $J_\pi x\in\R^m$ with
\[
 \cL J_\pi x=S_\pi\cL x,
\]
because $\cL$ is injective on $\R^m$. Linearity follows from uniqueness.
Coordinatewise the identity reads
\[
 A_hJ_\pi x=A_{\pi^{-1}(h)}x,
\]
i.e.
\[
 A_{\pi(u)}J_\pi=A_u.
\]
Then
\[
 A_{\pi\pi'(u)}J_\pi J_{\pi'}=A_{\pi'(u)}J_{\pi'}=A_u,
\]
and uniqueness gives the composition rule. For right translations,
\[
 A_{ug_0}R_{g_0}^{\mathsf T}=A_uR_{g_0}R_{g_0}^{\mathsf T}=A_u.
\]
For the exceptional templates, Lemma~\ref{prop:observable-relabel} gives
\(\RP(x)=\{\pi:M_\pi x=0\}\).  If \(\pi\in\GP\) then \(M_\pi x=0\) for every
\(x\in\R^m\).  If \(\pi\notin\GP\), then \(M_\pi\ne0\), so
\(\ker M_\pi\) is a proper linear subspace of \(\R^m\).  Hence
\(\RP(x)\ne\GP\) exactly when \(x\) lies in the finite union
\[
 \bigcup_{\pi\notin\GP}(\ker M_\pi)
\]
of proper subspaces.  In particular
\(\RP(x)=\GP\) for Lebesgue-almost every \(x\), and almost surely under every
Gaussian distribution on \(\R^m\) with nonsingular covariance.
\end{proof}

For the full-sample comparisons below, define
\[
 \kappa_e=\tr(D_eS^{-1}D_e^{\mathsf T}),\qquad
 S=\sum_jA_{g_j}^{\mathsf T}A_{g_j},
\]
and
\[
 c_{g\to h}=\tr(A_hS^{-1}A_h^{\mathsf T})-\tr(A_gS^{-1}A_g^{\mathsf T}).
\]

\begin{lemma}[Equivariance and invariance]\label{gd:lem:equiv}
Let $\pi\in\GP$, write $(\pi\circ \bh)_j=\pi(\bh_j)$, and let $\bh$ be such that $S_{-i}(\bh)$ is invertible.
Then
\begin{align*}
 &S(\pi\circ \bh)=J_\pi^{-\mathsf T}S(\bh)J_\pi^{-1},\qquad \hat x_{-i}(\pi\circ \bh)=J_\pi \hat x_{-i}(\bh),\\
 &A_{\pi(u)}\hat x_{-i}(\pi\circ \bh)=A_u\hat x_{-i}(\bh),\\
 &\tr\big(A_{\pi(u)}S_{-i}(\pi\circ \bh)^{-1}A_{\pi(u)}^{\mathsf T}\big)=\tr\big(A_uS_{-i}(\bh)^{-1}A_u^{\mathsf T}\big),\\
 &\hat\sigma^2_{\pi\circ \bh}=\hat\sigma^2_{\bh},\qquad\hat p_{\pi\circ \bh}(\pi(u))=\hat p_{\bh}(u).
\end{align*}
Hence
\[
L_{\pi(u)}(i;\pi\circ \bh,\hat\sigma^2_{\pi\circ \bh},\hat p_{\pi\circ \bh})=L_u(i;\bh,\hat\sigma_{\bh}^2,\hat p_{\bh})
\]
and
$T(\pi\circ \bh)=\pi\circ T(\bh)$.  Likewise
\[
\tr(D_{\pi(g)\pi(h)}S(\pi\circ G)^{-1}D_{\pi(g)\pi(h)}^{\mathsf T})=\tr(D_{gh}S(G)^{-1}D_{gh}^{\mathsf T}),
\]
and similarly for $c_{g\to h}$ and for $\Sigma_p$ with $p$ replaced by $p\circ\pi^{-1}$.  In particular,
$\Lambda_n$ computed for the observationally equivalent parameter $(J_\pi x,\pi\circ G,p\circ\pi^{-1})$
equals $\Lambda_n$ computed for $(x,G,p)$.
\end{lemma}
\begin{proof}
Since $A_{\pi(v)}=A_vJ_\pi^{-1}$,
\[
\begin{aligned}
S(\pi\circ \bh)&=\sum_jJ_\pi^{-\mathsf T}A_{\bh_j}^{\mathsf T}A_{\bh_j}J_\pi^{-1},\\
\sum_jA_{\pi(\bh_j)}^{\mathsf T}Y_j&=J_\pi^{-\mathsf T}\sum_jA_{\bh_j}^{\mathsf T}Y_j.
\end{aligned}
\]
Thus
\[
\hat x_{-i}(\pi\circ \bh)=J_\pi S_{-i}(\bh)^{-1}J_\pi^{\mathsf T}J_\pi^{-\mathsf T}b=J_\pi \hat x_{-i}(\bh),\qquad b=\sum_{j\ne i}A_{\bh_j}^{\mathsf T}Y_j,
\]
and
$A_{\pi(u)}J_\pi=A_u$ gives the estimated means.  The trace is
$\tr(A_uJ_\pi^{-1}J_\pi S_{-i}^{-1}J_\pi^{\mathsf T}J_\pi^{-\mathsf T}A_u^{\mathsf T})$.  The residuals are equal term by
term, which gives $\hat\sigma^2$, and the label counts are permuted, which gives $\hat p$.  The score
identity follows.  Almost surely every argmin is unique, simultaneously for all $\bh$ and $i$ (see the
corrected-score definitions above), so the argmin over $u'=\pi(u)$ is $\pi$ applied to the argmin over $u$, whatever the fixed
tie-breaking order.  The $\kappa$,
$c$ and $\Sigma_p$ statements are the same computation, with
$D_{\pi(g)\pi(h)}=D_{gh}J_\pi^{-1}$.  Observational equivalence holds because
$A_{\pi(g)}J_\pi x=A_gx$, and the edge set, the $\Delta$'s and the $p$-weights are carried along by $\pi$.
\end{proof}

By Lemma~\ref{gd:lem:equiv}, if $\bh^{(0)}=\varpi\circ \bh'$ with $\varpi\in\GP$, then
$T^k(\bh^{(0)})=\varpi\circ T^k(\bh')$, and $\bh'$ has at most $\rho n$ mistakes relative to $G$.  So we
assume from now on that the start is within $\rho n$ of $G$, and we measure mistakes against $G$:
$M=M(\bh)=\{j:\bh_j\ne g_j\}$, with $M_{ab}=\{j\in M:g_j=a,\bh_j=b\}$.  Fix $\eta\in(0,1/12)$, and let $\rho_0$ be given by~\eqref{gd:eq:rho0}.

\subsubsection{Least-squares perturbations and enumeration}
\begin{lemma}[Least-squares perturbation identity]\label{gd:lem:lsp}
Let $S_{-i}(\bh)$ be invertible, write $h_j=\bh_j$, and let $a=a^{(i)}(\bh)=\hat x_{-i}(\bh)-\hat x_{-i}(G)$.  Then exactly
$a=a_\Delta+a_\varepsilon+a_e$, where
\[
\begin{gathered}
a_\Delta=S_{-i}(\bh)^{-1}\!\!\sum_{j\in M\setminus i}\!A_{\bh_j}^{\mathsf T}\Delta_{g_jh_j},\quad
a_\varepsilon=S_{-i}(\bh)^{-1}\!\!\sum_{j\in M\setminus i}\!D_{\bh_jg_j}^{\mathsf T}\varepsilon_j,\\
a_e=-S_{-i}(\bh)^{-1}E^{(-i)}e^{(i)},
\end{gathered}
\]
with
\[
E^{(-i)}=S_{-i}(\bh)-S_{-i}(G)=\sum_{j\in M\setminus i}(A_{\bh_j}^{\mathsf T}A_{\bh_j}-A_{g_j}^{\mathsf T}A_{g_j}).
\]
$a_\Delta$ depends on $(\bh,i)$ only through the count array $\mathbf m=(|M_{ab}\setminus\{i\}|)_{a\ne b}$, and so does
\[
S_{-i}(\bh)=S_{-i}(G)+\sum_{a\ne b}\mathbf m_{ab}(A_b^{\mathsf T}A_b-A_a^{\mathsf T}A_a).
\]
The same holds for $a_e$, given $e^{(i)}$.
\end{lemma}
\begin{proof}
Put $b(\bh)=\sum_{j\ne i}A_{\bh_j}^{\mathsf T}Y_j$.  Then
\[
\begin{aligned}
b(\bh)-S_{-i}(\bh)(x+e^{(i)})
&=\sum_{j\ne i}A_{\bh_j}^{\mathsf T}(A_{g_j}-A_{\bh_j})x\\
&\quad+\sum_{j\ne i}A_{\bh_j}^{\mathsf T}\varepsilon_j-S_{-i}(\bh)e^{(i)}.
\end{aligned}
\]
Also
\[
\sum_{j\ne i}A_{\bh_j}^{\mathsf T}\varepsilon_j=S_{-i}(G)e^{(i)}+\sum_{j\in M\setminus i}D^{\mathsf T}_{\bh_jg_j}\varepsilon_j.
\]
Multiply by
$S_{-i}(\bh)^{-1}$.
\end{proof}

\begin{lemma}[Enumeration event $E_5$]\label{gd:lem:E5}
Let
\[
\mathfrak M=\{\mathbf m\in\mathbb Z_+^{N(N-1)}:\sum\mathbf m_{ab}\le\rho_0n\}.
\]
For $\mathbf m\in\mathfrak M$, $i\le n$ and $u\in\grp$, let
\[
\begin{aligned}
v^\Delta_{i,u}(\mathbf m)&=A_uS_{-i}(\mathbf m)^{-1}\sum_{a\ne b}\mathbf m_{ab}A_b^{\mathsf T}\Delta_{ab},\\
v^e_{i,u}(\mathbf m)&=A_uS_{-i}(\mathbf m)^{-1}E(\mathbf m)e^{(i)},
\end{aligned}
\]
where $S_{-i}(\mathbf m)$ and $E(\mathbf m)$ denote $S_{-i}(\bh)$ and $E^{(-i)}$ of Lemma~\ref{gd:lem:lsp}, which depend on $\bh$ only through $\mathbf m$.
Let $E_5$ be the event that, for all $(i,u,\mathbf m)$,
\[
\begin{aligned}
|\ip{\varepsilon_i}{v^\Delta_{i,u}(\mathbf m)}|&\le b_n\|v^\Delta_{i,u}(\mathbf m)\|,\\
|\ip{\varepsilon_i}{v^e_{i,u}(\mathbf m)}|&\le b_n\|v^e_{i,u}(\mathbf m)\|.
\end{aligned}
\]
Then
\[
\Prb(E_5^c\mid G)\le4Nn(n+1)^{N^2}n^{-2N^2}\le4N2^{N^2}n^{1-N^2}\to0.
\]
\end{lemma}
\begin{proof}
Given $G$, $v^\Delta_{i,u}(\mathbf m)$ is deterministic.  $v^e_{i,u}(\mathbf m)$ is a function of $e^{(i)}$, which is
independent of $\varepsilon_i$.  By (T2), each inequality fails with probability
$\le2\exp(-b_n^2/2)=2n^{-2N^2}$.  Take a union over $n\cdot N\cdot|\mathfrak M|\cdot2$ events, with
$|\mathfrak M|\le(n+1)^{N^2}$.
\end{proof}

\subsubsection{Noise scale and contraction}
\begin{lemma}[Noise scale]\label{gd:lem:sigma}
On $E_0\cap E_1\cap E_7\cap E_8$ and for every $\bh$ with $|M|\le\rho_0n$,
\begin{align*}
\hat\sigma^2_{\bh}&\le\frac{\|\mathcal Z\|_F^2}{nw}+\frac{|M|(C_D^2\delta_n^2+2C_D\delta_n\sqrt{6\log n})}{nw},\\
\hat\sigma^2_{\bh}&\ge\frac{\|\mathcal Z\|_F^2}{nw}-\frac{\begin{multlined}[b]C_H(m+n^{1/3}+|M|)+2|M|C_D\delta_n\sqrt{6\log n}\\
+2C_D\delta_n\sqrt{|M|C_H(m+n^{1/3}+|M|)}\end{multlined}}{nw},
\end{align*}
with $C_H=(4C_P^2/c_\Sigma)(2+3+4N^2c_W)$.  Consequently, for large $n$:
(a) if $|M|\le\rho n$, then $0\le\hat\sigma^2_{\bh}\le2+3C_D^2\rho\delta_n^2/w$;
(b) if $|M|\le2n^{3\eta}$, then $|\hat\sigma^2_{\bh}-1|\le Cn^{-1/3}$.
\end{lemma}
\begin{proof}
Let $y\in\R^{nw}$ and $\varepsilon\in\R^{nw}$ stack the vectors $Y_j$ and $\varepsilon_j$, write $h_j=\bh_j$, let $\mathcal A_h$ be the stacked matrix with blocks $A_{\bh_j}$, and let
$H_{\bh}=\mathcal A_hS(\bh)^{-1}\mathcal A_h^{\mathsf T}$.  Then $nw\hat\sigma^2_{\bh}=\|(I-H_{\bh})y\|^2$.
For the upper bound, $nw\hat\sigma^2_{\bh}$ is at most $\|y-\mathcal A_hx\|^2=\sum_j\|\varepsilon_j+\Delta_{g_jh_j}\|^2$, with
$\Delta_{gg}=0$; expand and use $E_8$.
For the lower bound, $(I-H_{\bh})\mathcal A_hx=0$, so $(I-H_{\bh})y=(I-H_{\bh})(\mathcal D+\varepsilon)$, where $\mathcal D$ has blocks
$\Delta_{g_jh_j}\mathbf 1\{j\in M\}$, so $\|\mathcal D\|\le C_D\delta_n\sqrt{|M|}$.  Then
\[
\|(I-H_{\bh})y\|^2\ge\|\varepsilon\|^2-\|H_{\bh}\varepsilon\|^2-2|\ip{\mathcal D}\varepsilon|-2|\ip{H_{\bh}\mathcal D}{H_{\bh}\varepsilon}|.
\]
$|\ip{\mathcal D}\varepsilon|\le|M|C_D\delta_n\sqrt{6\log n}$ by $E_8$.  Next,
\[
\|H_{\bh}\varepsilon\|^2=b(\bh)^{\mathsf T}S(\bh)^{-1}b(\bh)\le\frac2{c_\Sigma n}\|b(\bh)\|^2,
\]
where
$b(\bh)=b_G+\sum_{j\in M}D_{\bh_jg_j}^{\mathsf T}\varepsilon_j$.  For the background sum, $\|b_G\|^2\le\|S\|_\op\,b_G^{\mathsf T}S^{-1}b_G\le C_P^2n(2m+3n^{1/3})$
by $E_7$, and $\|\sum_MD^{\mathsf T}\varepsilon_j\|^2\le4C_P^2N^2c_Wn|M|$ by (T7) and Cauchy--Schwarz over the
$N(N-1)$ types.  The bound gives the constant $C_H$.
(a) $\hat\sigma^2\ge0$ trivially.  $\|\mathcal Z\|_F^2/(nw)\le1+o(1)$ by $E_7$, and
$2C_D\delta_n\sqrt{6\log n}\le1.74\,C_D\delta_n^2\le1.74\,C_D^2\delta_n^2$ for large $n$, since
$\sqrt{6\log n}/\delta_n\to\sqrt{3}/2$.  (b) Use $m\le Nw$, which holds because $\Sigma_p$ is
nonsingular on $\R^m$ and each $A_u$ has rank at most $w$.  Then $m/(nw)\le N/n$,
$\delta_n\sqrt{|M|m}/(nw)\le\delta_n\sqrt{N|M|}/n$, and $|\|\mathcal Z\|_F^2/(nw)-1|\le3n^{-1/3}$ by $E_7$.
\end{proof}

\begin{lemma}[$B_\eta$]\label{gd:lem:Beta}
Let $B_\eta=\{i:\min_{u\ne g_i}Q_{i,u}\le\eta\delta_n^2\}$ and $E_4=\{|B_\eta|\le n^{3\eta}\}$.
Then $\E|B_\eta|\le n^{2\eta}$ for $n\ge n_2(\mathfrak c)$, hence $\Prb(E_4^c)\le n^{-\eta}$.
\end{lemma}
\begin{proof}
On $E_3$, Lemma~\ref{gd:lem:vertex}(b) and the computation in the lemma's proof (applied to edges, with $\|\Delta\|\ge\delta_n(1-o(1))$)
give
\[
\Prb\{Q_{i,u}\le\eta\delta_n^2\mid e\}\le\exp\{-((1-\eta)\delta_n/2-C)^2/2\}=n^{-(1-\eta)^2+o(1)}.
\]
Sum over
$u$ and $i$, add $n\Prb(E_3^c)$, and use $1-(1-\eta)^2+o(1)=2\eta-\eta^2+o(1)<2\eta$.  Then apply Markov's inequality.
\end{proof}

\begin{lemma}[Contraction]\label{gd:lem:contr}
Let $0<\rho\le\rho_0$.  On $E_0\cap E_1\cap E_2\cap E_3\cap E_4\cap E_5\cap E_7\cap E_8$ and for $n\ge n_3(\mathfrak c)$, every $\bh$
with $|M(\bh)|\le\rho n$ satisfies
\[
|M(T(\bh))|\le n^{3\eta}+q_n|M(\bh)|,\qquad q_n=\frac{1024\,N^3C_P^4c_W^2}{c_\Sigma^2\eta^2\delta_n^4}.
\]
\end{lemma}
\begin{proof}
Fix $i$ with $g_i=g$ and $u\ne g$.  Write
$Q_{i,u}(\bh)-Q_{i,u}=\mathcal D_u-\mathcal D_g+T_\sigma+T_p$, where for $v\in\{u,g\}$
\[
\mathcal D_v=-2\ip{r_v}{A_va}+\|A_va\|^2,\qquad r_v=\Delta_{gv}+\varepsilon_i-A_ve^{(i)},
\]
with $a$ from Lemma~\ref{gd:lem:lsp}, and
\[
\begin{aligned}
T_\sigma&=-\hat\sigma^2_{\bh}\big(\tr X_u(\bh)-\tr X_g(\bh)\big)+\big(\tr X_u^{(i)}-\tr X_g^{(i)}\big),\\
T_p&=-2\hat\sigma^2_{\bh}\log\frac{\hat p_{\bh}(u)}{\hat p_{\bh}(g)}+2\log\frac{p_u}{p_g},
\end{aligned}
\]
where $X_v(\bh)=A_vS_{-i}(\bh)^{-1}A_v^{\mathsf T}$.  The decomposition of the score difference is exact, because
$Y_i-A_v\hat x_{-i}(\bh)=r_v-A_va$.  We bound each piece.  Recall $\|A_v\|\le C_P$,
$\lambda_{\min}(S_{-i}(\bh))\ge c_\Sigma n/2$, and $|M\setminus i|\le|M|\le\rho n$.
Lemma~\ref{gd:lem:lsp}, (T7), and the bounds on $E_1\cap E_3$ give
\[
\begin{aligned}
\|a_\Delta\|
&\le\frac{2}{c_\Sigma n}C_PC_D\delta_n|M|
\le\frac{2C_PC_D}{c_\Sigma}\rho\delta_n,\\
\|a_\varepsilon\|
&\le\frac2{c_\Sigma n}\,2C_P\sqrt{N(N-1)}\sqrt{c_Wn|M|}
\le\frac{4C_PN\sqrt{c_W}}{c_\Sigma}\sqrt\rho,\\
\|a_e\|
&\le\frac{2}{c_\Sigma n}C_P^2|M|K_e
\le\frac{2C_P^2K_e}{c_\Sigma}\rho.
\end{aligned}
\]
The bound for $a_\varepsilon$ follows by applying (T7) to each mistake set
$M_{ab}\setminus\{i\}$ and Cauchy--Schwarz over the $N(N-1)$ ordered types.
The bound for $a_e$ uses $\|e^{(i)}\|\le K_e$ on $E_3$.
Consequently, the separation term $-2\ip{\Delta_{gv}}{A_va}$ of $\mathcal D_v$ satisfies
\[
\begin{aligned}
2|\ip{\Delta_{gu}}{A_ua_\Delta}|
&\le\frac{4C_P^2C_D^2}{c_\Sigma}\rho\delta_n^2,\\
2|\ip{\Delta_{gu}}{A_u(a_\varepsilon+a_e)}|
&\le2C_PC_D\delta_n(\|a_\varepsilon\|+\|a_e\|)
=O(\delta_n).
\end{aligned}
\]
The separation term vanishes for $v=g$ because $\Delta_{gg}=0$.

For the count array $\mathbf m=(|M_{ab}\setminus i|)\in\mathfrak M$,
$A_va_\Delta$ equals $v^\Delta_{i,v}(\mathbf m)$ and $A_va_e$ equals
$-v^e_{i,v}(\mathbf m)$ in Lemma~\ref{gd:lem:E5}.
Therefore, the enumeration event $E_5$ gives, for $v\in\{u,g\}$,
\[
\begin{aligned}
2|\ip{\varepsilon_i}{A_va_\Delta}|
&\le2b_n\frac{2C_P^2C_D}{c_\Sigma}\rho\delta_n
\le\frac{3NC_P^2C_D}{c_\Sigma}\rho\delta_n^2,\\
2|\ip{\varepsilon_i}{A_va_e}|
&\le2b_nC_P\|a_e\|
=O(\rho\sqrt{\log n}).
\end{aligned}
\]
The coefficient $3N$ follows, for all sufficiently large $n$, from
\[
 b_n=2N\sqrt{\log n}
 \le\frac{2N}{2\sqrt2}\delta_n(1+o(1)).
\]
The remaining cross and quadratic terms in $\mathcal D_v$ satisfy
\[
\begin{aligned}
2|\ip{A_ve^{(i)}}{A_va}|
&\le2C_P^2K_e\|a\|=O(\rho\delta_n+1),\\
\|A_va\|^2
&\le3C_P^2(\|a_\Delta\|^2+\|a_\varepsilon\|^2+\|a_e\|^2)\\
&\le\frac{12C_P^4C_D^2}{c_\Sigma^2}\rho\delta_n^2+C.
\end{aligned}
\]

For the trace correction, set
\[
 K'_X=\max_v\tr X_v(\bh)\le2C_P^2w/(c_\Sigma n).
\]
On $E_0$, $S_{-i}(G)\succeq\frac34c_\Sigma nI$, so
$\tr X_v^{(i)}\le4C_P^2w/(3c_\Sigma n)\le2C_P^2C_m/c_\Sigma$.  The absolute
difference of two nonnegative traces is bounded by the larger trace, so
\[
 |T_\sigma|\le\hat\sigma_{\bh}^2K'_X+\max_v\tr X_v^{(i)}=O(1),
\]
because Lemma~\ref{gd:lem:sigma}(a) gives
\[
 \hat\sigma_{\bh}^2\tr X_v(\bh)
 \le(2+3C_D^2\rho\delta_n^2/w)\cdot\frac{2C_P^2w}{c_\Sigma n}
 =O(1).
\]
For the prior term, $E_0$ and $\rho\le\alpha/4$ imply
\[
 \hat p_{\bh}(v)\ge\frac{n_v-|M|+1}{n+N}\ge\frac\alpha4.
\]
Using Lemma~\ref{gd:lem:sigma}(a) and $w\ge1$, we obtain
\[
\begin{aligned}
|T_p|
&\le2\hat\sigma^2_{\bh}\log\frac4\alpha+2\log\frac1\alpha\\
&\le6C_D^2\log\frac4\alpha\,\rho\delta_n^2
 +6\log\frac4\alpha.
\end{aligned}
\]

The separation term occurs once, whereas the enumeration term involving
$a_\Delta$ and the quadratic term each occur for both $v=u$ and $v=g$.
Therefore, the coefficient of $\rho\delta_n^2$ is $K_\rho$ from
\eqref{gd:eq:rho0}. Since $\rho\le\rho_0$,
\[
 K_\rho\rho\delta_n^2\le\eta\delta_n^2/4.
\]
The terms bounded by $O(\delta_n)$, $O(\rho\sqrt{\log n})$,
$O(\rho\delta_n+1)$, and $O(1)$, together with the additive constants in
the quadratic and prior bounds, are $o(\delta_n^2)$ uniformly.
The noise term $2|\ip{\varepsilon_i}{A_va_\varepsilon}|$ remains to be bounded.

We bound the remaining noise term by using vectors that do not depend on the
observation index. Put $B_{v,ab}=A_vS(\bh)^{-1}D_{ba}^{\mathsf T}$, with $\|B_{v,ab}\|\le4C_P^2/(c_\Sigma n)$, and
$x_v=\sum_{a\ne b}B_{v,ab}v_{M_{ab}}$.  The vector $x_v$ (unrelated to the template $x$) depends on $\bh$ but not on $i$.  Write
$S_{-i}(\bh)^{-1}=S(\bh)^{-1}+\Gamma_i$, with $\|\Gamma_i\|\le4C_P^2/(c_\Sigma^2n^2)$, and
$v_{M_{ab}\setminus i}=v_{M_{ab}}-\mathbf 1\{i\in M_{ab}\}\varepsilon_i$.  Then
\[
\begin{aligned}
2|\ip{\varepsilon_i}{A_va_\varepsilon}|
&\le2|\ip{\varepsilon_i}{x_v}|
+\underbrace{2\|\varepsilon_i\|C_P\|\Gamma_i\|2C_PN\sqrt{c_Wn\,\rho n}}_{=O(\sqrt\rho\,n^{-1/2})}\\
&\quad+\underbrace{\frac{8C_P^2}{c_\Sigma n}\|\varepsilon_i\|^2}_{\le C\text{ by }E_2}.
\end{aligned}
\]
The second term, the inverse-correction remainder, comes from $\Gamma_i$; the third,
the self-interaction remainder, comes from $i\in M_{ab}$.  Both are $o(\delta_n^2)$ uniformly, and
for $n\ge n_3(\mathfrak c)$ the sum of the smaller terms above and both
remainders is at most $\eta\delta_n^2/4$.
Let $J(\bh)=\{i:\max_v|\ip{\varepsilon_i}{x_v}|\ge\eta\delta_n^2/8\}$.  For $i\notin B_\eta\cup J(\bh)$ and every
$u\ne g_i$, the bounds above (the $\rho\delta_n^2$ terms, then the $o(\delta_n^2)$ group including both
remainders, then $2|\ip{\varepsilon_i}{x_v}|$ for $v\in\{u,g\}$) give
\[
|Q_{i,u}(\bh)-Q_{i,u}|<\eta\delta_n^2/4+\eta\delta_n^2/4+4\cdot\eta\delta_n^2/8=\eta\delta_n^2<Q_{i,u}.
\]
Hence $Q_{i,u}(\bh)>0$ for all $u$, so $T(\bh)_i=g_i$.  By (T7),
\[
\begin{aligned}
|J(\bh)|&\le\sum_v\frac{\|\mathcal Z x_v\|^2}{(\eta\delta_n^2/8)^2}\\
&\le N\,c_Wn\,\frac{64}{\eta^2\delta_n^4}\Big(\frac{4C_P^2}{c_\Sigma n}\Big)^2c_Wn\,N(N-1)|M|\\
&\le q_n|M|,
\end{aligned}
\]
using $\|x_v\|\le\frac{4C_P^2}{c_\Sigma n}\sqrt{c_Wn}\sum_{ab}\sqrt{|M_{ab}|}$ and Cauchy--Schwarz.  The bound on $|J(\bh)|$ is
deterministic on $E_1$, for every $\bh$ simultaneously.  So $|M(T(\bh))|\le|B_\eta|+|J(\bh)|$, and $E_4$
finishes the proof.
\end{proof}

\subsubsection{Final update and anti-concentration}
\begin{lemma}[Final step]\label{gd:lem:final}
On $E_0\cap E_1\cap E_2\cap E_3\cap E_5\cap E_6\cap E_7\cap E_8$ and for $n\ge n_4(\mathfrak c)$, every $\bh$ with
$|M(\bh)|\le2n^{3\eta}$ satisfies $\max_{i,u\ne g_i}|Q_{i,u}(\bh)-Q_{i,u}|\le\delta_n':=n^{-1/5}$.
\end{lemma}
\begin{proof}
We use the same decomposition and set $\mu=|M|\le2n^{3\eta}$.  Lemma~\ref{gd:lem:lsp} and $E_3$ give
\[
\|a\|\le C(\delta_n\mu/n+\sqrt{\mu/n}+\mu/n).
\]
Apart from the noise term, the bounds are
\[
\begin{aligned}
2|\ip{\Delta}{A_ua}|&\le C(\delta_n^2\mu/n+\delta_n\sqrt{\mu/n}),\\
2|\ip{\varepsilon_i}{A_va_\Delta}|+2|\ip{\varepsilon_i}{A_va_e}|&\le Cb_n(\delta_n\mu/n+\mu/n),
\end{aligned}
\]
where the second line uses $E_5$, and
\[
2|\ip{A_ve}{A_va}|+\|A_va\|^2\le C\|a\|.
\]
For the noise term,
$S_{-i}(\bh)^{-1}=S_{-i}(G)^{-1}+\Gamma'_i$ with $\|\Gamma'_i\|\le4C_P^2\mu/(c_\Sigma^2n^2)$, so
\[
\begin{aligned}
2|\ip{\varepsilon_i}{A_va_\varepsilon}|
&\le2\sum_{j\in M\setminus i}\Big(|\ip{\varepsilon_i}{B^{(i)}_{v,g_jh_j}\varepsilon_j}|+\|\varepsilon_i\|\|\varepsilon_j\|2C_P^2\|\Gamma_i'\|\Big)\\
&\le C\mu\sqrt{\frac{\log n}n}+C\frac{\mu^2}{n},
\end{aligned}
\]
by $E_6$, $\|B^{(i)}\varepsilon_j\|\le(4C_P^2/(c_\Sigma n))\sqrt{3w+3n^{1/3}}\le Cn^{-1/2}$, and $E_2$.  Since $j\ne i$
always, no self-term occurs.  For the traces,
\[
|\tr X_v(\bh)-\tr X_v^{(i)}|\le\|S_{-i}(\bh)^{-1}E^{(-i)}S_{-i}^{-1}\|\|A_v\|_F^2\le(4C_P^4C_m/c_\Sigma^2)\mu/n.
\]
So
$|T_\sigma|\le C(\mu/n+|\hat\sigma_{\bh}^2-1|)$.  For the prior term, $|\hat p_{\bh}(v)-p_v|\le(\mu+n^{2/3}+N+1)/n$
on $E_0$, so $|T_p|\le C(\mu/n+n^{-1/3}+|\hat\sigma^2_{\bh}-1|)$.  By Lemma~\ref{gd:lem:sigma}(b),
$|\hat\sigma^2_{\bh}-1|\le Cn^{-1/3}$.  The largest term is $C\mu\sqrt{\log n/n}\le Cn^{3\eta-1/2}\sqrt{\log n}$.  For $\eta<1/12$
the largest term is $\le n^{-1/4}\sqrt{\log n}\cdot C$, which together with $Cn^{-1/3}$ is $\le n^{-1/5}$ for large $n$.
\end{proof}

\begin{lemma}[Anti-concentration and uniqueness, $E_9$]\label{gd:lem:anti}
Let
\[
E_9=\{\forall i,\forall u\ne g_i:|Q_{i,u}|>2\delta'_n\}\cap\{\forall i:\#\{u\ne g_i:Q_{i,u}\le1\}\le1\}.
\]
Then $\Prb(E_9^c)\le16e\,\delta'_n(\Lambda_n+1)+o(1)\to0$, uniformly.
\end{lemma}
\begin{proof}
Work on $E_3$, which has failure probability $o(1)$.  For an edge $u\in\nb(g)$, the conditional distribution
of $Q_{i,u}$ given $e$ is $N(m,4\|b\|^2)$ with $m\ge\delta_n^2/2>2\delta'_n$ and $2\|b\|\ge\delta_n$.  The conditional Gaussian
density on $[-2\delta'_n,2\delta'_n]$ is at most $(2\|b\|)^{-1}\varphi((m-2\delta'_n)/(2\|b\|))$.  By
Lemma~\ref{gd:lem:vertex}(a), $(m-2\delta_n')/(2\|b\|)\ge\bar r-1/\bar r$ for large $n$.  By (T4),
\[
\varphi(\bar r-1/\bar r)\le e\varphi(\bar r)\le2e\bar r\bPhi(\bar r),
\]
and $\bar r\le\delta_n$.  Hence
\[
\Prb\{|Q_{i,u}|\le2\delta'_n\mid e\}\le4\delta'_n\delta_n^{-1}2e\bar r\bPhi(\bar r)\le8e\delta'_n\bPhi(\bar r_{gu}).
\]
Summing over $i$ and edges gives $\le8e\delta_n'(\Lambda_n+o(1))$.  For non-edges,
Lemma~\ref{gd:lem:vertex}(b) with $y=2\delta'_n$ gives a total of $n\cdot n^{-(1+\kappa')^2+o(1)}\to0$.  For
uniqueness, Lemma~\ref{gd:lem:vertex}(c) for two edges, and (b) with $y=1$ when one competitor is a
non-edge, give a total of $n\,N^2\,n^{-\min\{16/15,(1+\kappa')^2\}+o(1)}\to0$.
\end{proof}

\begin{proof}[Proof of Lemma~\ref{gd:thm:B}]
Let $\mathcal E=\bigcap_{k=0}^9E_k\cap\{$the initializer has at most $\rho n$ mistakes relative to some $\varpi\circ G\}$.
Then $\Prb(\mathcal E^c)\to0$ uniformly over $\Theta_n$; every failure bound above is free of $x$.  By
equivariance, take $\varpi=\mathrm{id}$.  On $\mathcal E$, Lemma~\ref{gd:lem:contr} applies to every
iterate $\bh^{(k)}=T^k(\bh^{(0)})$, with $M_k=M(\bh^{(k)})$: $n^{3\eta}+q_n\rho n\le\rho n$ for large $n$, so the bound $|M_k|\le\rho n$ propagates.  Iteration gives
$|M_k|\le n^{3\eta}/(1-q_n)+q_n^k\rho n$.  Since $q_n\le C/(\log n)^2$,
$q_n^{K_n-1}n\le\exp\{(\log n-1)(\log C-2\log\log n)+\log n\}\to0$.  So $|M_{K_n-1}|\le2n^{3\eta}$.  For
$\bh=\bh^{(K_n-1)}$, Lemma~\ref{gd:lem:final} gives $|Q_{i,u}(\bh)-Q_{i,u}|\le\delta'_n$, and $E_9$ gives
$|Q_{i,u}|>2\delta'_n$, so every sign agrees.  If all $Q_{i,u}>0$, both rules ($T$ and the genie) output $g_i$.  Otherwise
there is exactly one $u$ with $Q_{i,u}<-2\delta_n'$, and every $v\ne u,g_i$ has $Q_{i,v}>1$.  Then
$L_u(\bh)<L_{g_i}(\bh)<L_v(\bh)$ and $L_u(G)<L_{g_i}(G)<L_v(G)$, so both rules output $u$.  Hence $T(\bh)=\hat g^{\rm gen}$.
\end{proof}

\subsection{Step 3: Minimax lower bound}
\label{gd:sec:converse}

No estimator has a larger worst-case success probability than
\(\exp(-\Lambda_n)+o(1)\). The proof places the Gaussian prior \(N(0,\Omega_n)\) on the template, shows that a
posterior-maximizing label orbit is stable under every single-label flip up to an
exponentially small correction, and shows that the number of unstable flips has the
limiting intensity \(\Lambda_n\) of the genie errors.

\begin{lemma}[Minimax lower bound]\label{gd:thm:C}\label{thm:converse}
Let Assumption~\ref{as:design} hold, with $p\in\Delta_\alpha$ fixed.  Let $\Theta_n$ be the class of
Assumption~\ref{as:class}, and let $\Omega_n$ be a covariance on $\R^m$ satisfying (P1)--(P3) of
Section~\ref{as:prior-conditions} with a constant $C_\Omega$.  Then, for every estimator $\hat g$, which may be
randomized and may use $p$ and $\sigma$,
\[
\inf_{x\in\Theta_n}\Prb_x\{\exists\pi\in\RP(x):\hat g=\pi\circ G\}\le \exp(-\Lambda_n)+o(1),
\]
with the $o(1)$ uniform in $\hat g$.
\end{lemma}

\subsubsection{Prior conditions and realizability}
\label{as:prior-conditions}
We state the prior conditions in the standardized model \(\sigma=1\),
obtained by replacing \(Y_i,x\) by \(Y_i/\sigma,x/\sigma\).
The conditions on a covariance \(\Omega_n\) on \(\R^m\) are
\[
\begin{aligned}
\text{(P1)}\quad &
 J_\pi\Omega_nJ_\pi^{\mathsf T}=\Omega_n
 \quad(\pi\in\GP),\\
\text{(P2)}\quad &
 \|\Omega_n\|_\op\le C_\Omega\delta_n^2/n,
 \qquad n\lambda_{\min}(\Omega_n)\to\infty,\\
\text{(P3)}\quad &
 N(0,\Omega_n)(\Theta_n)\to1.
\end{aligned}
\]
Conditions (P2) and (P3) above are conditions (P2) and (P3) of
Assumption~\ref{as:prior} of the main paper in the standardized model.
Condition (P1) of the main paper agrees with (P1) above, because
\(A_hJ_\pi=A_{\pi^{-1}(h)}\) and the map
\(z\mapsto(A_hz)_{h\in\grp}\) is injective on \(\R^m\).

Condition (P3) can be verified through two trace conditions.
The residual operator \(M_\pi\) defined in Section~\ref{gd:sec:setting} satisfies
\(\|M_\pi x\|^2=\inf_{x'\in\R^m}\sum_h\|A_hx'-A_{\pi^{-1}(h)}x\|^2\).
For constants \(\kappa',c_\psi\) and a sequence \(\epsilon_n\) as in
Assumption~\ref{as:class}, the trace conditions are
\[
\begin{aligned}
\text{(R1)}\quad &
 |\tr(D_e\Omega_nD_e^{\mathsf T})-\delta_n^2|
 \le\epsilon_n/2\quad(e\in E),\\
&\tr(D_{gh}\Omega_nD_{gh}^{\mathsf T})
 \ge(1+2\kappa')^2\delta_n^2
 \quad(\{g,h\}\notin E);\\
\text{(R2)}\quad &
 \tr(M_\pi\Omega_nM_\pi^{\mathsf T})\ge2Nc_\psi^2\delta_n^2
 \quad(\pi\notin\GP).
\end{aligned}
\]
Since \(\tr(B\Omega_nB^{\mathsf T})=\E\|Bz\|^2\) for \(z\sim N(0,\Omega_n)\) and every matrix \(B\),
(R1) is a condition on the expected squared distances \(\E\|A_gz-A_hz\|^2\), and (R2) is a condition on
\(\E\inf_{\zeta\in\R^m}\sum_h\|A_h\zeta-A_{\pi^{-1}(h)}z\|^2\).
Lemma~\ref{gd:lem:prior}(a) shows that (P2), (R1) and (R2) imply (P3) when
\(\epsilon_n\ge n^{-1/4}\) and \(C_D\) is large enough.
Lemma~\ref{gd:lem:prior}(b) shows that, conversely, (P2) and (P3) determine the traces in (R1) up to \(o(1)\) for
the pairs in \(E\).

Let $x\sim N(0,\Omega_n)$ on $\R^m$, where $\Omega_n$ satisfies
(P1)--(P3), and write $\Omega=\Omega_n$. For right translations, (P1)
means that $\Omega$ commutes with every $R_{g_0}$.
Condition (P1) makes the traces $\tr(D_{gh}\Omega D_{gh}^{\mathsf T})$ constant on $\GP$-orbits of pairs, since $D_{\pi(g)\pi(h)}=D_{gh}J_\pi^{-1}$.
By Lemma~\ref{gd:lem:prior}(b), the traces of the pairs in $E$ are smaller than the traces of the pairs outside $E$ for large $n$.
So (P1)--(P3) force $E$ to be a union of orbits.

\begin{remark}[A canonical invariant prior]\label{gd:rem:canonical}
For all matrices \(A_u\), a suitable multiple of $\Sigma_{\rm unif}^{-1}$, where $\Sigma_{\rm unif}=\sum_uA_u^{\mathsf T}A_u$ ($\succeq\Sigma_p\succ0$ on $\R^m$), satisfies
(P1) and (P2); only (P3) depends on the matrices \(A_u\) and on the class \(\Theta_n\).  For $\pi\in\GP$, the identity
$A_{\pi(u)}J_\pi=A_u$ gives $J_\pi^{\mathsf T}A_{\pi(u)}^{\mathsf T}A_{\pi(u)}J_\pi=A_u^{\mathsf T}A_u$.  Summing over $u$, and using that
$\pi$ is a bijection, gives $J_\pi^{\mathsf T}\Sigma_{\rm unif}J_\pi=\Sigma_{\rm unif}$.  So every $J_\pi$ is an isometry
of $\ip\cdot{\Sigma_{\rm unif}\,\cdot}$, even when the template map is not Euclidean-orthogonal.  Inverting,
$J_\pi\Sigma_{\rm unif}^{-1}J_\pi^{\mathsf T}=\Sigma_{\rm unif}^{-1}$.  Hence $\Omega=\omega\Sigma_{\rm unif}^{-1}$ satisfies (P1)
for every $\omega>0$.  Since $c_\Sigma I\preceq\Sigma_{\rm unif}\preceq NC_P^2I$, the choice $\omega=\omega_0\delta_n^2/n$
also satisfies (P2), with $C_\Omega=\omega_0/c_\Sigma$.
\end{remark}

\begin{lemma}[Realizability]\label{gd:lem:prior}
Let Assumption~\ref{as:design} hold, let $\Omega_n$ satisfy (P2), and let $x\sim N(0,\Omega_n)$.
\begin{enumerate}
\item[(a)] Suppose that $\epsilon_n\ge n^{-1/4}$, that $\Omega_n$ satisfies (R1) and (R2), and that $\Theta_n$ has constants
$(\kappa',C_D,c_\psi,\epsilon_n)$ with $C_D^2\ge\max\{1,5C_\Omega C_P^2C_m\}$.  Then, for $n\ge n_5$,
$\Prb\{x\in\Theta_n\}\ge1-4(N^3+N!)\exp(-n^{1/3})$, so (P3) holds.  Moreover $\RP(x)=\GP$ almost surely.
\item[(b)] Suppose that (P3) holds.  Then $\tr(D_e\Omega_nD_e^{\mathsf T})=\delta_n^2+o(1)$ for $e\in E$, and
$\tr(D_{gh}\Omega_nD_{gh}^{\mathsf T})\ge(1+\kappa')^2\delta_n^2-o(1)$ for $\{g,h\}\notin E$.
\end{enumerate}
\end{lemma}
\begin{proof}
Write $\Omega=\Omega_n$.  Let $B$ be any operator from $\R^m$ with $\|B\|_\op\le\beta$ and let $K=\Omega^{1/2}B^{\mathsf T}B\Omega^{1/2}$.  Then
$\|K\|_\op\le\beta^2C_\Omega\delta_n^2/n$ and $\tr K\le\|\Omega\|\|B\|_F^2\le\beta^2C_\Omega C_m\delta_n^2$, since
$\operatorname{rank}B\le m\le C_mn$.  So
$\|K\|_F\le C\delta_n^2n^{-1/2}$, and (T1) with $x=n^{1/3}$ gives
\[
|\|Bx\|^2-\tr(B\Omega B^{\mathsf T})|\le C\delta_n^2n^{-1/3}
\]
outside $2\exp(-n^{1/3})$.

(a) Since $\delta_n^2n^{-1/3}=o(n^{-1/4})$, the right side of the bound is at most $\epsilon_n/2$ for large $n$.  Apply the bound to:
$B=D_{gh}$ for all pairs ($\beta=2C_P$), giving (i) and (ii) by (R1), with
$\tr(D\Omega D^{\mathsf T})\le4C_P^2C_\Omega C_m\delta_n^2$, so that $\|\Delta_{gh}\|^2\le C_D^2\delta_n^2$ for large $n$;
and $B=M_\pi$ for $\pi\notin\GP$ ($\beta=\sqrt NC_P$). For the matching margin~\eqref{eq:matching-margin}, for every $\pi\notin\GP$,
\[
\inf_{\zeta\in\R^m}\max_h\|A_h\zeta-A_{\pi^{-1}(h)}x\|\ge N^{-1/2}\inf_\zeta\|\cL\zeta-S_\pi\cL x\|=N^{-1/2}\|M_\pi x\|\ge c_\psi\delta_n,
\]
using (R2).  For the almost-sure statement: if $\pi\notin\GP$, then $\ker M_\pi$ is a proper subspace and has
Gaussian measure zero, since $\Omega\succ0$.  If $\pi\in\GP$, then $M_\pi x=0$.

(b) Apply the bound to $B=D_{gh}$ for all pairs.  By (P3), for large $n$ the event on which $x\in\Theta_n$ and
$|\|D_{gh}x\|^2-\tr(D_{gh}\Omega D_{gh}^{\mathsf T})|\le C\delta_n^2n^{-1/3}$ for every pair has positive probability.
On the event, condition (i) gives $|\|D_ex\|^2-\delta_n^2|\le\epsilon_n$ for $e\in E$ and
$\|D_{gh}x\|^2\ge(1+\kappa')^2\delta_n^2$ for $\{g,h\}\notin E$.  Hence
$|\tr(D_e\Omega D_e^{\mathsf T})-\delta_n^2|\le\epsilon_n+C\delta_n^2n^{-1/3}$ for $e\in E$ and
$\tr(D_{gh}\Omega D_{gh}^{\mathsf T})\ge(1+\kappa')^2\delta_n^2-C\delta_n^2n^{-1/3}$ for $\{g,h\}\notin E$.
Both error terms are $o(1)$.
\end{proof}

\subsubsection{Reduction to single flips}
Let $[g]=\{\pi\circ g:\pi\in\GP\}$, and let $m(Y\mid g)=\int\prod_j\varphi_w(Y_j-A_{g_j}x)\,dN(0,\Omega)(x)$, with $\varphi_w$ the $N(0,I_w)$ density, be the
marginal likelihood.  Write $\pi(g)=\prod_jp_{g_j}$ for the label prior.  We write
$\mathrm{pr}(g)$ for the label prior when the notation could be confused with a permutation, and $\Pi(\cdot\mid Y)$ for the posterior of the label orbit under the prior $x\sim N(0,\Omega)$, $g_j\stackrel{\rm iid}\sim p$.

\begin{lemma}[Single flips]\label{gd:lem:flip}
Let $\mathrm{Stab}=\{\pi\in\GP:p\circ\pi=p\}$, and let $K_*=\min\{\mathrm{KL}(p\|p\circ\pi):\pi\in\GP\setminus\mathrm{Stab}\}>0$
($K_*=+\infty$ if the set is empty), where $(p\circ\pi)_u=p_{\pi(u)}$.  Let $\zeta_n=2N!\exp(-nK_*/2)$.  For every
estimator $\hat g$ and for $n\ge n_6(p,N)$,
\[
\begin{gathered}
\Prb\{\hat g\in[G]\}\le\Prb\big\{\forall i,\forall h\ne g_i:\ Q^B_{i,h}\ge-\zeta_n\big\}+\Prb(E_0^c),\\
Q^B_{i,h}=-2\log\frac{p_hf(Y_i\mid Y_{-i},G_{-i},h)}{p_{g_i}f(Y_i\mid Y_{-i},G_{-i},g_i)},
\end{gathered}
\]
where $\Prb$ is the joint distribution of $(x,G,\varepsilon)$ and $f$ is the posterior predictive density.
\end{lemma}
\begin{proof}
\[
\begin{aligned}
\Prb\{\hat g\in[G]\}&=\E\,\Pi([\hat g(Y)]\mid Y)\\
&\le\E\max_{[g]}\Pi([g]\mid Y)\\
&\le\Prb\{[G]\in\arg\max\Pi(\cdot\mid Y)\}.
\end{aligned}
\]
For the last step note that $\max\Pi\le\sum_{[g]\in\arg\max}\Pi([g]\mid Y)$.  By (P1),
\[
m(Y\mid\pi\circ g)=\int\prod\varphi_w(Y_j-A_{g_j}J_\pi^{-1}x)\,dN(0,\Omega)=m(Y\mid g),
\]
since
$J_\pi^{-1}x\sim N(0,\Omega)$.  So $\Pi([g]\mid Y)\propto m(Y\mid g)\mathrm{pr}(g)\phi(g)$, with
$\phi(g)=\sum_{\pi\in\GP}\mathrm{pr}(\pi\circ g)/\mathrm{pr}(g)$, whenever $\pi\mapsto\pi\circ g$ is injective on $\GP$, i.e.\
whenever $g$ uses every label.  (If $g$ misses a label, then $\pi\circ g=\pi'\circ g$ for some $\pi\ne\pi'$, and
$\phi$ over-counts.)  On $E_0$ every label occurs among $j\ne i$.  Hence the map is injective for both
$g\in\{G,G^{(i,h)}\}$, and $G^{(i,h)}$, the vector $G$ with the label of observation $i$ changed to $h$, is not in $[G]$.  Maximality gives
\[
m(Y\mid G)\mathrm{pr}(G)\phi(G)\ge m(Y\mid G^{(i,h)})\mathrm{pr}(G^{(i,h)})\phi(G^{(i,h)}).
\]
With
$m(Y\mid g)=m(Y_{-i}\mid g_{-i})f(Y_i\mid Y_{-i},g_{-i},g_i)$, the inequality becomes
$Q^B_{i,h}\ge-2\log\{\phi(G)/\phi(G^{(i,h)})\}$.  For $\pi\in\mathrm{Stab}$ the ratio
$\mathrm{pr}(\pi\circ g)/\mathrm{pr}(g)$ equals $1$ for every $g$, so $\phi\ge|\mathrm{Stab}|$ always.  For
$\pi\notin\mathrm{Stab}$, on $E_0$,
\[
\begin{aligned}
\log\{\mathrm{pr}(\pi\circ G)/\mathrm{pr}(G)\}
&=\sum_un_u\log(p_{\pi(u)}/p_u)\\
&\le-nK_*+Nn^{2/3}\log(1/\alpha)\le-nK_*/2.
\end{aligned}
\]
Hence
$\phi(G)\le|\mathrm{Stab}|+N!\exp(-nK_*/2)$, and $\log(1+x)\le x$ finishes the proof.
\end{proof}

\subsubsection{Bayes genie distribution and the minimax lower bound}
The rule that labels observation $i$ by minimizing $Q^B_{i,h}$ over $h$, given $G_{-i}$, is the
\emph{Bayes genie}, the posterior analogue of $\hat g^{\rm gen}$.
\begin{lemma}[Exact flip statistic]\label{gd:lem:bayesstat}
Given $(Y_{-i},G)$, $x\sim N(\bar m,V)$ with $V=(\Omega^{-1}+S_{-i})^{-1}$ and
$\bar m=V\sum_{j\ne i}A_{g_j}^{\mathsf T}Y_j$.  The predictive distribution under label $u$ is
$N(A_u\bar m,\Sigma_u)$, $\Sigma_u=I+A_uVA_u^{\mathsf T}$.  With $g=g_i$, $D=D_{gh}$, $\xi=Y_i-A_g\bar m$,
$\Upsilon_h=I-\Sigma_h^{-1}$ and $\Xi=\Sigma_g^{1/2}\Sigma_h^{-1}\Sigma_g^{1/2}-I$, exactly
\begin{equation}\label{gd:eq:QB}
\begin{split}
Q^B_{i,h}&=(D\bar m)^{\mathsf T}\Sigma_h^{-1}D\bar m+2(D\bar m)^{\mathsf T}\Sigma_h^{-1}\xi\\
&\quad+\big[\xi^{\mathsf T}(\Sigma_h^{-1}-\Sigma_g^{-1})\xi+\log\det\Sigma_h-\log\det\Sigma_g\big]+2\ell_{gh}.
\end{split}
\end{equation}
Under the joint distribution, $\xi=\Sigma_g^{1/2}Z$ with $Z\sim N(0,I_w)$ independent of $(Y_{-i},G)$, and the bracket
equals $\varrho=Z^{\mathsf T}\Xi Z-\log\det(I+\Xi)$.  On $E_0$:
$0\preceq\Upsilon_h\preceq\nu_nI$, $\|\Xi\|_\op\le\nu_n$, $\|\Xi\|_*\le3K_X$, and
$\Prb\{|\varrho|>Cn^{-1/3}\}\le4\exp(-n^{1/3})$.  Marginally given $G$, $\bar m\sim N(0,\Omega-V)$.  Finally,
\[
0\le\tr(D(S_{-i}^{-1}-V)D^{\mathsf T})\le16C_P^2C_m/(c_\Sigma^2n\lambda_{\min}(\Omega))\to0.
\]
\end{lemma}
\begin{proof}
Conjugate Gaussian updating gives the posterior and the predictive.  For \eqref{gd:eq:QB}, write
$Y_i-A_h\bar m=D\bar m+\xi$ and expand $-2\log$ of the two Gaussian densities.  $\xi=A_g(x-\bar m)+\varepsilon_i$
is $N(0,\Sigma_g)$ and independent of $Y_{-i}$.  The bracket is $Z^{\mathsf T}\Xi Z-\log\det(I+\Xi)$, because
\[
\log\det\Sigma_h-\log\det\Sigma_g=-\log\det(\Sigma_g^{1/2}\Sigma_h^{-1}\Sigma_g^{1/2}).
\]
For the bounds:
\[
\Upsilon_h=A_h(V^{-1}+A_h^{\mathsf T}A_h)^{-1}A_h^{\mathsf T}\preceq A_hVA_h^{\mathsf T},
\]
and $V\preceq S_{-i}^{-1}$.  The eigenvalues of
$I+\Xi$ lie in $[(1+\nu_n)^{-1},1+\nu_n]$.  $\Xi=(\Sigma_g-I)-\Sigma_g^{1/2}\Upsilon_h\Sigma_g^{1/2}$, so
$\|\Xi\|_*\le K_X+(1+\nu_n)K_X$.  By (T1) for indefinite $K$, with $\|\Xi\|_F^2\le3K_X\nu_n$ and $x=n^{1/3}$,
$|Z^{\mathsf T}\Xi Z-\tr\Xi|\le Cn^{-1/3}$.  Also $0\le\tr\Xi-\log\det(I+\Xi)\le\|\Xi\|_F^2$, since
$0\le x-\log(1+x)\le x^2$ for $|x|\le1/2$.  The marginal distribution of $\bar m$ follows from $x=\bar m+(x-\bar m)$ with
independent parts.  Finally,
\[
S_{-i}^{-1}-(S_{-i}+\Omega^{-1})^{-1}=(S_{-i}+S_{-i}\Omega S_{-i})^{-1}\preceq(\lambda_{\min}(\Omega)c_\Sigma^2n^2/4)^{-1},
\]
and $\|D\|_F^2\le4C_P^2C_mn$.
\end{proof}

\begin{lemma}[Bayes genie Poisson distribution]\label{gd:lem:bayespoisson}
Let $N_B=\#\{i:\min_{h\ne g_i}Q^B_{i,h}<-\zeta_n\}$.  Uniformly over $G\in E_0$,
$\E[(N_B)_k\mid G]-\Lambda_n^k\to0$ for each $k$.  Hence $\Prb(N_B=0)=\exp(-\Lambda_n)+o(1)$.
\end{lemma}
\begin{proof}
As in Lemma~\ref{gd:lem:poissonA}, $\E(N_B)_k=\sum_{\text{label sequences}}\prod_g(n_g)_{k_g}P^B_I$, where $P^B_I$ is
the probability for a fixed tuple $I$.  It suffices to show that
$P^B_I=\prod_{i\in I}\pi^B_{g_i}(1+o(1))+o(n^{-k})$ with $\pi^B_g=\sum_{h\in\nb(g)}\bPhi(\bar r_{gh})$, because
$\sum_gn_g\pi^B_g=\Lambda_n+o(1)$.

Conditioning on the remaining data gives an exact representation of the
selected observations. Let $\mathcal F=\sigma(Y_j:j\notin I)$.  Given $(\mathcal F,G)$,
$x\sim N(m^I,V^I)$ with $V^I=(\Omega^{-1}+S_{I^c})^{-1}$.  So exactly $Y_l=A_{g_l}(m^I+\eta)+\varepsilon_l$ for $l\in I$,
where $\eta\sim N(0,V^I)$ is a \emph{single} vector in $\R^m$, $\varepsilon_l\stackrel{\rm iid}\sim N(0,I_w)$, and \(\eta\) and the \(\varepsilon_l\)
are independent of each other and of $\mathcal F$.  For $i\in I$, let $V^{(-i)}=(\Omega^{-1}+S_{-i})^{-1}$ and $\bar m^{(-i)}$ be the covariance $V$ and mean $\bar m$ of Lemma~\ref{gd:lem:bayesstat} at index $i$; the leave-one-out posterior mean is given by
\[
\begin{gathered}
\bar m^{(-i)}=m^I+\Pi^{(i)},\qquad\Pi^{(i)}=V^{(-i)}\sum_{l\in I\setminus i}A_{g_l}^{\mathsf T}(A_{g_l}\eta+\varepsilon_l),\\
\xi_i=Y_i-A_g\bar m^{(-i)}=\xi^0_i-A_g\Pi^{(i)},
\end{gathered}
\]
with $\xi^0_i=A_g\eta+\varepsilon_i$ (below, $\Pi$ abbreviates the vector $\Pi^{(i)}$, unrelated to the posterior $\Pi(\cdot\mid Y)$).  We use $E_2^I$ (with $K=k$), not $E_2$, and the event
$H^I=\{\|\eta\|^2\le2\tr V^I+1\}$.  $\Prb((E_2^I)^c)\le2ke^{-n^{1/3}}$.  For $H^I$, apply (T1) with $K=V^I$:
$\|V^I\|_\op\le2/(c_\Sigma n)$ and $\|V^I\|_F\le\sqrt m\|V^I\|_\op=O(n^{-1/2})$.  With $x=cn$ for a small $c(\mathfrak c)>0$,
the deviation $2\|V^I\|_F\sqrt x+2\|V^I\|_\op x$ is at most $1$, so $\Prb((H^I)^c\mid\mathcal F)\le \exp(-cn)$.  On
$E_2^I\cap H^I$ we have $\|\Pi^{(i)}\|\le Cn^{-1/2}$.

The posterior representation allows approximation of the flip scores by
conditionally independent Gaussian statistics. Put
\[
\mathcal G_{i,h}=\|D_{gh}m^I\|^2+2\ell_{gh}+2\ip{D_{gh}m^I}{\varepsilon_i}.
\]
The decoupled statistic $\mathcal G_{i,h}$ (not the group $\grp$) is a function of
$(\mathcal F,\varepsilon_i)$, so the $(\mathcal G_{i,\cdot})_{i\in I}$ are conditionally independent Gaussians given $\mathcal F$.  By
\eqref{gd:eq:QB}, $R^B_{i,h}=Q^B_{i,h}-\mathcal G_{i,h}$ is a sum of the following terms ($m=\bar m^{(-i)}$, $D=D_{gh}$):
\begin{itemize}
\item $-(Dm)^{\mathsf T}\Upsilon_hDm$, of size $\le\nu_n\|Dm\|^2\le C\delta_n^2/n$;
\item $2\ip{Dm^I}{D\Pi}+\|D\Pi\|^2$, of size $\le C\delta_nn^{-1/2}$;
\item $2\ip{Dm^I}{A_g\eta}$: given $\mathcal F$ the cross term is $N(0,\le4\nu_n\|Dm^I\|^2)$, hence $\le C\delta_nn^{-3/8}$ outside $2\exp(-n^{1/4}/2)$;
\item $-2\ip{Dm^I}{A_g\Pi}$, of size $\le C\delta_nn^{-1/2}$;
\item $2\ip{D\Pi}{\xi}$.  The part $\ip{DV^{(-i)}A_{g_l}^{\mathsf T}(A_{g_l}\eta+\varepsilon_l)}{\varepsilon_i}$ is Gaussian in $\varepsilon_i$ given
$(\mathcal F,\eta,\varepsilon_l)$, with standard deviation $\le Cn^{-1/2}$, hence $\le Cn^{-3/8}$ outside $2\exp(-n^{1/4}/2)$.  The rest is
$\le C\|\Pi\|(\|\eta\|+\|\Pi\|)\le Cn^{-1/2}$;
\item $-2(Dm)^{\mathsf T}\Upsilon_h\xi$, of size $\le2\sqrt{\nu_n}\|Dm\|\,\|\Upsilon_h^{1/2}\xi\|\le C\delta_nn^{-1/2}$.  The covariance bound is
$\xi^{0\mathsf T}\Upsilon_h\xi^0\le2(1+\nu_n)K_X+1$ by (T1);
\item the bracket of \eqref{gd:eq:QB}, with $B=\Sigma_h^{-1}-\Sigma_g^{-1}$ (so $\|B\|\le2\nu_n$, $\|B\|_*\le2K_X$).  The bracket splits
into: $\xi^{0\mathsf T}B\xi^0-\tr(B\Sigma^I_g)$, which is $\le Cn^{-1/3}$ by (T1);
$\tr(B(\Sigma_g^I-\Sigma_g))=O(n^{-2})$; $\tr\Xi-\log\det(I+\Xi)\in[0,Cn^{-1}]$;
$2|\xi^{0\mathsf T}BA_g\Pi|\le C\sqrt n\,n^{-1}n^{-1/2}$; and $\Pi^{\mathsf T}A_g^{\mathsf T}BA_g\Pi=O(n^{-2})$.
The matrix $\Sigma^I_g=I+A_gV^IA_g^{\mathsf T}$ is the conditional covariance of $\xi^0$.
\end{itemize}
Hence
\[
\Prb(\max_{i\in I,h}|R^B_{i,h}|>n^{-1/4}\mid G)\le C(k,\mathfrak c)\exp(-n^{1/4}/2)+2ke^{-n^{1/3}}+\exp(-cn)=o(n^{-k}).
\]
We control the conditional means on a high-probability $\mathcal F$-event. Given $G$, $m^I\sim N(0,\Gamma^I)$ with $\Gamma^I=\Omega-V^I\preceq\Omega$.  The proof of
Lemma~\ref{gd:lem:prior}, applied with $\Gamma^I$ in place of $\Omega$, shows that outside
$4N^3\exp(-n^{1/3})$ all of the following hold.
\[
X^I_{gh}:=\|D_{gh}m^I\|^2=\tr(D_{gh}\Gamma^ID_{gh}^{\mathsf T})+O(\delta_n^2n^{-1/3}),
\]
and
\[
\tr(D_e\Gamma^ID_e^{\mathsf T})=\tr(D_e\Omega D_e^{\mathsf T})-\bar\kappa_e+o(1)
\]
by Lemma~\ref{gd:lem:bayesstat} and
$|\tr(D(S_{I^c}^{-1}-S_{-i}^{-1})D^{\mathsf T})|=O(k/n)$.  Hence $X^I_e=\delta_n^2-\bar\kappa_e+o(1)$ by Lemma~\ref{gd:lem:prior}(b).
For non-edges, Lemma~\ref{gd:lem:prior}(b) gives $X^I_{gh}\ge(1+\kappa')^2\delta_n^2-K_\kappa-o(1)$.
Therefore, $X^I_{hk}\ge\delta_n^2-K_\kappa-o(1)$ for every pair $h\ne k$.
For edges $\{g,h\}$ and $\{g,k\}$ at a common vertex, $D_{gh}-D_{gk}=D_{kh}$, and the cosine rule gives
\[
\ip{D_{gh}m^I}{D_{gk}m^I}
=\tfrac12\big(X^I_{gh}+X^I_{gk}-X^I_{hk}\big)
\le\tfrac12(\delta_n^2+K_\kappa)+o(1),
\]
so the correlation is at most $1/2+o(1)\le3/4$ for large $n$.

We finish by comparing the original flip probabilities with the Gaussian
approximations. Conditionally on $\mathcal F$ and on the high-probability $\mathcal F$-event above, $\mathcal G_{i,h}\sim N(X+2\ell,4X)$
with $X=X^I_{gh}$.  So
\[
\Prb\{\mathcal G_{i,h}<-\zeta_n\pm n^{-1/4}\mid\mathcal F\}=\bPhi(r_B\mp o(\delta_n^{-1})),
\]
where
$r_B=(X+2\ell)/(2\sqrt X)$.  The identity $4r_B^2=X+4\ell+4\ell^2/X$ and $X=\delta_n^2-\bar\kappa_e+o(1)$ give
$4r_B^2=\delta_n^2+4\ell-\bar\kappa_e+o(1)=4\bar r_{gh}^2+o(1)$.  Hence $|r_B-\bar r_{gh}|=o(1/\delta_n)$ and
$\bPhi(r_B)=\bPhi(\bar r_{gh})(1+o(1))$ by (T4).  The union over $h\ne g$ is handled by Bonferroni
exactly as in Lemma~\ref{gd:lem:vertex}.  Non-edges contribute $n^{-(1+\kappa')^2+o(1)}$, and pairs of edges
contribute $n^{-8/7+o(1)}$, by (T5) with $\kappa''=1/4$ and the correlation bound above.  So the conditional
probability that $i$ is counted is $\pi^B_{g}(1+o(1))+o(n^{-1})$.  The two-sided inclusion argument of Lemma~\ref{gd:lem:poissonA}
then gives $P^B_I=\prod\pi^B_{g_i}(1+o(1))+o(n^{-k})$.  The conclusion follows from (T8).
\end{proof}

\begin{proof}[Proof of Lemma~\ref{gd:thm:C}]
Let $\Pi=N(0,\Omega_n)$.  By (P3), $\Pi(\Theta_n)\to1$, and on $\Theta_n$,
$\RP(x)=\GP$.  For any $\hat g$,
\[
\inf_{\Theta_n}\Prb_x\{\hat g\in\RP(x)\circ G\}\le\Pi(\Theta_n)^{-1}\int\Prb_x\{\hat g\in[G]\}\,d\Pi(x).
\]
By
Lemmas~\ref{gd:lem:flip} and~\ref{gd:lem:bayespoisson}, the integral is at most
$\Prb(N_B=0)+\Prb(E_0^c)=\exp(-\Lambda_n)+o(1)$.  None of the bounds in the proof depends on $\hat g$.
\end{proof}

\subsection{Step 4: Completion of the proof}

\begin{proof}[Proof of Theorem~\ref{cor:minimax}(a)--(b)]
(a) The estimator is $\hat \bh=T^{K_n}(\bh^{(0)})$ with the initializer of
Section~\ref{gi:sec:init}; the estimator does not use $x$, $p$ or $\sigma$.
Fix $\eta=1/24$ in Lemma~\ref{gd:thm:B}, and let $\rho_0$ be given by~\eqref{gd:eq:rho0} with $\eta=1/24$; take $\rho=\rho_0$.
By Lemma~\ref{thm:init}, with probability $1-o(1)$ uniformly over $\Theta_n$, the initializer is within
$C_0n(\log\log n)^2/\log n\le\rho_0n$ (for large $n$) of $\varpi\circ G$ for some $\varpi\in\GP$.  By Lemma~\ref{gd:thm:B},
$\hat \bh=\varpi'\circ\hat g^{\rm gen}$ for some $\varpi'\in\GP$, with probability $1-o(1)$.  Since $\RP(x)=\GP$ is a group, the remaining claim is that $\Prb\{\hat g^{\rm gen}\in\GP\circ G\}=\Prb\{\hat g^{\rm gen}=G\}+o(1)$.  If
$\hat g^{\rm gen}=\pi\circ G$ with $\pi\ne\mathrm{id}$, then $N^{\rm gen}\ge\#\{i:\pi(g_i)\ne g_i\}\ge\alpha n/2$ on $E_0$.
By Lemma~\ref{gd:thm:A}, $N^{\rm gen}$ is tight, so the event $\{N^{\rm gen}\ge\alpha n/2\}$ has probability $o(1)$.  Then
Lemma~\ref{gd:thm:A}(c) gives $\exp(-\Lambda_n)+o(1)$, uniformly by (T9).

(b) By Assumption~\ref{as:prior}, the covariance $\Omega_n$ satisfies (P1)--(P3) of
Section~\ref{as:prior-conditions} for the class $\Theta_n$.  Hence for every $\hat g$,
$\inf_{\Theta_n}\Prb_x\{\hat g\in\RP(x)\circ G\}\le \exp(-\Lambda_n)+o(1)$
by Lemma~\ref{gd:thm:C}, with the $o(1)$ uniform in $\hat g$.  Part (a) gives
$\inf_{\Theta_n}\Prb_x\{\hat \bh\in\RP(x)\circ G\}\ge \exp(-\Lambda_n)-o(1)$; the two bounds give the minimax
identity, achieved by $\hat\bh$.  The statement on the known-template oracle is Lemma~\ref{lem:oracle}(b).
\end{proof}

\section{Proof of \texorpdfstring{Corollary~\ref{cor:small-m}}{the corollary on small template dimension}}
\label{sec:supp-small-m}

\begin{proof}
\emph{Step 1: the price vanishes.}  $D_e$ maps $\R^m$ into $\R^w$, so
$\|D_e\|_F^2\le m\|D_e\|_\op^2\le4C_P^2m$, and
\[
\bar\kappa_e\le\|(n\Sigma_p)^{-1}\|_\op\|D_e\|_F^2\le4C_P^2m/(c_\Sigma n)\to0,
\]
uniformly in $x$.  By
Lemma~\ref{gd:thm:A}(a),
\[
\Lambda_n=\lambda_0(s)\sum_e2\sqrt{p_gp_h}\exp(\bar\kappa_e/8)+o(1)=\Lambda^{\rm or}+o(1).
\]
\emph{Step 2: the estimator.}  The proof of Theorem~\ref{cor:minimax}(a) above, through
Lemmas~\ref{gd:thm:A}, \ref{gd:thm:B} and~\ref{thm:init}, uses the dimensions only through $m+w\le C_mn$ and
$m\le Nw$ (the constants of Section~\ref{gd:sec:setting} are upper bounds in $C_m$, the events
$E_0$--$E_9$ hold with the stated probabilities for every $m,w\ge1$, and the initializer works on
$\{\|\mathcal Z\|_\op^2\le c_Wn\}$), so the proof holds when $m/n\to0$.  With Step~1,
$\sup_{x\in\Theta_n}|\Prb_x\{\hat \bh\in\RP(x)\circ G\}-\exp(-\Lambda^{\rm or})|\to0$.
\emph{Step 3: optimality.}  For $x\in\Theta_n$, $\hat g^{\rm MAP}$ is an estimator told $(x,p,\sigma)$ and
$\mathrm{id}\in\RP(x)$, so by Lemma~\ref{lem:oracle}(a)--(b)
\[
\begin{aligned}
\exp(-\Lambda^{\rm or})-o(1)\le\Prb_x\{\hat g^{\rm MAP}=G\}&\le\sup_{\hat g}\Prb_x\{\hat g\in\RP(x)\circ G\}\\
&\le \exp(-\Lambda^{\rm or})+o(1)+(N!)^2(1-\alpha/2)^n,
\end{aligned}
\]
uniformly in $x\in\Theta_n$.  With Step 2 the display gives both equalities of Corollary~\ref{cor:small-m}.
No prior and no condition (P1)--(P3) are used.
\end{proof}

\section{Proof of \texorpdfstring{Corollaries~\ref{cor:binary} and~\ref{cor:two-cluster}}{Corollaries for binary signs and two clusters}}
\label{sec:supp-binary-cor}
\label{sec:supp-two-cluster-cor}

Both corollaries follow from Theorem~\ref{cor:minimax} after we check
Assumptions~\ref{as:design}--\ref{as:prior}. In both models, \(\GP\)
contains both permutations of the two labels, because swapping the signs is
offset by \(x\mapsto-x\) and swapping the clusters is offset by
swapping the centers. Therefore, the matching
margin~\eqref{eq:matching-margin} and condition (R2) are vacuous.

Assumption~\ref{as:design} holds in both models. For binary signs,
\(A_{\pm1}=\pm I_m\), so \(C_P=1\), \(\Sigma_p=I_m\), \(c_\Sigma=1\) and
\(C_m=3\gamma\) for large \(n\). For two clusters, \(A_ux=\mu_u\), so
\(C_P=1\), \(\Sigma_p=\mathrm{diag}(p_1I_w,p_2I_w)\),
\(c_\Sigma=\min\{p_1,p_2\}\) and \(m+w=3w\le4\beta n\) for large \(n\).

Assumption~\ref{as:prior} holds with \(\Omega_n=\omega_nI_m\), where
\(\omega_n=\delta_n^2/(4m)\) for binary signs and
\(\omega_n=\delta_n^2/(2w)\) for two clusters. In both models \(\Omega_n\) is
a multiple of \(\Sigma_{\rm unif}^{-1}\), so Remark~\ref{gd:rem:canonical}
gives (P1). Since \(m\ge\gamma n/2\) and \(w\ge\beta n/2\) for large \(n\),
\(\|\Omega_n\|_\op=O(\delta_n^2/n)\), and \(n\lambda_{\min}(\Omega_n)\) is of
order \(\delta_n^2\to\infty\), so (P2) holds. The single pair \(e\) has
\(\tr(D_e\Omega_nD_e^{\mathsf T})=4m\omega_n=\delta_n^2\) for binary signs and
\(2w\omega_n=\delta_n^2\) for two clusters, so (R1) holds. Therefore,
Lemma~\ref{gd:lem:prior}(a) gives (P3) when \(\epsilon_n\ge n^{-1/4}\) and
\(C_D^2\ge\max\{1,5C_\Omega C_m\}\).

It remains to compute the limits. For binary signs,
\(\lambda_e=\lambda_0(s)\) and \(\bar\kappa_e=4m/n\to4\gamma\), so
\(\Lambda_n\to\lambda_0(s)\exp(\gamma/2)\). For two clusters,
\(\lambda_e=2\sqrt{p_1p_2}\,\lambda_0(s)\) and
\(\bar\kappa_e=(w/n)(1/p_1+1/p_2)=w/(np_1p_2)\to\kappa\), so
\(\Lambda_n\to\Lambda^{\rm or}\exp(\kappa/8)\). \qed

\section{Projected \texorpdfstring{\(C_4\)}{C4} satisfies the assumptions}
\label{sec:supp-c4}

Theorem~\ref{cor:minimax} applies to the model of Example~\ref{ex:c4} when
\(p\) does not depend on \(n\), \(k/n\to\eta\in(0,\infty)\), \(E\) is the set
of the four closest pairs, \(\epsilon_n\ge n^{-1/4}\), \(\kappa'\) and
\(c_\psi\) are small enough and \(C_D\) is large enough. We call the graph
with vertex set \(\Zint_4\) and edge set \(E\) the 4-cycle.

Write \(x=(x_1,x_2)\) with \(x_1,x_2\in\R^k\). The projected means are
\(A_0x=x_1\), \(A_1x=-x_2\), \(A_2x=-x_1\) and \(A_3x=x_2\).

\emph{Assumption~\ref{as:design}.} Each \(A_u\) selects one block of \(x\)
with a sign, so \(\|A_u\|_\op=1\). The matrix \(\Sigma_p\) is block diagonal
with blocks \((p_0+p_2)I_k\) and \((p_1+p_3)I_k\), so
\(\lambda_{\min}(\Sigma_p)\ge2\alpha\) for \(p\in\Delta_\alpha\). Finally,
\(m+w=3k\le C_mn\) with \(C_m=6\eta\) for large \(n\).

\emph{Generic symmetry group.} The range of \(z\mapsto(A_hz)_{h\in\grp}\) is
\(V=\{(a,b,-a,-b):a,b\in\R^k\}\), and the orthogonal complement of \(V\) is
\(\{(c,d,c,d):c,d\in\R^k\}\). Projecting \((A_{\pi^{-1}(h)}x)_{h\in\grp}\)
onto the orthogonal complement of \(V\) gives
\[
 \|M_\pi x\|^2=\tfrac12\big\{\|A_{\pi^{-1}(0)}x+A_{\pi^{-1}(2)}x\|^2
 +\|A_{\pi^{-1}(1)}x+A_{\pi^{-1}(3)}x\|^2\big\}.
\]
The sum of the projected means of an antipodal pair \(\{0,2\}\) or
\(\{1,3\}\) is zero. If \(\pi\) maps the antipodal pairs to antipodal pairs,
then \(M_\pi x=0\) for every \(x\). Otherwise, \(\pi^{-1}(\{0,2\})\) is an
edge of the 4-cycle, and
\(\|M_\pi x\|^2\in\{\|x_1-x_2\|^2,\|x_1+x_2\|^2\}\), which is positive for
almost every \(x\). Therefore, \(\GP\) is the group \(D_4\) of the eight
permutations that map antipodal pairs to antipodal pairs.

\emph{Prior.} Let \(\Omega_n=\omega_nI_{2k}\) with \(\omega_n=\delta_n^2/(2k)\).
Since \(\Sigma_{\rm unif}=\sum_uA_u^{\mathsf T}A_u=2I_{2k}\), the matrix
\(\Omega_n\) is a multiple of \(\Sigma_{\rm unif}^{-1}\), and
Remark~\ref{gd:rem:canonical} gives (P1). Since \(k\ge\eta n/2\) for large
\(n\), we have \(\|\Omega_n\|_\op\le\delta_n^2/(\eta n)\) and
\(n\lambda_{\min}(\Omega_n)=n\delta_n^2/(2k)\to\infty\), so (P2) holds with
\(C_\Omega=1/\eta\).

\emph{Trace conditions.} The differences of the projected means are
\(D_{01}x=x_1+x_2\), \(D_{12}x=x_1-x_2\), \(D_{23}x=-x_1-x_2\),
\(D_{30}x=x_2-x_1\), \(D_{02}x=2x_1\) and \(D_{13}x=-2x_2\). Therefore,
\(\tr(D_e\Omega_nD_e^{\mathsf T})=2k\omega_n=\delta_n^2\) for the four
edges, and \(\tr(D_e\Omega_nD_e^{\mathsf T})=4k\omega_n=2\delta_n^2\) for the
two antipodal pairs. Condition (R1) holds with \(E\) the 4-cycle when
\((1+2\kappa')^2\le2\). For \(\pi\notin\GP\), the quadratic form
\(\|M_\pi x\|^2=\|x_1\mp x_2\|^2\) has trace \(2k\), so
\(\tr(M_\pi\Omega_nM_\pi^{\mathsf T})=2k\omega_n=\delta_n^2\). Condition
(R2), \(\tr(M_\pi\Omega_nM_\pi^{\mathsf T})\ge8c_\psi^2\delta_n^2\), holds
when \(c_\psi\le1/(2\sqrt2)\).

\emph{Conclusion.} Lemma~\ref{gd:lem:prior}(a) gives (P3) when
\(\epsilon_n\ge n^{-1/4}\) and \(C_D^2\ge\max\{1,5C_\Omega C_m\}\).
Therefore, Theorem~\ref{cor:minimax} applies. \qed

\section{The initializer and its accuracy}
\label{gi:sec:init}

Algorithm~\ref{alg:init} assigns coarse labels of which a vanishing fraction
is wrong, up to one relabeling in \(\GP\). The algorithm uses neither
\(\alpha\), \(\sigma\) nor \(\delta_n\).
Lines~\ref{alg:l-proj}--\ref{alg:l-clust-end} build on the spectral
projection and single-linkage clustering of Achlioptas and
McSherry~\cite{AchlioptasMcSherry2005}. After centering, the \(N\) projected means lie in a subspace of
dimension at most \(N-1\), and the top \(N-1\) eigenvectors of the sample
covariance matrix \(\hat\Sigma\) of the observations approximately span this subspace. Therefore, projecting onto
these eigenvectors keeps the differences between the projected means
and removes the noise in the other \(w-N+1\) directions. Single linkage then joins two projected observations whose distance is at
most a radius \(\hat r\). Observations with the same label are joined and
observations with different labels are not, provided that \(\hat r\) is
small compared with the separation \(\sigma\delta_n\) of the projected
means and large compared with the projected noise. Line~\ref{alg:l-clust}
takes \(\hat r=\lambda_{\max}(\hat\Sigma)^{1/2}/\log\log n\), where \(\lambda_{\max}\) is
the largest eigenvalue. The largest eigenvalue of \(\hat\Sigma\) has the order of \(\sigma^2\delta_n^2\), so
\(\hat r\) satisfies both conditions without knowing \(\sigma\) or
\(\delta_n\).

However, in the critical window, a few observations in the tails of the
noise lie
between two clusters and can chain the two clusters together. Therefore, as in
DBSCAN~\cite{EsterEtAl1996}, Line~\ref{alg:l-comp} restricts single
linkage to core points, the observations with at least \(n/\log\log n\)
neighbors. Lines~\ref{alg:l-match}--\ref{alg:l-match-end} name the
clusters by matching the cluster means to the projected means of a single
template through~\eqref{eq:matching-cost}.

\begin{algorithm}[!htbp]
\small
\caption{Initializer}
\label{alg:init}
\begin{minipage}{.945\linewidth}
\begin{algorithmic}[1]
\Require observations \(Y_1,\dots,Y_n\in\R^w\); matrices \(A_u=PR_u\), \(u\in\grp\)
\Ensure coarse label vector \(\bh^{(0)}\in\grp^n\)\hfill\tikzmark{algright}
\State \tikzmark{projtop}\(\bar Y\gets n^{-1}\sum_iY_i\) and \(\hat\Sigma\gets n^{-1}\sum_i(Y_i-\bar Y)(Y_i-\bar Y)^{\mathsf T}\)\label{alg:l-proj}
\State \tikzmark{projbot}\(X_i\gets\hat\Pi(Y_i-\bar Y)\), where \(\hat\Pi\) projects onto the top \(\min\{N-1,w\}\) eigenvectors of \(\hat\Sigma\)\label{alg:l-proj-end}
\State \tikzmark{clustop}\(\hat r\gets\lambda_{\max}(\hat\Sigma)^{1/2}/\log\log n\) and \(\mathcal N_i\gets\{j\ne i:\|X_i-X_j\|\le\hat r\}\) for \(i=1,\dots,n\)\label{alg:l-clust}
\State \(C_1,\dots,C_{\hat N}\gets\) components of the neighbor graph on \(\mathcal C=\{i:\#\mathcal N_i\ge n/\log\log n\}\)\label{alg:l-comp}
\State \textbf{for} \(i\notin\mathcal C\) \textbf{do} add \(i\) to the cluster \(C_k\) that contains \(\arg\min_{j\in\mathcal C}\|X_i-X_j\|\)\label{alg:l-add}
\State \tikzmark{clusbot}\textbf{if} \(\hat N\ne N\) \textbf{then return} an arbitrary label vector\label{alg:l-clust-end}
\State \tikzmark{nametop}\(\hat\pi\gets\arg\min_\pi F(\pi)\) over bijections \(\pi:\{1,\dots,N\}\to\grp\), where\label{alg:l-match}
\begin{equation}
 F(\pi)=\min_{\zeta\in\R^m}\sum_{k=1}^N\#C_k\,\|\bar Y_k-A_{\pi(k)}\zeta\|^2,
 \qquad \bar Y_k=\frac1{\#C_k}\sum_{i\in C_k}Y_i
 \label{eq:matching-cost}
\end{equation}
\State \tikzmark{namebot}\Return \(\bh^{(0)}\), where \(\bh^{(0)}_i=\hat\pi(k)\) for \(i\in C_k\), \(k=1,\dots,N\)\label{alg:l-match-end}\algbrace{projtop}{projbot}{Projection}\algbrace{clustop}{clusbot}{Clustering}\algbrace{nametop}{namebot}{Naming}
\end{algorithmic}
\end{minipage}
\end{algorithm}

In the analysis, we write \(\hat C\) for \(\hat\Sigma\),
\(\hat a=\lambda_1(\hat C)^{1/2}\), \(L_n=\log\log n\), \(a_u=A_ux\) and
\(\bar a_q=\sum_uq_ua_u\). Ties and eigenvectors are resolved by fixed
deterministic conventions, and a fixed label vector is returned if \(n<3\),
\(\hat r=0\) or no core point exists.

Algorithm~\ref{alg:main} runs in polynomial time.
\phantomsection\label{gi:sec:cost}%
The initializer costs \(O(nwN)\) per iteration of the eigenvector
computation, \(O(n^2N)\) for the neighbor graph, and
\(O(N!(Nwm^2+m^3))\) for the matching step, where \(N\) is fixed. One
refinement step needs only the \(N\) matrix inverses
\(S_{(g)}^{-1}=(S(\bh)-A_g^{\mathsf T}A_g)^{-1}\), because
\(\hat x_{-i}(\bh)=S_{(\bh_i)}^{-1}\{\sum_jA_{\bh_j}^{\mathsf T}Y_j-A_{\bh_i}^{\mathsf T}Y_i\}\).
Therefore, one step costs \(O(Nm^3+N^2m^2+n(Nwm+m^2))\) after the matrices
\(A_u^{\mathsf T}A_u\) have been computed once.

\begin{lemma}[Initializer]
\label{thm:init}
Under Assumptions~\ref{as:model}, \ref{as:design} and~\ref{as:class} of the main paper,
there is \(C_0\), depending only on \((\alpha,C_D,C_m,N,c_\psi)\), such that with probability
\(1-o(1)\) uniformly over \(\Theta_n\), the output \(\bh^{(0)}\) of Algorithm~\ref{alg:init} satisfies
\[
 \min_{\varpi\in\GP}\#\{i:\bh^{(0)}_i\ne\varpi(g_i)\}\le C_0\,\frac{n(\log\log n)^2}{\log n}.
\]
\end{lemma}

The proof is written with $\delta_n$ for the closest projected distance.  Under
(i) every lower bound below for the closest projected distance holds with
$\delta_n^-=(\delta_n^2-\epsilon_n)^{1/2}=\delta_n(1-o(1))$ as the distance, and the upper bounds go
through (ii) and are unchanged.

\begin{proof}
We prove the claim on two events that hold with high probability. With probability $1-o(1)$ the following hold.
$F_1$: $\|\mathcal Z\|_{\rm op}^2\le c_Wn$, with $c_W=2(1+\sqrt{C_m+1})^2$ ((T3); uses
$w\le C_mn$).
$F_2$: $n_u\ge\alpha n/2$ for every $u$ ((T6)).
On $F_1$, for every $S\subseteq[n]$, $\|\sum_{i\in S}\varepsilon_i\|=\|\mathcal Z^{\mathsf T}\mathbf1_S\|\le
\sqrt{c_Wn|S|}$.  Everything below is deterministic on $F_1\cap F_2$, so the bounds hold
for the data-dependent $\hat\Pi$ and clusters.

\emph{Step 1: covariance decomposition.}  Write
\[
 \begin{gathered}
 \hat C=B+E_c+E_c^{\mathsf T}+Q,\qquad
 B=\sum_uq_u(a_u-\bar a_q)(a_u-\bar a_q)^{\mathsf T},\\
 E_c=\frac1n\sum_u(a_u-\bar a_q)s_u^{\mathsf T},\quad
 Q=\frac1n\sum_i(\varepsilon_i-\bar\varepsilon)(\varepsilon_i-\bar\varepsilon)^{\mathsf T},
 \end{gathered}
\]
with $s_u=\sum_{i:g_i=u}\varepsilon_i$.  The term $\sum_i(a_{g_i}-\bar a_q)\bar\varepsilon^{\mathsf T}$
vanishes because $\sum_i(a_{g_i}-\bar a_q)=0$.  By (ii),
$\|a_u-\bar a_q\|\le C_D\delta_n$, so
\[
\|E_c\|\le n^{-1}\sum_u\|a_u-\bar a_q\|\|s_u\|\le NC_D\sqrt{c_W}\,\delta_n=:C_1\delta_n,
\]
and $0\preceq Q\preceq \mathcal Z^{\mathsf T}\mathcal Z/n$ gives $\|Q\|\le c_W$.  The matrix $B$ is the scatter of
$N$ points, so $\operatorname{rank}B\le N-1$ and $\lambda_N(B)=0$.

\emph{Step 2: what the projection keeps.}  Put $E=E_c+E_c^{\mathsf T}+Q$ and $\Pi^\perp=I-\hat\Pi$.
Step 2 assumes $N\le w$, so that $\lambda_N(\hat C)$ is defined and $\operatorname{rank}B\le N-1<w$
(the Courant--Fischer step below is a dimension count).  If $w\le N-1$, then $\hat\Pi=I$, $\Pi^\perp=0$,
and the bounds of Step 2 hold trivially.  For $N\le w$, $\|\Pi^\perp\hat C\Pi^\perp\|=\lambda_N(\hat C)\le\lambda_N(B)+\|E\|\le\|E\|$, so
\[
\|\Pi^\perp B\Pi^\perp\|\le\|\Pi^\perp\hat C\Pi^\perp\|+\|E\|\le2\|E\|\le
2(2C_1\delta_n+c_W).
\]
Since $B\succeq q_u(a_u-\bar a_q)(a_u-\bar a_q)^{\mathsf T}$ and $q_u\ge\alpha/2$,
\[
 \|\Pi^\perp(a_u-\bar a_q)\|^2\le\frac{2}{\alpha}\cdot2(2C_1\delta_n+c_W),\qquad
 \|\Pi^\perp(a_g-a_h)\|\le C_2\sqrt{\delta_n}.
\]
Hence the projected centers $b_u=\hat\Pi(a_u-\bar a_q)$ satisfy
$\|b_g-b_h\|\ge\delta_n-C_2\sqrt{\delta_n}$ for $g\ne h$.  No eigen-gap condition is needed,
because only the residual energy of the signal outside $\hat\Pi$ enters.

\emph{Step 3: the scale estimate.}  For a closest pair $g,h$, one of $a_g,a_h$ is at distance
$\ge\delta_n/2$ from $\bar a_q$, so $\lambda_1(B)\ge(\alpha/2)\delta_n^2/4$.  Also
$\lambda_1(B)\le\tr B\le C_D^2\delta_n^2$, and
\[
|\lambda_1(\hat C)-\lambda_1(B)|\le\|E\|\le2C_1\delta_n+c_W=O(\delta_n).
\]
Take $n$ large enough that
\[
 \|E\|\le\tfrac{3}{32}\alpha\delta_n^2\qquad\text{and}\qquad\|E\|\le3C_D^2\delta_n^2 ,
\]
which holds once $2C_1\delta_n+c_W\le3\alpha\delta_n^2/32$; the second bound then follows, since $\alpha\le1\le C_D$.
The two bounds give $\lambda_1(\hat C)\ge\alpha\delta_n^2/32$ and $\lambda_1(\hat C)\le4C_D^2\delta_n^2$, that is,
\[
 c_0\delta_n\le\hat a\le C_0'\delta_n,\qquad c_0=\tfrac12\sqrt{\alpha/8},\quad C_0'=2C_D.
\]
\emph{Step 4: good and bad points.}  Call $i$ \emph{good} if
$\|\hat\Pi\varepsilon_i\|\le\rho_n:=c_0\delta_n/(4L_n)$, and \emph{bad} otherwise.  Since
\[
\sum_i\|\hat\Pi\varepsilon_i\|^2=\|\mathcal Z \hat\Pi\|_F^2\le(N-1)\|\mathcal Z\|^2_{\rm op},
\]
\[
 \#\text{bad}\le\frac{(N-1)c_Wn}{\rho_n^2}=\frac{16(N-1)c_W}{c_0^2}\cdot\frac{nL_n^2}{\delta_n^2}
 =O\Big(\frac{n(\log\log n)^2}{\log n}\Big)=o(n).
\]
Write $X_i=c_{g_i}+\hat\Pi\varepsilon_i$ with $c_u=b_u-\hat\Pi\bar\varepsilon$.  Then:
(a) two good points with the same label are at distance $\le2\rho_n=c_0\delta_n/(2L_n)<\hat r$;
(b) $\|c_g-c_h\|=\|b_g-b_h\|\ge\delta_n-C_2\sqrt{\delta_n}$ for $g\ne h$;
(c) $\hat r+\rho_n\le 2C_0'\delta_n/L_n=o(\delta_n)$.

\emph{Step 5: the core graph has exactly $N$ components, one per label.}
Step 5 uses two strict inequalities, both valid for large $n$:
\[
 \|c_g-c_h\|>3\hat r+2\rho_n\ \ (g\ne h),\qquad \#\text{bad}<n/L_n .
\]
The first follows from (b) and (c), since $\delta_n-C_2\sqrt{\delta_n}-3\hat r-2\rho_n=\delta_n(1-o(1))$.  The second
follows from Step~4: $(N-1)c_Wn/\rho_n^2<n/L_n$ is equivalent to $16(N-1)c_WL_n^3<c_0^2\delta_n^2$.
Every good point is core: by $F_2$ and Step~4 the point's label class has at least
$\alpha n/2-\#\text{bad}\ge n/L_n$ good points, all within $\hat r$ of that point by (a).  Every core
point $i$ has at least $n/L_n>\#\text{bad}$ neighbors, hence a good neighbor $j$, so
$X_i\in\mathcal B_{g_j}:=\{x:\|x-c_{g_j}\|\le\rho_n+\hat r\}$.  By the first inequality the balls
$\mathcal B_u$ (radius $\rho_n+\hat r$) are pairwise at distance $>\hat r$, so no edge joins core points
in different balls.  Within $\mathcal B_u$, the good points of label $u$ form a clique by (a),
and every core point in $\mathcal B_u$ has a good neighbor, which by disjointness has label
$u$.  So the core points of $\mathcal B_u$ form one component, and $\hat N=N$.  Every point outside
the component corresponding to the point's label is bad: good points are core and lie in the ball of the label of the good point.
Each ball $\mathcal B_u$ contains exactly one component, so distinct components carry
distinct labels and $k\mapsto u_k$ is a bijection.  Hence, writing $u_k$ for the label of
the good points in $C_k$ (all of which lie in $C_k$, so $|C_k|\ge\alpha n/2-o(n)$),
\[
 \#\{i\in C_k:g_i\ne u_k\}\le\#\text{bad},\qquad |C_k|\ge\alpha n/4 .
\]
\emph{Step 6: matching.}  Write $\bar Y_k=a_{u_k}+\nu_k$.  Then
\[
\begin{aligned}
\nu_k&=\frac1{|C_k|}\sum_{i\in C_k:g_i\ne u_k}(a_{g_i}-a_{u_k})+\frac1{|C_k|}\sum_{i\in C_k}\varepsilon_i,\\
\|\nu_k\|&\le\frac{\#\text{bad}\cdot C_D\delta_n}{\alpha n/4}+\sqrt{\frac{c_Wn}{\alpha n/4}}\le C_\nu,
\end{aligned}
\]
because $\#\text{bad}\cdot\delta_n/n=O(L_n^2/\delta_n)\to0$.  Let $\pi^*(k)=u_k$.  Taking $\zeta=x$,
$F(\pi^*)\le\sum_k|C_k|\|\nu_k\|^2\le nC_\nu^2$.  For any bijection $\pi$, put
$\varpi=\pi\circ(\pi^*)^{-1}\in\mathfrak S_{\grp}$, so cluster $k$ (true label $u_k$) is
named $\varpi(u_k)$. If $\varpi\notin\GP$, then by the matching margin~\eqref{eq:matching-margin}, for every $\zeta$ some
$h=\varpi(u_k)$ has $\|A_h\zeta-a_{\varpi^{-1}(h)}\|\ge c_\psi\delta_n$. Hence
\[
 F(\pi)\ge\frac{\alpha n}4\big(c_\psi\delta_n-C_\nu\big)^2>nC_\nu^2\ge F(\pi^*)
\]
for large $n$, uniformly in $\pi$.  The first inequality uses
$\|\bar Y_k-A_h\zeta\|\ge c_\psi\delta_n-\|\nu_k\|\ge c_\psi\delta_n-C_\nu$ and needs $C_\nu\le c_\psi\delta_n$, so that
the lower bound $c_\psi\delta_n-C_\nu$ can be squared.  Given $C_\nu\le c_\psi\delta_n$, the second holds if and only if
$c_\psi\delta_n>C_\nu(1+2/\sqrt\alpha)$.  The inequality $c_\psi\delta_n>C_\nu(1+2/\sqrt\alpha)$ makes ``large $n$'' explicit in the comparison of $F(\pi)$ with $F(\pi^*)$, and also implies $C_\nu\le c_\psi\delta_n$. So $\hat\varpi:=\hat\pi\circ(\pi^*)^{-1}\in\GP$. Then
$\bh^{(0)}_i=\hat\pi(k)=\hat\varpi(u_k)=\hat\varpi(g_i)$ for every $i\in C_k$ with $g_i=u_k$, and the
number of exceptions is at most $\#\text{bad}$.

The bounds are uniform because all constants depend only on $(\alpha,C_D,C_m,N,c_\psi)$, and the events
$F_1,F_2$ do not involve $x$. \end{proof}

\section{Experimental protocols}
\label{sec:supp-protocols}

This section gives the settings that are needed to interpret the tables and
figures.

\subsection{Simulations in the critical window}
\label{sec:supp-new-numerics}

The simulations in Section~\ref{sec:exp-critical-window} of the main paper use
Gaussian noise and, except for two clusters, \(\delta_n^2/4=2\log n-\log\log n\),
which is \(s=0\). A trial is a success only if every label is correct up to
one common relabeling in \(\GP\).

The binary experiments (Tables~\ref{tab:binary}--\ref{tab:refinements}) use
\(x=t_ne_1\) with \(t_n=\delta_n/2\), \(e_1\) the first coordinate vector and
\(m=\operatorname{round}(\gamma(n-1))\). The comparison of refinements runs at
most \(30\) updates.

The two-cluster experiment (Table~\ref{tab:unbalanced}) uses
\(\mu_{1,2}=c_0\pm v\) with \(c_0\sim N(0,\sigma^2I_w)\), \(v\) of uniformly
random direction, \(\|v\|=\|\Delta\|/2\), \(\Delta=\mu_1-\mu_2\) and
\(\sigma=1.7\). At most \(10\) updates follow the spectral start. Every rule
except the oracle uses the pooled within-cluster estimate \(\hat\sigma^2\), and
using the true \(\sigma\) gives the same results to three decimals. The gain
in the last row and its standard error are computed on the same trials.

The projected experiments (Table~\ref{tab:projected}) start the refinement
from labels with \(10\%\) errors. In projected \(C_4\), \(x_1\perp x_2\) with
\(\|x_1\|^2=\|x_2\|^2=\delta_n^2/2\), and at most \(15\) updates are run. In
projected \(\Zint_3\), the entries of \(P\) are random and fixed across
trials, and the template is drawn from \(N(0,\omega I)\) with
\(\omega=\delta_n^2/\tr\{(A_g-A_h)(A_g-A_h)^{\mathsf T}\}\) for a closest pair
\(\{g,h\}\), so that closest pairs have mean squared distance \(\delta_n^2\).

The spectral start used in the binary and two-cluster experiments satisfies
the condition on the start in Lemma~\ref{gd:thm:B}, as the following lemma
shows. For binary signs with equal frequencies, the hollow-Gram update is the
refinement step with \(\hat p\) replaced by \(p\), and the prior term \(T_p\) in the
proof of Lemma~\ref{gd:lem:contr} is zero.
Therefore, the refinement from the spectral start achieves the success
probability in Theorem~\ref{cor:minimax}(a) in these two models.

\begin{lemma}[Spectral start]\label{ub:lem:init}
Consider two clusters with \(w/n\to\beta\in(0,\infty)\), and take \(\sigma=1\).
Let \(\Delta=\mu_1-\mu_2\) and \(\tilde Y_i=Y_i-\bar Y\), let \(\hat u\) be a unit top eigenvector of
\(\hat S=n^{-1}\sum_i\tilde Y_i\tilde Y_i^{\mathsf T}\), and set
\(\bh^{(0)}_i=1\) if \(\ip{\tilde Y_i}{\hat u}\ge0\) and \(\bh^{(0)}_i=2\)
otherwise. On \(E_0\cap E_1\) of Section~\ref{sec:supp-general} and on the event
\(\|\xi\|^2\le2\beta+1\) below, whose complement has probability at most \(\exp(-cn)\),
the spectral start has at most \(4c_Wn/(q_{\min}^2\delta^2)=O(n/\log n)\)
mistakes for one of the two orientations of \(\hat u\). In the bound,
\(\delta=\|\Delta\|\), \(q_u=n_u/n\) is the true frequency of cluster \(u\), and \(q_{\min}=\min_uq_u\).
For binary signs with \(m/n\to\gamma\), the signs of
\(\ip{Y_i}{\hat u}\), where \(\hat u\) is a unit top eigenvector of
\(n^{-1}\sum_iY_iY_i^{\mathsf T}\), also have \(O(n/\log n)\) mistakes with
probability \(1-o(1)\), up to a common sign.
\end{lemma}
\begin{proof}
Let \(a_i=q_2\) if \(g_i=1\) and \(a_i=-q_1\) if \(g_i=2\). Then
\(\tilde Y_i=a_i\Delta+(\varepsilon_i-\bar\varepsilon)\), and since
\(\sum_ia_i=0\),
\[
 \hat S=q_1q_2\Delta\Delta^{\mathsf T}+\Delta\xi^{\mathsf T}+\xi\Delta^{\mathsf T}
 +n^{-1}\tilde{\mathcal Z}^{\mathsf T}\tilde{\mathcal Z},\qquad
 \xi=\frac1n\sum_ia_i\varepsilon_i\sim N\Big(0,\frac{q_1q_2}nI_w\Big),
\]
with \(\tilde{\mathcal Z}=(I-\mathbf 1\mathbf 1^{\mathsf T}/n)\mathcal Z\). By (T1),
\(\|\xi\|^2\le2\beta+1\) outside probability \(\exp(-cn)\). On \(E_1\) the
perturbation of \(q_1q_2\Delta\Delta^{\mathsf T}\) has operator norm at most
\(2\delta\|\xi\|+c_W\le C(\delta+1)\), and the eigengap is \(q_1q_2\delta^2\).
By (T10),
\(\sin\angle(\hat u,\Delta)\le C/\delta\). Choose the orientation with
\(\ip{\hat u}\Delta\ge0\), so that \(\cos\angle(\hat u,\Delta)\ge1/2\) for large
\(n\). A mistake then needs
\(|\ip{\varepsilon_i-\bar\varepsilon}{\hat u}|\ge q_{\min}\delta/2\), and
counting the mistake set \(M_0=M(\bh^{(0)})\) of the spectral start gives
\(|M_0|\le4\|\tilde{\mathcal Z}\|_\op^2/(q_{\min}^2\delta^2)\le4c_Wn/(q_{\min}^2\delta^2)\).

For binary signs, the same argument applies without centering, with
\(a_i=g_i\), \(x\) in place of \(\Delta\), and \(1\) in place of
\(q_1q_2\) and \(q_{\min}\).
\end{proof}

\subsection{Pilot-free multi-antenna detection}
\label{sec:supp-application}
\label{sec:supp-simo}

The conclusions of Section~\ref{sec:application} of the main paper also hold
on a grid of twelve pairs \((n,N_{\rm r})\), shown in
Table~\ref{tab:supp-simo-grid}, and Table~\ref{tab:supp-simo-energy} gives the
energy comparison with pilot receivers. We ran this study and the
diffraction study once and did not tune any setting on the outcomes.

The simulation implements \eqref{eq:simo} with \(N_0=1\) and the channel
direction drawn from the standard complex Gaussian distribution on
\(\mathbb C^{N_{\rm r}}\) and normalized per block. The symbols are \(\pm1\) in
binary phase-shift keying (BPSK) and the four powers of the imaginary unit in
quadrature phase-shift keying (QPSK). For QPSK, \(\grp=\Zint_4\), and
\(A_u=R_u\) is multiplication by the \(u\)th power of the imaginary unit on
\(\mathbb C^{N_{\rm r}}\cong\R^{2N_{\rm r}}\). Our receiver, ``ours'' in the tables, iterates hollow-Gram
updates to a fixed point (cap \(100\)). The pilot receivers use \(L\) additional known symbols, and \(L^\ast\) is the smallest \(L\) at
which the exact pilot success reaches the success of our receiver;
``unresolved'' means that the upper end of the \(95\%\) interval for \(L^\ast\) reaches the
coherent success. Noise is paired across receivers. The study uses
\(1000\) blocks per BPSK cell and \(800\) per QPSK cell. For QPSK, the
finite-\(n\) formula is \(\exp\{-2n\bPhi(r)\}\) with
\(r=\mathrm{SNR}/\sqrt{\mathrm{SNR}+N_{\rm r}/(n-1)}\). In decibels, the
loss from not knowing \(h\) is \(10\log_{10}\{1+\gamma_n/(2\,\mathrm{SNR})\}\).

\begin{table}[t]
\centering\small
\caption{BPSK grid at the coherent-\(90\%\) SNR (\(1000\) blocks per cell,
standard error at most \(0.016\)).  Spectral and Lloyd coincide to three
decimals except in three cells, where the two receivers differ by at most \(0.003\); the
spectral column shows the spectral value.  Updates stopped after
\(\lceil\log n\rceil\) steps give the same success as the fixed point in every cell.}
\label{tab:supp-simo-grid}
{\footnotesize\setlength{\tabcolsep}{4pt}\begin{tabular}{@{}rrccccccccc@{}}
\toprule
\(n\) & \(N_{\rm r}\) & \(\gamma_n\) & SNR (dB) & coherent & ours & spectral & soft EM &
finite-\(n\) & limit & \(L^\ast\) sim.\ [95\%] / theory\\
\midrule
128 & 16  & 0.25 & 6.95 & 0.909 & 0.896 & 0.893 & 0.896 & 0.887 & 0.877 & unresolved / 125\\
128 & 64  & 1.01 & 6.95 & 0.892 & 0.839 & 0.840 & 0.840 & 0.841 & 0.826 & 124 [94, 189] / 127\\
128 & 128 & 2.02 & 6.95 & 0.914 & 0.780 & 0.763 & 0.775 & 0.769 & 0.728 & 138 [117, 169] / 128\\
128 & 256 & 4.03 & 6.95 & 0.887 & 0.581 & 0.536 & 0.538 & 0.601 & 0.420 & 121 [112, 132] / 128\\
256 & 16  & 0.13 & 7.48 & 0.902 & 0.899 & 0.897 & 0.899 & 0.893 & 0.886 & unresolved / 249\\
256 & 64  & 0.50 & 7.48 & 0.913 & 0.890 & 0.888 & 0.890 & 0.872 & 0.864 & unresolved / 254\\
256 & 128 & 1.00 & 7.48 & 0.901 & 0.842 & 0.828 & 0.841 & 0.841 & 0.828 & 260 [195, 405] / 255\\
256 & 256 & 2.01 & 7.48 & 0.906 & 0.796 & 0.778 & 0.781 & 0.767 & 0.733 & 314 [262, 396] / 256\\
512 & 16  & 0.06 & 7.95 & 0.899 & 0.898 & 0.895 & 0.898 & 0.897 & 0.890 & unresolved / 498\\
512 & 64  & 0.25 & 7.95 & 0.889 & 0.890 & 0.889 & 0.890 & 0.887 & 0.880 & unresolved / 509\\
512 & 128 & 0.50 & 7.95 & 0.898 & 0.873 & 0.874 & 0.873 & 0.873 & 0.865 & 519 [309, 2077] / 510\\
512 & 256 & 1.00 & 7.95 & 0.897 & 0.816 & 0.813 & 0.816 & 0.841 & 0.830 & 378 [306, 505] / 511\\
\bottomrule
\end{tabular}}
\end{table}

\begin{table}[t]
\centering\small
\caption{Extra energy per payload symbol, relative to coherent detection,
needed for \(90\%\) block success (BPSK, theory).  The pilot receiver is
charged for the \(L\) pilot symbols, \(\mathrm{SNR}_L(n+L)/n\), where \(\mathrm{SNR}_L\) is the SNR at which the \(L\)-pilot receiver reaches \(90\%\) block success, minimized over \(L\);
the blind receiver is charged for one reference symbol.}
\label{tab:supp-simo-energy}
\begin{tabular}{@{}rrcccc@{}}
\toprule
\(n\) & \(N_{\rm r}\) & \(\gamma_n\) & blind & best pilot design (\(L_{\rm opt}\)) & blind saves\\
\midrule
128 & 16  & 0.25 & \(+0.14\) dB & \(+1.20\) dB (17)  & 1.06 dB\\
128 & 64  & 1.0  & \(+0.42\) dB & \(+2.15\) dB (29)  & 1.73 dB\\
128 & 128 & 2.0  & \(+0.73\) dB & \(+2.79\) dB (42)  & 2.06 dB\\
128 & 256 & 4.0  & \(+1.21\) dB & \(+3.57\) dB (50)  & 2.36 dB\\
256 & 128 & 1.0  & \(+0.36\) dB & \(+2.04\) dB (61)  & 1.68 dB\\
256 & 256 & 2.0  & \(+0.64\) dB & \(+2.67\) dB (74)  & 2.03 dB\\
512 & 256 & 1.0  & \(+0.32\) dB & \(+1.95\) dB (109) & 1.63 dB\\
\bottomrule
\end{tabular}
\end{table}

The largest deviations from the finite-\(n\) formula in
Table~\ref{tab:supp-simo-grid} are \(\pm2.2\) standard errors. For QPSK at the
coherent-\(90\%\) SNR and
\((n,N_{\rm r})\in\{(128,64),(128,128),(256,128),(256,256)\}\) (\(800\) blocks
per cell), our receiver is within \(0.010\) of the finite-\(n\) formula and matches
the genie of our receiver in \(99.5\)--\(100\%\) of blocks. Under unnormalized Rayleigh fading
the finite-\(n\) formula averaged over the gain gives \(0.620\), \(0.802\) and
\(0.914\) at \((n,N_{\rm r})=(256,128)\) and mean SNR \(6.7\), \(7.4\) and
\(8.0\)~dB, against simulated \(0.617\), \(0.808\) and \(0.914\).

\subsection{Semi-synthetic EBSD study with acquired noise}
\label{sec:supp-ebsd-semisynthetic}

In every setting of Table~\ref{tab:supp-ebsd}, not knowing the templates lowers
the success probability, with acquired and with Gaussian noise. The derived data set comes from the public nickel electron backscatter
diffraction (EBSD) gain series (Zenodo,
DOI 10.5281/zenodo.7498632, CC BY 4.0). About \(13{,}400\) acquired residual patterns
serve as the noise. The templates \(\mu_1,\mu_2\) are physics-simulated
Kikuchi patterns of crystal orientations \(2^\circ\) apart, and the
amplitude \(a\) is set so that the known-template rule succeeds with
probability \(0.90\) under Gaussian theory. The ratio \(w/n\) ranges over
\([0.25,2]\). The residuals are whitened with a
held-out calibration bank (residual patterns used only to estimate the
whitening), leaving \(w=136\) coordinates. The covariance eigenvalues of the
whitened coordinates lie in \([0.73,1.41]\), and the median coordinate
kurtosis is \(3.32\). Each cell is
repeated with \(N(0,I_w)\) residuals. The blind rule is the rule of
Algorithm~\ref{alg:main} with a spectral start.
The column ``calibrated theory'' chooses the effective whitened separation
\(\delta_{\rm eff}\) at which the theory matches the observed real-noise
known-template success, and then computes the blind success from the theory
with \(\delta_{\rm eff}\). The trace-corrected rule equals the trace-corrected genie within
\(0.005\) in every cell.

\begin{table}[t]
\centering\small
\caption{Semi-synthetic EBSD study: batch exact-recovery probability
(\(600\) trials per cell, standard error at most \(0.020\)).  ``Real'' uses
acquired whitened residuals, ``Gauss.'' uses \(N(0,I_w)\).  The calibrated
blind value uses \(\delta_{\rm eff}\) calibrated to the real-noise
known-template success, with a \(95\%\) band.}
\label{tab:supp-ebsd}
{\footnotesize\setlength{\tabcolsep}{4pt}\begin{tabular}{@{}rccccccccc@{}}
\toprule
\(n\) & \(w/n\) & \(p_1\) & \begin{tabular}[b]{@{}c@{}}known\\(real)\end{tabular} &
\begin{tabular}[b]{@{}c@{}}ours\\(real)\end{tabular} & \begin{tabular}[b]{@{}c@{}}Lloyd\\(real)\end{tabular} &
\begin{tabular}[b]{@{}c@{}}ours\\(Gauss.)\end{tabular} & \begin{tabular}[b]{@{}c@{}}Lloyd\\(Gauss.)\end{tabular} &
\begin{tabular}[b]{@{}c@{}}Gaussian\\theory\end{tabular} & \begin{tabular}[b]{@{}c@{}}calibrated\\theory [95\%]\end{tabular}\\
\midrule
68  & 2.0  & 0.5 & 0.820 & 0.628 & 0.550 & 0.752 & 0.650 & 0.772 & 0.618 [0.56, 0.67]\\
136 & 1.0  & 0.5 & 0.745 & 0.680 & 0.648 & 0.847 & 0.827 & 0.841 & 0.617 [0.57, 0.67]\\
272 & 0.5  & 0.5 & 0.803 & 0.708 & 0.693 & 0.868 & 0.842 & 0.872 & 0.753 [0.72, 0.79]\\
544 & 0.25 & 0.5 & 0.737 & 0.702 & 0.688 & 0.883 & 0.885 & 0.887 & 0.706 [0.67, 0.74]\\
136 & 1.0  & 0.8 & 0.815 & 0.655 & 0.103 & 0.797 & 0.310 & 0.802 & 0.653 [0.60, 0.71]\\
272 & 0.5  & 0.8 & 0.780 & 0.707 & 0.360 & 0.850 & 0.642 & 0.855 & 0.692 [0.65, 0.74]\\
\bottomrule
\end{tabular}}
\end{table}

\par\bigskip
\pdfbookmark[0]{References}{bibliography}

\end{document}